\documentclass[11pt]{article}

\usepackage{graphicx}
\usepackage{float}
\usepackage{amssymb}
\usepackage{amsmath}
\usepackage{amsthm}
\usepackage{latexsym}
\usepackage[english]{babel}
\usepackage{appendix}
\usepackage{mathtools}

\usepackage[usenames,dvipsnames]{color}

\usepackage[hyperfootnotes=false]{hyperref}

\newtheorem{theorem}{Theorem}[section]

\newtheorem{lemma}{Lemma}[section]
\newtheorem{proposition}{Proposition}[section]
\newtheorem{remark}{Remark}[section]

\newtheorem{corollary}[theorem]{Corollary}
\newcommand{\Sph}{\mathbb{S}}
\def \C {\mathbb{C}}

\def \R {\mathbb{R}}
\def \la {\langle}
\def \ra {\rangle}

\newcommand{\Sn}{\mathbb{S}^{n}}
\newcommand{\eps}{\varepsilon}
\newcommand{\Sig}{\Sigma_{g} M}
\newcommand{\APS}{\mathrm{APS}}
\newcommand{\Dom}{\operatorname{Dom}}
\newcommand{\Rea}{\operatorname{Re}}
\newcommand{\sgn}{\operatorname{sgn}}
\newcommand{\supp}{\operatorname{supp}}
\newcommand{\dist}{\operatorname{dist}}
\newcommand{\vol}{\operatorname{Vol}}
\newcommand{\cstar}{c_{*}}
\newcommand{\Astar}{A_{*}}
\def \Z {\mathbb{Z}}
\newcommand{\dd}{\,d}

\newcommand{\ip}[2]{\la #1,#2\ra}
\newcommand{\one}{\mathbf{1}}

\begin{document}

\title{Multiplicity for the Critical Dirac Equation on Punctured Spin Manifolds with Spectral Boundary Conditions}

\author{ Ali Maalaoui$^{(1)}$}
\addtocounter{footnote}{1}
\footnotetext{Department of Mathematics, Clark University, 950 Main Street, Worcester, MA 01610, USA.\\
E-mail address: {\tt{amaalaoui@clarku.edu}}}

\date{}
\maketitle
\vspace{5mm}

{\noindent\bf Abstract} {\small
We study the critical Dirac equation on a closed Riemannian spin manifold of dimension $n$ from which we remove $m$ small geodesic balls, imposing the Atiyah--Patodi--Singer boundary condition. Assuming that the Dirac operator on the closed manifold is invertible, we obtain at least $2^{\lfloor n/2\rfloor}$ nontrivial solutions up to multiplication by a constant phase if $m\geq2$. For one ball we obtain half this number provided that the manifold has a nonzero cohomology group in an intermediate degree over some field. We give an explicit upper energy bound tending to the energy of a Euclidean ground state as the radius of the balls tends to zero. The multiplicity estimates use a relative cohomological index associated with the linking sphere of a puncture. In the complex case the index is defined using the first Chern class of the Hopf bundle of spinorial orientations, obtained by pulling back the phase bundle of the dual problem. In dimensions $n\equiv2,3,4\pmod{8}$, the second Chern class of the quaternionic Hopf bundle gives at least $2^{\lfloor n/2\rfloor-1}$ distinct quaternionic orbits for several balls and $\lceil 2^{\lfloor n/2\rfloor-2}\rceil$ for one ball under the same cohomological assumption. We also establish a compactness theorem for approximate solutions by filling the punctures harmonically after a small correction of the traces. A Pohozaev identity for the resulting equation with discontinuous nonlinearity excludes boundary concentration and reduces the bubbling decomposition to the closed manifold. Finally, we obtain a Coron-type existence result whenever one of the linking spheres is not contractible in the punctured manifold. In particular, one puncture suffices if the original manifold is not a homotopy sphere.
}

\vspace{5mm}

\vspace{4mm}

\vspace{4mm}

\section{Introduction and main results}\label{sec:intro}
One of the main difficulties in the Yamabe problem is the lack of compactness of the Sobolev embedding at the critical exponent. On a closed Riemannian manifold of dimension $n\geq3$, a minimizing sequence for the Yamabe functional may concentrate at a point. Rescaling around this point, one recovers, up to a subsequence, a solution of the Yamabe equation on $\R^{n}$. This explains the role of the round sphere in the solution of the problem, initiated by Yamabe~\cite{Yamabe} and Trudinger~\cite{Trudinger} and completed by Aubin~\cite{Aubin} and Schoen~\cite{Schoen}. Indeed, if the Yamabe constant of the manifold is strictly less than that of the round sphere, concentration is ruled out and the infimum is attained. We refer to Lee and Parker~\cite{LeeParker} for a detailed account.

The same Euclidean solutions play a different role in the work of Coron~\cite{Coron} on the critical Dirichlet problem
$$
\begin{cases}
-\Delta u=u^{\frac{n+2}{n-2}}&\text{in }\Omega,\\
u>0&\text{in }\Omega,\\
u=0&\text{on }\partial\Omega,
\end{cases}
$$
where $\Omega$ is a smooth bounded domain in $\R^{n}$, $n\geq3$. In fact, the infimum of the Sobolev quotient on $H^{1}_{0}(\Omega)$ is equal to the optimal Sobolev constant on $\R^{n}$ and is never attained. Moreover, the identity of Pohozaev~\cite{Pohozaev} rules out the existence of a positive solution when $\Omega$ is star-shaped. Coron proved that removing a sufficiently small ball centered at an interior point of $\Omega$ gives a domain on which the problem admits a positive solution. Subsequently, Bahri and Coron~\cite{BahriCoron} proved that a positive solution exists whenever
$$
H_{j}(\Omega;\Z/2\Z)\neq0\qquad\text{for some }j\geq1.
$$

Let us recall the idea of Coron's construction. Consider a sphere surrounding the hole. At each point of this sphere we place a suitably truncated Euclidean solution concentrating at that point. Since the Sobolev quotient of these functions is close to the optimal constant, we can recover the sphere, up to homotopy, by taking the barycenter of the concentrating measures. On the other hand, by varying the center and the scale of the Euclidean solutions, we can extend this family to the disk bounded by the sphere at the expense of a small increase in the quotient. If we could deform the whole family back into the lower sublevel, the barycenter map would give a contraction of the sphere in the punctured domain. The obstruction to such a deformation yields a critical point.

This use of the topology of concentrating families has also been fruitful in conformal geometry. Bahri~\cite{BahriYamabe} gave a proof of the Yamabe conjecture on locally conformally flat manifolds without using the positive mass theorem. We refer also to Bahri and Brezis~\cite{BahriBrezis} for the study of critical equations on closed manifolds and their application to the Yamabe problem in low dimensions.

Similar questions arise for the conformally covariant operators of Graham, Jenne, Mason and Sparling~\cite{GJMS}. If $P_{2k,g}$ is the GJMS operator of order $2k$, with $2k<n$, the corresponding critical equation is, up to normalization,
$$
P_{2k,g}u=|u|^{\frac{4k}{n-2k}}u.
$$
A positive solution gives a conformal metric of constant positive $Q$-curvature of order $2k$. On closed manifolds, Mazumdar and Ndiaye~\cite{MazumdarNdiaye} recently applied the barycenter method of Bahri and Coron to this problem. Assuming positivity of the corresponding Yamabe invariant and of the Green's function of $P_{2k,g}$, they obtain existence when $2k+1\leq n\leq2k+3$ or when the manifold is locally conformally flat, without an assumption on the sign of the mass.

Of particular interest to us is the work of Mazumdar~\cite{Mazumdar} on the Coron problem for coercive operators of GJMS type. On a closed manifold $M$, removing a small geodesic ball need not give the topological obstruction used by Coron. For instance, the complement of an open geodesic ball in the round sphere is a closed disk. Mazumdar assumes that a small geodesic sphere centered at a point $x_{0}$ is not contractible in $M\setminus\{x_{0}\}$. Under this assumption he obtains a nontrivial solution of the critical equation on the complement of a small ball centered at $x_{0}$, with homogeneous Dirichlet boundary conditions up to order $k-1$. The solution can be chosen positive if the Green's function of the Dirichlet problem is positive. In particular, the deformation of the family of test functions in Section~5 of that work is the scalar analogue of the moving-center construction used here. Our deformation must also keep track of the neighborhoods of critical orbits, since we seek multiplicity.

\subsection{The spinorial Yamabe equation on punctured manifolds}
In this paper we study the analogue of the Coron problem in spin geometry. Let $(M^{n},g,\sigma)$ be a smooth compact connected Riemannian spin manifold without boundary, of dimension $n\geq2$. We denote by $D_{g}$ the Dirac operator acting on sections of the complex spinor bundle $\Sig$. The same notation is used for the differential expression on every subdomain of $M$. The spinorial Yamabe equation is
$$
D_{g}\psi=|\psi|^{\frac{2}{n-1}}\psi.
$$
The conformal covariance of $D_{g}$ determines the critical exponent in this equation. Its variational formulation arises in the study of the B\"ar--Hijazi--Lott invariant
$$
\lambda_{\min}^{+}(M,[g],\sigma)
=\inf_{\widetilde{g}\in[g]}
\lambda_{1}^{+}(D_{\widetilde{g}})\vol(M,\widetilde{g})^{1/n},
$$
where $\lambda_{1}^{+}(D_{\widetilde{g}})$ denotes the smallest positive eigenvalue of $D_{\widetilde{g}}$.

Ammann, Grosjean, Humbert and Morel~\cite{AGHM} established the spinorial analogue of Aubin's inequality
$$
\lambda_{\min}^{+}(M,[g],\sigma)
\leq\lambda_{\min}^{+}(\Sn)
=\frac{n}{2}\vol(\Sn)^{1/n}.
$$
As shown by Ammann~\cite{Ammann}, strict inequality gives a minimizing spinor which, after multiplication by a positive constant, solves the spinorial Yamabe equation. On conformally flat spin manifolds with invertible Dirac operator, Ammann, Humbert and Morel~\cite{AHM} introduced the mass endomorphism associated with the Green's function of $D_{g}$. They proved, in particular, that a positive eigenvalue of the mass endomorphism at some point implies the strict inequality above. Sire and Xu~\cite{SireXu} established the strict inequality in dimension $n\geq6$ when the manifold is not locally conformally flat.

Multiplicity for the spinorial Yamabe equation on the round sphere was studied in~\cite{Maalaoui2016}, where we obtained infinitely many solutions with unbounded energy by exploiting the action of a subgroup of the isometry group of the sphere. The symmetry restores compactness in the corresponding invariant subspace, allowing the use of variational min-max arguments.

The spinorial Yamabe equation on punctured manifolds was also considered from the viewpoint of singular conformal geometry in~\cite{MaalaouiSireXu}, where we constructed families of singular solutions on the sphere whose singular sets are either a pair of antipodal points or an equatorial circle. The associated conformal metrics are complete on the complement of the singular set. Here we consider instead a boundary value problem and seek multiplicity at low energy levels without imposing symmetries on the underlying manifold.

We ask whether the topology of a punctured spin manifold can be used to obtain solutions without assuming the strict inequality on the original closed manifold. In particular, we ask whether moving a single spinorial bubble around a puncture can give several solutions.

Throughout the paper we assume that
\begin{equation}\label{eq:closedinvertible}
\ker D_{g}=0.
\end{equation}
Given a nonempty finite set $P=\{p_{1},\ldots,p_{m}\}\subset M$, we remove pairwise disjoint small geodesic balls and set
$$
Y_{\eps}=M\setminus\bigcup_{a=1}^{m}\operatorname{int} B_{\eps}(p_{a}),
\qquad p=\frac{2n}{n-1},\quad q=\frac{2n}{n+1}.
$$
We are interested in the existence and multiplicity of nontrivial solutions of the problem
\begin{equation}\label{eq:main}
\begin{cases}
D_{g}\psi=|\psi|^{p-2}\psi&\text{in }Y_{\eps},\\
P_{\geq0}(A_{\eps})\gamma\psi=0&\text{on }\partial Y_{\eps}.
\end{cases}
\end{equation}
Here $\gamma$ denotes the trace from $Y_{\eps}$ and $A_{\eps}$ is the extrinsic tangential Dirac operator with the sign convention specified in Section~\ref{sec:linear}. We write
$$
P_{\eps}^{+}=P_{\geq0}(A_{\eps}),\qquad P_{\eps}^{-}=P_{<0}(A_{\eps})
$$
for the complementary spectral projections.

Let us explain the choice of the boundary condition. Since the Dirac operator is of first order, prescribing the full trace would give an overdetermined boundary problem. We impose a spectral boundary condition in the sense of Atiyah, Patodi and Singer~\cite{APS}. It requires the trace of $\psi$ to belong to the negative spectral subspace of $A_{\eps}$. For background on spectral boundary conditions we refer to~\cite{BW,GrubbSpectral} and for the general elliptic theory to~\cite{GrubbLp,GrubbBook}.

With our choice of sign, the admissible traces on a round Euclidean sphere are precisely the boundary values of spinors which extend harmonically through the deleted ball. On a curved ball we will show that such an extension is possible after a compact correction of the admissible traces. This observation will allow us to study concentration near the boundary. We contrast this with the chiral bag boundary condition studied by Raulot~\cite{Raulot}, for which the hemisphere is the model in the spinorial Aubin inequality. We refer also to Dong, Tang and Zhang~\cite{DTZ} for multiplicity results for coupled nonlinear Dirac systems with a potential and local elliptic boundary conditions. With the spectral condition and the filling sign used here, a visible boundary instead gives a whole-space equation with the nonlinearity supported on one half-space. The exclusion of such profiles is one of the steps of our compactness proof.

\subsection{The spinorial directions of a bubble}
To explain the origin of the multiplicity in our problem, let us compare the Euclidean solutions in the scalar and spinorial cases. For $n\geq3$, the positive solutions of the critical scalar equation on $\R^{n}$ form the Aubin--Talenti family and are completely determined by their center and scale. We refer to Aubin~\cite{AubinSobolev} and Talenti~\cite{Talenti} for the extremals of the Sobolev inequality and to Caffarelli, Gidas and Spruck~\cite{CGS} for the classification of positive solutions.

Let $\Delta_{n}$ be the complex spin module, with $N=\dim_{\C}\Delta_{n}=2^{\lfloor n/2\rfloor}$ the complex rank of $\Sig$. In the spinorial case, stereographic projection of Killing spinors on the round sphere gives a family of Euclidean ground states parametrized by a center $a\in\R^{n}$, a scale $\lambda>0$ and a unit spinor $\Phi\in\Delta_{n}$. We refer to~\cite{AGHM} for the construction and to Borrelli, Malchiodi and Wu~\cite{BMW} for the classification of the ground states. The explicit family is given in Subsection~\ref{subsec:euclideanbubbles}. For fixed center and scale, both the energy and the $L^{p}$-mass density are independent of $\Phi$. Thus the barycenter recovers the center of the bubble but loses the information carried by the spinorial direction.

Problem~\eqref{eq:main} is invariant under multiplication by a constant phase, and the same action on the spinor parameter induces multiplication of the Euclidean ground state by that phase. It is therefore natural to identify solutions differing by this action. The spinorial directions at a fixed center and scale are then parametrized by
$$
\Sph^{2N-1}/\Sph^{1}\simeq\C P^{N-1}.
$$

Isobe and Xu~\cite{IsobeXu} used the topology of this projective space to obtain multiplicity results for perturbations of the spinorial Yamabe equation on the round sphere by finite-dimensional reduction. Our aim is to use these directions in Coron's construction. The difficulty is that, after deformation, a spinor need no longer be close to a Euclidean ground state, so that there is no longer an evident way of assigning to it a direction $[\Phi]$.

\subsection{The phase bundle and the spinorial orientations}
To keep track of the directions we follow the circle bundle associated with the phase action. Let $D_{\eps}$ denote the self-adjoint realization of the differential expression $D_{g}$ in $L^{2}(Y_{\eps})$ with the boundary condition in \eqref{eq:main}. We will prove that, for all sufficiently small $\eps$, its inverse exists and has a unique continuous extension from $L^{q}(Y_{\eps})$ to $L^{p}(Y_{\eps})$. We use $K_{\eps}$ for both the $L^{2}$ inverse and this extension.

Following the dual variational formulation of Isobe~\cite[Section~3]{Isobe}, we use $u=D_{g}\psi$ as the unknown. Maximizing the dual functional along positive rays and normalizing with respect to the quadratic form of $K_{\eps}$ gives a variational problem on the normalized constraint described in Section~\ref{sec:dual}. Modulo the phase action, this is a problem on the space of complex lines on which that quadratic form is positive. The critical points on the quotient correspond to phase orbits of nonzero solutions, with the same energy. We construct a decreasing map on the constraint which commutes with the phase action, so the map also acts on the quotient.

By moving the center of a bubble across a ball containing a puncture and allowing its orientation to vary, we obtain a family parametrized by a disk times the unit spin module. On the quotient the parameters are in $\overline{D}^{\,n}\times\C P^{N-1}$. The equivariance of the family and of the decreasing map implies that, even after deformation, the phase bundle pulls back to the product of the disk with the Hopf bundle. Thus, on the set of parameters for which we can choose a phase continuously after deformation, the first Chern class of the dual tautological line bundle vanishes. The powers of this class, together with the topology of the linking sphere, give the obstruction used in the multiplicity proof. Our argument belongs to the cohomological index theory of Fadell and Rabinowitz~\cite{FRindex} and its ideal-valued formulation due to Fadell and Husseini~\cite{FH}. Since the part of the parameter space where concentration occurs can already have maximal cohomological index, we work instead with the order of a relative class associated with the linking sphere, as in the relative index theory of Rademacher~\cite{Rademacher}. We give the relative index estimate needed here by an elementary Mayer--Vietoris argument.

Multiplicity for scalar critical equations has been studied by Benci and Cerami~\cite{BenciCerami}, who relate the number of solutions to the topology of the domain, and by Rey~\cite{Rey} in domains with small holes. In our problem this topology is combined with that of the spinorial orientation space.

In dimensions $n\equiv2,3,4\pmod{8}$ the spin module is quaternionic of rank $N/2$, and the equation is invariant under the unit quaternions~\cite[Section~1]{IsobeXu,MaalaouiSireXu}. We verify in Subsection~\ref{subsec:quaternionic} that the APS condition, the decreasing map and the test family preserve this symmetry. The corresponding orientation space is $\mathbb{H}P^{N/2-1}$, with the second Chern class of the tautological quaternionic line bundle replacing the first Chern class. We treat the two cases by the same relative cohomology argument. For completeness, the symplectic interpretation of the complex constraint is given separately in Appendix~\ref{app:symplectic}.

\subsection{Multiplicity and Coron-type existence}
By a weak solution of \eqref{eq:main} we mean a spinor $\psi\in W^{1,q}(Y_{\eps})$ satisfying the boundary condition in the sense of traces and such that
$$\int_{Y_{\eps}}\Rea\ip{\psi}{D_{g}\varphi}\dd v_{g}
=\int_{Y_{\eps}}|\psi|^{p-2}\Rea\ip{\psi}{\varphi}\dd v_{g}$$
for every smooth spinor $\varphi$ compactly supported in the interior of $Y_{\eps}$. Notice that both sides are well defined since $W^{1,q}(Y_{\eps})$ embeds continuously into $L^{p}(Y_{\eps})$ and $(p-1)q=p$.

For $s>1$ we set $F_{s}(\psi)=|\psi|^{s-2}\psi$, with $F_{s}(0)=0$. In particular $D_{g}\psi=F_{p}(\psi)$ in $L^{q}$ for a weak solution. For $\psi\in W^{1,q}(Y_{\eps})$ satisfying the boundary condition we set
$$
J_{\eps}(\psi)=\frac{1}{2}\int_{Y_{\eps}}\Rea\ip{D_{g}\psi}{\psi}\dd v_{g}
-\frac{1}{p}\int_{Y_{\eps}}|\psi|^{p}\dd v_{g}.
$$
If $\psi$ solves \eqref{eq:main}, then $J_{\eps}(\psi)=\|\psi\|_{p}^{p}/(2n)$. We denote by
$$
\Astar=\left(\frac{n}{2}\right)^{n}\vol(\Sn),\qquad
\cstar=\frac{\Astar}{2n}
$$
the $p$-mass and the energy of a Euclidean ground state, respectively. Here $\Sn$ carries the round metric of sectional curvature one. We say that two solutions belong to the same phase orbit if $\psi_{2}=\zeta\psi_{1}$ for a constant $\zeta\in\C$ with $|\zeta|=1$. If $n\equiv2,3,4\pmod{8}$, the spinor bundle admits a parallel anti-linear isometry $\mathsf{J}$ with $\mathsf{J}^{2}=-\operatorname{Id}$ which commutes with Clifford multiplication. In this case, we say that two solutions belong to the same quaternionic orbit if
$$
\psi_{2}=a\psi_{1}+b\mathsf{J}\psi_{1}
\qquad\text{for some }a,b\in\C,\quad |a|^{2}+|b|^{2}=1.
$$
We check below that this action preserves the APS boundary condition.

\begin{samepage}
\begin{theorem}\label{thm:multiplicity}
Assume \eqref{eq:closedinvertible} and let $N=2^{\lfloor n/2\rfloor}$. There exist $\eps_{0}>0$, $c_{0}>0$ and $C>0$ such that, for every $0<\eps<\eps_{0}$, the following multiplicity bounds hold for nontrivial weak solutions of \eqref{eq:main} with
\begin{equation}\label{eq:levels}
c_{0}\leq J_{\eps}(\psi)\leq b_{\eps}:=\cstar+C s_{n}(\eps),
\qquad
s_{n}(\eps)=
\begin{cases}
\eps^{1/2},&n=2,\\
\eps(1+|\log\eps|)^{1/2},&n=3,\\
\eps^{2(n-1)/(n+1)},&n\geq4.
\end{cases}
\end{equation}
\begin{enumerate}
\item[(i)] If $m\geq2$, there are at least $N$ distinct phase orbits.
\item[(ii)] If $m=1$ and $H^{i}(M;\mathbb{F})\neq0$ for some field $\mathbb{F}$ and some $0<i<n$, there are at least $N/2$ distinct phase orbits.
\item[(iii)] Suppose that $n\equiv2,3,4\pmod{8}$. If $m\geq2$, there are at least $N/2$ distinct quaternionic orbits. If $m=1$ and the cohomological assumption of (ii) holds, there are at least $\lceil N/4\rceil$ distinct quaternionic orbits.
\end{enumerate}
In (i) and (ii), if the number of phase orbits in \eqref{eq:levels} is finite, the same lower bound holds for the number of distinct energy values in this interval. In (iii), the corresponding assertion holds if the number of quaternionic orbits in this interval is finite.
\end{theorem}
\end{samepage}

For example, let us remove two small balls centered at any two distinct points of the round sphere $\Sn$. The Dirac operator on $\Sn$ is invertible, and equality holds in the spinorial analogue of Aubin's inequality. Theorem~\ref{thm:multiplicity}(i) gives at least $2^{\lfloor n/2\rfloor}$ solutions up to a constant phase. In dimension five this gives at least four phase orbits. In the same dimension, removing one ball from a manifold satisfying the assumptions of (ii) gives at least two phase orbits.

In the dimensions of (iii), the phase orbits within a single quaternionic orbit of a nontrivial spinor are parametrized by $\mathrm{Sp}(1)/\Sph^{1}\simeq\Sph^{2}$. Thus whenever the bound in (iii) is at least two, it gives information beyond the phase multiplicity estimates in these dimensions. For instance, in dimension four, removing two small balls from the round sphere gives at least two quaternionically inequivalent solutions, and in dimension ten it gives at least sixteen. When $n=2,3$ the quaternionic projective space is a point and (iii) gives existence of at least one quaternionic orbit. The same energy interval is used for both actions.

Notice that the upper bound in \eqref{eq:levels} tends to the energy of a single Euclidean ground state. The estimate allows for solutions of energy less than $\cstar$ and does not imply that the solutions concentrate as $\eps$ tends to zero.

To understand the difference between (i) and (ii), consider a small sphere surrounding one of the punctures. If there are at least two punctures, this sphere represents a nonzero homology class in $M\setminus P$. For one puncture it bounds the complement of a ball. In this case Poincar\'e duality gives us two classes on $M$ of complementary positive degrees with nonzero cup product. In Section~\ref{sec:orientation} we use this product to explain the factor of two in (ii). For several punctures the center map allows us to extend the cohomology class of the sphere to the part of the family where concentration occurs. For one puncture we first multiply the sphere class by a power of the Chern class of the phase bundle to obtain such an extension. A second multiplication by the same power then gives the estimate in (ii).

Finally, fixing a single spinorial direction in the construction gives an existence result under the homotopical assumption used in the Coron problem for operators of GJMS type~\cite{Mazumdar}. For $R>0$ small enough that $B_{2R}(p_{a})$ is a normal ball containing no other puncture, consider the map
\begin{equation}\label{eq:link}
\ell_{a}:\Sph^{n-1}\longrightarrow M\setminus P,\qquad
\ell_{a}(\theta)=\exp_{p_{a}}(R\theta).
\end{equation}
We have identified $T_{p_{a}}M$ with $\R^{n}$ by an oriented orthonormal basis. Changing $R$ within this range gives homotopic maps. For sufficiently small $\eps<R$, the image lies in $Y_{\eps}$; we also write $\ell_{a}$ for the map with this codomain.

\begin{corollary}\label{thm:existence}
Suppose \eqref{eq:closedinvertible} holds and $\ell_{a}$ is not nullhomotopic in $M\setminus P$ for some $a$. For all sufficiently small $\eps>0$, problem \eqref{eq:main} has a nontrivial weak solution satisfying \eqref{eq:levels}. In particular, under \eqref{eq:closedinvertible}, if $m=1$ and $M$ is not a homotopy sphere, the same conclusion holds.
\end{corollary}

For example, consider the Poincar\'e homology sphere $M=\Sph^{3}/\Gamma$, where $\Gamma\subset\mathrm{SU}(2)$ is the binary icosahedral group acting by left multiplication~\cite{FintushelStern}. A left-invariant frame on $\mathrm{SU}(2)$ descends to $M$, so $M$ is spin. With the round quotient metric, the scalar curvature is positive and hence the Dirac operator is invertible by the Schr\"odinger--Lichnerowicz formula. Although $H^{i}(M;\mathbb{F})=0$ for $i=1,2$ over every field $\mathbb{F}$, we have $\pi_{1}(M)\cong\Gamma\neq0$. Thus removing one small ball gives existence by Corollary~\ref{thm:existence}, whereas the cohomological assumption of Theorem~\ref{thm:multiplicity}(ii) is not satisfied.

\subsection{Compactness}
For the compactness argument we fix $\eps$ and consider bounded sequences in $W^{1,q}$ satisfying the APS boundary condition for which the error $D_{g}\psi_{j}-F_{p}(\psi_{j})$ tends to zero in $L^{q}$. We will first study these sequences directly. In Section~\ref{sec:dual} we will see how the dual formulation of the equation gives precisely this control of the error.

On a closed spin manifold, Isobe~\cite[Theorem~5.2]{Isobe} proved that a Palais--Smale sequence for the critical Dirac functional decomposes into a solution and finitely many Euclidean bubbles, with a remainder converging strongly in $H^{1/2}$. In our problem the centers may approach the boundary. If the distance to the boundary is comparable to the concentration scale, rescaling gives a half-space. Since the boundary condition is spectral, restricting it to a small coordinate neighborhood does not immediately give a boundary condition for the limit.

We explain the idea first when the metric is flat near the punctures. In this case we can extend the spinor harmonically inside each ball. The extended equation on $M$ has the coefficient $\one_{Y_{\eps}}$ in front of the nonlinearity. For a general metric, we show that the same construction applies to a weakly null sequence after subtracting a term converging to zero in $W^{1,q}$. A half-space limit would then give an entire spinor satisfying
$$
D_{0}U=\one_{\{x_{n}>0\}}F_{p}(U)\quad\text{on }\R^{n}.
$$
A Pohozaev identity across the hyperplane forces its trace to vanish. Unique continuation then gives $U=0$.

We use this exclusion to show that the harmonic extension of the weakly null remainder has vanishing $L^{p}$ mass inside the deleted balls. We can then replace $\one_{Y_{\eps}}$ by one in the extended equation, up to an error tending to zero in $L^{q}(M)$, and apply Isobe's theorem on $M$. To return to the APS problem we have to locate each bubble relative to the boundary. We will also need to control the remainder in $W^{1,q}$ and to split the mass densities in $L^{1}$, since the regions over which we integrate may depend on the sequence.

For the self-adjoint realization $D_{\eps}$ introduced above, we set
$$
E_{\eps}=\Dom(|D_{\eps}|^{1/2}),\qquad
W^{1,q}_{\APS}(Y_{\eps})=
\{v\in W^{1,q}(Y_{\eps}):P_{\eps}^{+}\gamma v=0\}.
$$
An entire solution is a spinor $U\in\dot{W}^{1,q}(\R^{n})\cap L^{p}(\R^{n})$ satisfying $D_{0}U=F_{p}(U)$, where $D_{0}$ is the Euclidean Dirac operator. The corresponding Euclidean primal functional on $\dot{H}^{1/2}(\R^{n})$ is
$$
J_{\R^{n}}(U)=\frac12\int_{\R^{n}}\Rea\ip{D_{0}U}{U}\dd z
-\frac1p\int_{\R^{n}}|U|^{p}\dd z,
$$
where the quadratic term is understood in homogeneous Sobolev duality. For an entire solution $U$ this gives $J_{\R^{n}}(U)=\|U\|_{p}^{p}/(2n)$. Its membership in the energy space follows from the equation and Sobolev duality, as recalled in Subsection~\ref{sec:ground}. Here $\dot{W}^{1,q}(\R^{n})$ denotes the completion of smooth compactly supported spinors with respect to the $L^{q}$ norm of the gradient.

To describe the terms in the decomposition, fix a smooth cutoff $\chi$ supported in the unit ball and equal to one on the ball of radius $1/2$. Given a center $a_{j}$, a scale $\lambda_{j}$ and a radius $\rho_{j}$, the spinor associated to $U$ is given in the Bourguignon--Gauduchon spin frame by
$$
U_{j}(\exp_{a_{j}}y)=\chi(y/\rho_{j})\lambda_{j}^{-(n-1)/2}U(y/\lambda_{j})
$$
and is extended by zero outside the coordinate ball. We will choose $\rho_{j}\to0$ with $\lambda_{j}/\rho_{j}\to0$ and $\rho_{j}<d_{g}(a_{j},\partial Y_{\eps})$. Thus each $U_{j}$ has zero trace, and the ball on which the cutoff is one exhausts $\R^{n}$ in the rescaled coordinates.

\begin{samepage}
\begin{theorem}\label{thm:profiles}
Fix $\eps>0$ sufficiently small and put $Y=Y_{\eps}$. Let $(\psi_{j})$ be a bounded sequence in $W^{1,q}_{\APS}(Y)$ satisfying
\begin{equation}\label{eq:strongPS}
D_{g}\psi_{j}-F_{p}(\psi_{j})\longrightarrow0\quad\text{in }L^{q}(Y).
\end{equation}
After passing to a subsequence, there are a weak solution $\psi_{\infty}$ of \eqref{eq:main}, possibly zero, and finitely many nonzero entire solutions $U^{1},\ldots,U^{k}$, possibly none, such that
\begin{gather}
\psi_{j}=\psi_{\infty}+\sum_{\alpha=1}^{k}U_{j}^{\alpha}+r_{j},\qquad
\|r_{j}\|_{W^{1,q}}+\|r_{j}\|_{E_{\eps}}\to0,\label{eq:profiledecomp}\\
J_{\eps}(\psi_{j})=J_{\eps}(\psi_{\infty})+
\sum_{\alpha=1}^{k}J_{\R^{n}}(U^{\alpha})+o(1),\label{eq:energysplit}\\
\left\||\psi_{j}|^{p}-|\psi_{\infty}|^{p}
-\sum_{\alpha=1}^{k}|U_{j}^{\alpha}|^{p}\right\|_{L^{1}(Y)}
\longrightarrow0.\label{eq:densitysplit}
\end{gather}
Each $U_{j}^{\alpha}$ is associated to $U^{\alpha}$ as above, with centers $a_{j}^{\alpha}\in\operatorname{int}Y$ and scales $\lambda_{j}^{\alpha}\downarrow0$. We have
$$
\frac{d_{g}(a_{j}^{\alpha},\partial Y)}{\lambda_{j}^{\alpha}}
\longrightarrow\infty,
$$
and for $\alpha\neq\beta$,
\begin{equation}\label{eq:orthogonality}
\frac{\lambda_{j}^{\alpha}}{\lambda_{j}^{\beta}}+
\frac{\lambda_{j}^{\beta}}{\lambda_{j}^{\alpha}}+
\frac{d_{g}(a_{j}^{\alpha},a_{j}^{\beta})^{2}}
{\lambda_{j}^{\alpha}\lambda_{j}^{\beta}}\longrightarrow\infty.
\end{equation}
\end{theorem}
\end{samepage}

The distance condition is relative to the scale of a bubble. In particular, a limit of its centers may belong to $\partial Y$. It will be important to allow this possibility when we associate a center to the mass of an approximate solution.

\subsection{Outline of the proof and notation}
Sections~\ref{sec:linear}--\ref{sec:profiles} are devoted to the analysis of the APS problem and the proof of Theorem~\ref{thm:profiles}. In Sections~\ref{sec:dual} and~\ref{sec:cover} we introduce the dual variational formulation and construct a decreasing map whose iterates yield an open cover of the relevant sublevel. The test family is constructed in Section~\ref{sec:coron}. In Section~\ref{sec:orientation} we combine the topology of the complex and quaternionic orientation spaces with that of the punctured manifold to prove Theorem~\ref{thm:multiplicity} and Corollary~\ref{thm:existence}.

We specify our geometric and analytic conventions. We denote by $\mathrm{Cl}_{0,n}$ the real Clifford algebra with relation $vw+wv=-2\langle v,w\rangle 1$, and by $\Delta_{n}$ its complex spin module, realized as $\C^{N}$ after choosing a unitary spin frame. We use the Clifford representation compatible with the Dirac operator (with one of the two Clifford extensions fixed in odd dimension). We write $c(v)$ for both the model and the fiberwise Clifford actions. Thus
$$
c(v)c(w)+c(w)c(v)=-2g(v,w)\operatorname{Id},
\qquad c(v)^{*}=-c(v),
$$
with the Euclidean inner product in the model case. For a covector $\xi$ we set $c(\xi)=c(\xi^{\sharp_{g}})$. We denote the spin connection by $\nabla$ and the Levi-Civita connection on tangent vectors by $\nabla^{g}$. In a Cartesian orthonormal frame the Euclidean Dirac operator is
$$
D_{0}=\sum_{j=1}^{n}c(e_{j})\partial_{x_{j}},
\qquad D_{0}^{2}=-\Delta,
\qquad \Delta=\sum_{j=1}^{n}\partial_{x_{j}}^{2}.
$$
In particular, the subscript $0$ refers to the flat model, not to a zero-radius limit of the APS realization.

The fiberwise Hermitian product $\langle\cdot,\cdot\rangle$ is complex linear in the second variable. We use its real part in the variational problem. We omit the spinor bundle from the notation for function spaces, and write $\|\cdot\|_{s}$ for the $L^{s}$ norm on the indicated domain. We omit the volume element from integrals when there is no ambiguity. In a local spin frame, $\partial v$ denotes the ordinary gradient of the component functions, whereas $\nabla v$ is the spin covariant derivative.

We use $d_{g}$ for the Riemannian distance of $M$, also when its arguments lie in $Y_{\eps}$; in particular $d_{g}(x,S)=\inf_{y\in S}d_{g}(x,y)$ for a nonempty subset $S$. The normal $\nu$ is outward from $Y_{\eps}$ and hence points into a deleted ball. An inward collar coordinate satisfies $\partial_{t}=-\nu$. All concentration arguments are carried out after fixing $\eps$.

\section{The linear APS problem}\label{sec:linear}
\subsection{The boundary operator and its sign}
Let $\nu$ be the outward unit normal to $Y_{\eps}$ and let $S_{\nu}(v)=\nabla^{g}_{v}\nu$ for $v\in T\partial Y_{\eps}$. Our mean curvature $H_{\eps}=\operatorname{tr}S_{\nu}$ is not normalized. On the restriction of the ambient spinor bundle we use the tangential Clifford action and induced spin connection
$$
c^{\partial}(v)=c(\nu)c(v),
\qquad
\nabla^{\partial}_{v}=\nabla_{v}-\frac12 c(\nu)c(S_{\nu}(v)).
$$
If $(e_{\alpha})_{\alpha=1}^{n-1}$ is a local orthonormal tangent frame, the extrinsic tangential Dirac operator is
$$
A_{\eps}=\sum_{\alpha=1}^{n-1}c^{\partial}(e_{\alpha})\nabla^{\partial}_{e_{\alpha}}.
$$
Substituting the formula for the induced connection and using the Clifford relations gives, for a smooth ambient spinor $\psi$,
$$
A_{\eps}\gamma\psi=c(\nu)\gamma(D_{g}\psi)+\gamma(\nabla_{\nu}\psi)+\frac{H_{\eps}}{2}\gamma\psi.
$$
With these conventions the integrated spinorial Reilly identity reads
\begin{equation}\label{eq:reilly}
\int_{Y_{\eps}}\left(|\nabla\psi|^{2}+\frac{\mathrm{Scal}_{g}}{4}|\psi|^{2}-|D_{g}\psi|^{2}\right)
=\int_{\partial Y_{\eps}}\left(\Rea\ip{A_{\eps}\gamma\psi}{\gamma\psi}-\frac{H_{\eps}}{2}|\gamma\psi|^{2}\right).
\end{equation}
In the notation of Hijazi, Montiel and Zhang~\cite[Equation~(13)]{HMZhyp}, the inner normal is $-\nu$ and the normalized mean curvature is $H_{\eps}/(n-1)$. See also \cite{HMZ,HMR}. With these conventions we have
\begin{equation}\label{eq:boundarygap}
\min|\operatorname{spec}(A_{\eps})|\geq\frac{n-1}{2\eps}-C\eps\quad \text{ and }
\quad H_{\eps}=-\frac{n-1}{\eps}+O(\eps).
\end{equation}
Indeed, we fix $p_{a}\in P$ and set $d=n-1$. For $r$ smaller than the injectivity radius at $p_{a}$, we consider the map
$$F_{r}:\mathbb{S}^{d}\longrightarrow\partial B_{r}(p_{a}),\qquad F_{r}(\theta)=\exp_{p_{a}}(r\theta),$$
where we have identified $T_{p_{a}}M$ with $\R^{n}$ by means of an orthonormal basis. We write $F_{r}^{*}g=r^{2}h_{r}$ and denote by $h_{0}$ the standard metric on $\mathbb{S}^{d}$. In geodesic normal coordinates, for $X,Y\in T_{\theta}\mathbb{S}^{d}$, we have
$$h_{r}(X,Y)=\sum_{i,j=1}^{n}g_{ij}(r\theta)X^{i}Y^{j}.$$
In fact, in these coordinates the differential of $F_{r}$ maps $X$ to $rX$. Moreover, since $g_{ij}(0)=\delta_{ij}$ and $\partial_{k}g_{ij}(0)=0$, Taylor's formula gives
$$h_{r}=h_{0}+r^{2}k_{r},$$
where $k_{r}$ is a smooth family of symmetric tensors up to $r=0$. In particular,
$$\|h_{r}-h_{0}\|_{C^{2}(\mathbb{S}^{d})}\leq Cr^{2},\qquad
\|\partial_{r}h_{r}\|_{C^{0}(\mathbb{S}^{d})}\leq Cr.$$

We first compute the mean curvature $H_{\eps}$. By the Gauss lemma the metric in polar coordinates is $dr^{2}+r^{2}h_{r}$ and since the outward unit normal to $Y_{\eps}$ is $-\partial_{r}$, we obtain
\begin{align*}
H_{\eps}\circ F_{\eps}&=-\frac{1}{2}\left.\operatorname{tr}_{r^{2}h_{r}}\big(\partial_{r}(r^{2}h_{r})\big)\right|_{r=\eps}\\
&=-\frac{d}{\eps}-\frac{1}{2}\left.\operatorname{tr}_{h_{r}}(\partial_{r}h_{r})\right|_{r=\eps}=-\frac{d}{\eps}+O(\eps).
\end{align*}

We now turn to the estimate on the spectrum. Let $D^{\partial}_{\eps,a}$ be the intrinsic Dirac operator of $\partial B_{\eps}(p_{a})$ endowed with the induced metric and spin structure. Recall that, up to the choice of sign, the hypersurface Dirac operator acting on the restriction of the ambient spinor bundle is identified with $D^{\partial}_{\eps,a}$ if $d$ is even and with $D^{\partial}_{\eps,a}\oplus(-D^{\partial}_{\eps,a})$ if $d$ is odd, see \cite{HMZhyp}. In particular, it suffices to estimate the absolute values of the eigenvalues of $D^{\partial}_{\eps,a}$.
Assume first that $d\geq 2$. Since the scalar curvature depends smoothly on the metric, its inverse and its derivatives up to order two, the above estimate on $h_{r}$ gives
$$\|\mathrm{Scal}_{h_{\eps}}-d(d-1)\|_{C^{0}(\mathbb{S}^{d})}\leq C\eps^{2}.$$
Taking into account that the induced metric pulls back to $\eps^{2}h_{\eps}$, we get
$$\min_{\partial B_{\eps}(p_{a})}\mathrm{Scal}_{\partial B_{\eps}(p_{a})}
\geq\frac{d(d-1)}{\eps^{2}}-C.$$
By Friedrich's inequality~\cite{Friedrich} on the closed $d$-dimensional hypersurface we get, for each eigenvalue $\lambda$ of $D^{\partial}_{\eps,a}$,
$$
\lambda^{2}\geq\frac{d}{4(d-1)}
\min_{\partial B_{\eps}(p_{a})}\mathrm{Scal}_{\partial B_{\eps}(p_{a})}
\geq\frac{d^{2}}{4\eps^{2}}-C.
$$
Hence, for $\eps$ sufficiently small,
$$|\lambda|\geq\frac{d}{2\eps}\left(1-\frac{4C\eps^{2}}{d^{2}}\right)^{1/2}
\geq\frac{d}{2\eps}-C'\eps.$$

It remains to consider $d=1$. Let $L_{\eps}$ denote the length of $\partial B_{\eps}(p_{a})$. From the expansion of $h_{\eps}$ we have
$$L_{\eps}=\eps\int_{\mathbb{S}^{1}}\dd\sigma_{h_{\eps}}
=2\pi\eps(1+O(\eps^{2})).$$
The induced spin structure extends over the disk and is therefore the bounding spin structure. The spinors on the circle are antiperiodic in a parallel frame on the universal cover. The spectrum is $\{2\pi(k+1/2)/L_{\eps}:k\in\Z\}$, see \cite[Section~3]{BarSpin}. Its least absolute value is
$$\frac{\pi}{L_{\eps}}=\frac{1}{2\eps}+O(\eps).$$
This proves \eqref{eq:boundarygap} also in dimension two. Since the set of punctures is finite, the constants can be chosen independently of $a$.
In particular $\ker A_{\eps}=0$ for all sufficiently small $\eps$. We consider then the realization $D_{\eps}$ of $D_{g}$ with domain
$$
\Dom D_{\eps}=\{\psi\in H^{1}(Y_{\eps}): P_{\eps}^{+}\gamma\psi=0\}.
$$
The admissible traces lie in the negative spectral subspace of $A_{\eps}$. To see the role of the condition on the kernel, recall that $A_{\eps}c(\nu)=-c(\nu)A_{\eps}$, see \cite[Proposition~1]{HMZhyp}. Thus $c(\nu)$ maps the negative spectral subspace onto the positive one. By Green's formula the traces for the adjoint must be orthogonal to this latter space, so they can have only negative and zero modes.

More precisely, the negative APS condition is elliptic and its adjoint is obtained by adjoining $\ker A_{\eps}$ to the admissible traces, by B\"ar and Ballmann~\cite[Example~5.12]{BB}. The two conditions therefore coincide. Their boundary regularity and self-adjointness results identify the adjoint domain with $\Dom D_{\eps}$ and give density of smooth spinors satisfying the APS condition in the graph norm, see \cite[Theorems~4.9--4.11]{BB}. For fixed $\eps$ this domain with its graph norm embeds continuously into $H^{1}(Y_{\eps})$ and hence compactly into $L^{2}(Y_{\eps})$. It follows that $D_{\eps}$ has compact resolvent.

\subsection{A uniform estimate in the graph norm}
\begin{lemma}\label{lem:uniformH1}
For all sufficiently small $\eps$,
\begin{equation}\label{eq:uniformH1}
\|\psi\|_{H^{1}(Y_{\eps})}\leq C\bigl(\|D_{\eps}\psi\|_{2}+\|\psi\|_{2}\bigr),
\qquad \psi\in\Dom D_{\eps},
\end{equation}
with $C$ independent of $\eps$.
\end{lemma}
\begin{proof}
We first prove the estimate for smooth spinors satisfying the APS condition. Throughout the argument the constant $C$ is independent of the radii of the deleted balls. Let $ \mathcal{A}_{\eps,a}=B_{2\eps}(p_{a})\setminus B_{\eps}(p_{a})$. In geodesic normal coordinates centered at $p_{a}$, we rescale $x=\eps y$ so that the rescaled metric on the fixed annulus $B_{2}\setminus B_{1}$ is uniformly comparable, with its first derivatives, to the Euclidean metric. The ordinary trace theorem on that annulus then gives, after rescaling back,
\begin{equation}\label{eq:scaledtrace}
\eps\|\gamma\psi\|_{L^{2}(\partial B_{\eps}(p_{a}))}^{2}
\leq C\left(\|\psi\|_{L^{2}(\mathcal{A}_{\eps,a})}^{2}+
\eps^{2}\|\nabla\psi\|_{L^{2}(\mathcal{A}_{\eps,a})}^{2}\right).
\end{equation}
This estimate applies componentwise in a local spin frame. The connection terms introduced by the frame are uniformly bounded and can be absorbed in the right-hand side.

Since $P_{\eps}^{+}\gamma\psi=0$, the spectral theorem and \eqref{eq:boundarygap} give, on each component of $\partial Y_{\eps}$,
$$
\int_{\partial B_{\eps}(p_{a})}\Rea\ip{A_{\eps}\gamma\psi}{\gamma\psi} \leq\left(-\frac{n-1}{2\eps}+C\eps\right)
\|\gamma\psi\|_{L^{2}(\partial B_{\eps}(p_{a}))}^{2}.
$$
For the outward unit normal $\nu=-\partial_{r}$ along $\partial B_{\eps}(p_{a})$, the mean curvature expansion in \eqref{eq:boundarygap} reads
$$
H_{\eps}=-\frac{n-1}{\eps}+O(\eps),
$$
where the remainder is uniform on each boundary component and independent of $a$. In particular,
$$
-\frac{H_{\eps}}{2}\leq\frac{n-1}{2\eps}+C\eps.
$$
Multiplying this inequality by $|\gamma\psi|^{2}$ and integrating over $\partial B_{\eps}(p_{a})$, we obtain
$$
-\frac{1}{2}\int_{\partial B_{\eps}(p_{a})}
H_{\eps}|\gamma\psi|^{2}\dd\sigma_{g}
\leq\left(\frac{n-1}{2\eps}+C\eps\right)
\|\gamma\psi\|_{L^{2}(\partial B_{\eps}(p_{a}))}^{2}.
$$
Adding the estimates for the two boundary terms gives
\begin{align*}
\int_{\partial B_{\eps}(p_{a})}\left(\Rea\ip{A_{\eps}\gamma\psi}{\gamma\psi}-\frac{H_{\eps}}{2}|\gamma\psi|^{2}\right)\dd\sigma_{g}&\leq\left(-\frac{n-1}{2\eps}+C\eps\right)\|\gamma\psi\|_{L^{2}(\partial B_{\eps}(p_{a}))}^{2}\\
&\quad+\left(\frac{n-1}{2\eps}+C\eps\right)\|\gamma\psi\|_{L^{2}(\partial B_{\eps}(p_{a}))}^{2}\\
&\leq C\eps\|\gamma\psi\|_{L^{2}(\partial B_{\eps}(p_{a}))}^{2}.
\end{align*}
Thus, the contribution of order $\eps^{-1}$ coming from the mean curvature is compensated by the lower bound on the absolute value of the negative eigenvalues of $A_{\eps}$.

The boundary is the disjoint union
$$
\partial Y_{\eps}=\bigsqcup_{a=1}^{m}\partial B_{\eps}(p_{a}).
$$
The integrated spinorial Reilly identity \eqref{eq:reilly} therefore gives
\begin{align*}
\|\nabla\psi\|_{L^{2}(Y_{\eps})}^{2}&=\|D_{\eps}\psi\|_{L^{2}(Y_{\eps})}^{2}
-\frac{1}{4}\int_{Y_{\eps}}\mathrm{Scal}_{g}
|\psi|^{2}\dd v_{g}\\
&\quad+\sum_{a=1}^{m}\int_{\partial B_{\eps}(p_{a})}
\left(\Rea\ip{A_{\eps}\gamma\psi}{\gamma\psi}
-\frac{H_{\eps}}{2}|\gamma\psi|^{2}\right)\dd\sigma_{g}.
\end{align*}
Since $g$ is a fixed smooth metric on the compact manifold $M$, we have
$$
-\frac{1}{4}\int_{Y_{\eps}}\mathrm{Scal}_{g}
|\psi|^{2}\dd v_{g}
\leq\frac{1}{4}\|\mathrm{Scal}_{g}\|_{L^{\infty}(M)}
\|\psi\|_{L^{2}(Y_{\eps})}^{2}.
$$
Using the estimate of the boundary integrals, we obtain
\begin{align*}
\|\nabla\psi\|_{L^{2}(Y_{\eps})}^{2}
&\leq\|D_{\eps}\psi\|_{L^{2}(Y_{\eps})}^{2}
+C\|\psi\|_{L^{2}(Y_{\eps})}^{2}\\
&\quad+C\eps\sum_{a=1}^{m}
\|\gamma\psi\|_{L^{2}(\partial B_{\eps}(p_{a}))}^{2}.
\end{align*}

Applying \eqref{eq:scaledtrace} on each annulus $\mathcal{A}_{\eps,a}$ gives
\begin{align*}
\eps\sum_{a=1}^{m}
\|\gamma\psi\|_{L^{2}(\partial B_{\eps}(p_{a}))}^{2}
&\leq C\sum_{a=1}^{m}
\|\psi\|_{L^{2}(\mathcal{A}_{\eps,a})}^{2}\\
&\quad+C\eps^{2}\sum_{a=1}^{m}
\|\nabla\psi\|_{L^{2}(\mathcal{A}_{\eps,a})}^{2}.
\end{align*}
Since the points $p_{1},\ldots,p_{m}$ are distinct, we can choose $\eps_{0}>0$ sufficiently small so that the balls $B_{2\eps}(p_{a})$ are pairwise disjoint for every $0<\eps<\eps_{0}$. In particular, the annuli $\mathcal{A}_{\eps,a}$ are pairwise disjoint subsets of $Y_{\eps}$. Therefore,
$$
\sum_{a=1}^{m}
\|\psi\|_{L^{2}(\mathcal{A}_{\eps,a})}^{2}
\leq\|\psi\|_{L^{2}(Y_{\eps})}^{2}
$$
and
$$
\sum_{a=1}^{m}
\|\nabla\psi\|_{L^{2}(\mathcal{A}_{\eps,a})}^{2}
\leq\|\nabla\psi\|_{L^{2}(Y_{\eps})}^{2}.
$$
Combining these bounds, we obtain
$$
\|\nabla\psi\|_{2}^{2}
\leq\|D_{\eps}\psi\|_{2}^{2}
+C\|\psi\|_{2}^{2}
+C\eps^{2}\|\nabla\psi\|_{2}^{2},
$$
where, from now on, the $L^{2}$ norms are taken over $Y_{\eps}$.

Since $C$ is independent of $\eps$, we may decrease $\eps_{0}$ so that $C\eps_{0}^{2}\leq 1/2$. For every $0<\eps<\eps_{0}$ we then have
$$
\frac{1}{2}\|\nabla\psi\|_{2}^{2}
\leq(1-C\eps^{2})\|\nabla\psi\|_{2}^{2}
\leq\|D_{\eps}\psi\|_{2}^{2}
+C\|\psi\|_{2}^{2}.
$$
Adding $\|\psi\|_{2}^{2}$ to the resulting estimate for $\|\nabla\psi\|_{2}^{2}$, we conclude that
$$
\|\psi\|_{H^{1}(Y_{\eps})}^{2}
\leq 2\|D_{\eps}\psi\|_{2}^{2}
+C\|\psi\|_{2}^{2},
$$
which gives \eqref{eq:uniformH1} upon taking the square root.

Finally, for fixed $\eps$ approximate $\psi\in\Dom D_{\eps}$ in the graph norm by smooth spinors satisfying the APS condition, as recalled above. The estimate just proved, applied to differences, makes the approximating sequence Cauchy in $H^{1}(Y_{\eps})$. Its limit in $L^{2}$ is $\psi$, so passing to the limit proves \eqref{eq:uniformH1} on the whole domain with the same constant.
\end{proof}

\subsection{Extension and invertibility}
We will use an extension across the balls two times with two different norms. First we need a uniform $H^{1}$ estimate in order to pass to a limit on the closed manifold.  This estimate will then be interpolated with an $L^{2}$ estimate in order to obtain a uniform bound on the natural variational space of $D_{\eps}$.
 
\begin{lemma}\label{lem:ext}
For all sufficiently small $\eps>0$ there is a linear extension $\mathcal{E}_{\eps}:L^{2}(Y_{\eps})\to L^{2}(M)$ such that $\mathcal{E}_{\eps}\psi=\psi$ on $Y_{\eps}$ and
\begin{equation}\label{eq:uniformextension}
\begin{aligned}
\|\mathcal{E}_{\eps}\psi\|_{L^{2}(M)}
&\leq C\|\psi\|_{L^{2}(Y_{\eps})},\\
\|\mathcal{E}_{\eps}\psi\|_{H^{1}(M)}
&\leq C\|\psi\|_{H^{1}(Y_{\eps})}\qquad\text{if }\psi\in H^{1}(Y_{\eps}).
\end{aligned}
\end{equation}
The constant $C$ is independent of $\eps$.
\end{lemma}
\begin{proof}
We use the scalar extension on a fixed annulus in the proof of \cite[Proposition~A.1]{Jing}. Taking the outer ball to be the unit ball and the hole to have radius $1/2$, then dilating by two, we obtain a linear extension $E:H^{1}(A)\to H^{1}(B_{2})$, $A=B_{2}\setminus\overline{B}_{1}$, such that
$$
\|Eu\|_{L^{2}(B_{1})}\leq C\|u\|_{L^{2}(A)},\qquad
\|\partial Eu\|_{L^{2}(B_{1})}\leq C\|\partial u\|_{L^{2}(A)}.
$$
The second estimate follows in that construction by extending the mean constantly and applying the Poincar\'e inequality to the mean-zero part. The first estimate allows us to extend the same operator by density to $L^{2}(A)$.

For $v$ on $\eps A$ put $u(y)=v(\eps y)$ and $\mathcal{E}_{\eps}^{\mathrm{loc}}v(x)=(Eu)(x/\eps)$. Changing variables in each estimate yields
\begin{align*}
\|\mathcal{E}_{\eps}^{\mathrm{loc}}v\|_{L^{2}(B_{\eps})}^{2}&=\eps^{n}\|Eu\|_{L^{2}(B_{1})}^{2}\leq C\eps^{n}\|u\|_{L^{2}(A)}^{2}=C\|v\|_{L^{2}(\eps A)}^{2},\\
\|\partial \mathcal{E}_{\eps}^{\mathrm{loc}}v\|_{L^{2}(B_{\eps})}^{2}&=\eps^{n-2}\|\partial Eu\|_{L^{2}(B_{1})}^{2}\leq C\eps^{n-2}\|\partial u\|_{L^{2}(A)}^{2}=C\|\partial v\|_{L^{2}(\eps A)}^{2}.
\end{align*}

For each $a$ choose normal coordinates and a smooth orthonormal spin frame $(e_{\alpha})$ on a fixed neighborhood of $p_{a}$. In these coordinates $\mathcal{A}_{\eps,a}$ corresponds to $\eps A$. Writing $\psi=\sum_{\alpha}v^{\alpha}e_{\alpha}$ on this annulus, we set
$$
\mathcal{E}_{\eps}\psi=\sum_{\alpha}(\mathcal{E}_{\eps}^{\mathrm{loc}}v^{\alpha})e_{\alpha}
\quad\text{on } B_{\eps}(p_{a}),
\qquad \mathcal{E}_{\eps}\psi=\psi\quad\text{on }Y_{\eps}.
$$
The metrics and volume densities are uniformly comparable to their Euclidean counterparts in the fixed charts. The first estimate therefore gives the $L^{2}$ bound after summing over the components and the disjoint annuli. For $\psi\in H^{1}$ the two traces agree on each sphere, so the extension is in $H^{1}(M)$.

To estimate its covariant derivative, write the spin connection in each frame as $\partial+\Gamma$, where $\Gamma$ is bounded independently of $\eps$. The two rescaled estimates give
\begin{align*}
\|\nabla\mathcal{E}_{\eps}\psi\|_{L^{2}(B_{\eps}(p_{a}))}
&\leq C\bigl(\|\partial \mathcal{E}_{\eps}^{\mathrm{loc}}v\|_{L^{2}(B_{\eps})}
+\|\mathcal{E}_{\eps}^{\mathrm{loc}}v\|_{L^{2}(B_{\eps})}\bigr)\\
&\leq C\bigl(\|\partial v\|_{L^{2}(\eps A)}+\|v\|_{L^{2}(\eps A)}\bigr)
\leq C'\|\psi\|_{H^{1}(\mathcal{A}_{\eps,a})},
\end{align*}
where $v=(v^{\alpha})$. Squaring and summing over the disjoint annuli proves the second estimate in \eqref{eq:uniformextension}.
\end{proof}

\begin{proposition}\label{prop:inverseL2}
Under \eqref{eq:closedinvertible}, there are $c,\eps_{0}>0$ such that
\begin{equation}\label{eq:L2gap}
\|D_{\eps}\psi\|_{2}\geq c\|\psi\|_{2}
\quad(0<\eps<\eps_{0},\ \psi\in\Dom D_{\eps}).
\end{equation}
Consequently $D_{\eps}$ is invertible.
\end{proposition}
\begin{proof}
Assume by contradiction that \eqref{eq:L2gap} fails. Taking $c=1/j$ and successively decreasing the upper bound on the radius, we find $\eps_{j}\downarrow 0$ and, after normalization, $\psi_{j}\in\Dom D_{\eps_{j}}$ such that
$$
\|\psi_{j}\|_{L^{2}(Y_{\eps_{j}})}=1,\qquad
\|D_{\eps_{j}}\psi_{j}\|_{L^{2}(Y_{\eps_{j}})}<1/j.
$$
In order to apply compactness on a fixed manifold we use the extension developed in Lemma \ref{lem:ext}. So we set $\widetilde{\psi}_{j}=\mathcal{E}_{\eps_{j}}\psi_{j}$. By \eqref{eq:uniformextension} and Lemma~\ref{lem:uniformH1},
$$
\|\widetilde{\psi}_{j}\|_{H^{1}(M)}
\leq C\|\psi_{j}\|_{H^{1}(Y_{\eps_{j}})}
\leq C(1+1/j).
$$
By weak compactness and the Rellich theorem, after passing to a subsequence, $\widetilde{\psi}_{j}$ converges to some $\psi_{\infty}$ weakly in $H^{1}(M)$ and strongly in $L^{2}(M)$.

Let $U_{j}=M\setminus Y_{\eps_{j}}$. Although the extensions are arbitrary inside the holes subject to the above bound, we have
$$
\int_{U_{j}}|\widetilde{\psi}_{j}|^{2}\dd v_{g}
\leq 2\|\widetilde{\psi}_{j}-\psi_{\infty}\|_{L^{2}(M)}^{2}
+2\int_{U_{j}}|\psi_{\infty}|^{2}\dd v_{g}\longrightarrow0.
$$
Indeed, the first term tends to zero by strong convergence and the second by absolute continuity of the integral since $\operatorname{Vol}_{g}(U_{j})\to0$. It follows that
$$
\|\psi_{\infty}\|_{L^{2}(M)}^{2}
=\lim_{j\to\infty}\left(1+\int_{U_{j}}|\widetilde{\psi}_{j}|^{2}
\dd v_{g}\right)=1.
$$

Since we have no equation for the extensions inside $U_{j}$, we let $\varphi\in C^{\infty}_{c}(M\setminus P,\Sig)$ fixed. For large $j$ its support lies in the interior of $Y_{\eps_{j}}$, since it has positive distance from $P$. Green's formula gives
\begin{align*}
\int_{M}\Rea\ip{\widetilde{\psi}_{j}}{D_{g}\varphi}\dd v_{g}
&=\int_{Y_{\eps_{j}}}\Rea\ip{D_{\eps_{j}}\psi_{j}}{\varphi}\dd v_{g}.
\end{align*}
The absolute value of the right-hand side is at most $j^{-1}\|\varphi\|_{L^{2}(M)}$. Passing to the limit on the left gives $D_{g}\psi_{\infty}=0$ distributionally on $M\setminus P$. Now $\psi_{\infty}\in H^{1}(M)$, so its distributional Dirac derivative on all of $M$ belongs to $L^{2}(M)$. Since $P$ has measure zero,
$$
\|D_{g}\psi_{\infty}\|_{L^{2}(M)}^{2}
=\int_{M\setminus P}|D_{g}\psi_{\infty}|^{2}\dd v_{g}=0.
$$
This contradicts \eqref{eq:closedinvertible} and the normalization of $\psi_{\infty}$.

Finally, \eqref{eq:L2gap} excludes zero as an eigenvalue. Therefore, by self-adjointness and compact resolvent we have that every finite spectral point is an eigenvalue and thus $D_{\eps}$ is invertible. Applying \eqref{eq:uniformH1} to $D_{\eps}^{-1}f$ gives
$$
\|D_{\eps}^{-1}f\|_{H^{1}(Y_{\eps})}
\leq C\bigl(\|f\|_{2}+\|D_{\eps}^{-1}f\|_{2}\bigr)
\leq C(1+c^{-1})\|f\|_{2}.
$$

\end{proof}

\subsection{The inverse on the critical spaces}
Throughout this subsection we fix $\eps>0$ sufficiently small so that Proposition~\ref{prop:inverseL2} holds and let $Y=Y_{\eps}$. The estimate of the full $W^{1,q}$ norm that we prove below is for this fixed domain. We will give a separate proof of the uniform estimates in $L^{p}$ and $E_{\eps}$. Our aim is to extend the inverse of $D_{\eps}$ to data in $L^{q}(Y)$. Indeed, if $\psi\in L^{p}(Y)$, then $|\psi|^{p-2}\psi\in L^{q}(Y)$ since $(p-1)q=p$. Conversely, the relation $1/q-1/p=1/n$ gives the continuous embedding $W^{1,q}(Y)\hookrightarrow L^{p}(Y)$.

For $1<s<\infty$, denote the trace space of $W^{1,s}(Y)$ by
$$
\mathcal{T}_{s}=W^{1-1/s,s}(\partial Y)=B^{1-1/s}_{s,s}(\partial Y),
$$
The trace map $\gamma:W^{1,s}(Y)\to\mathcal{T}_{s}$ is continuous and surjective. The spectral projection $P_{\eps}^{+}$ has order zero and thus acts continuously on $\mathcal{T}_{s}$. Consequently,
$$
W^{1,s}_{\APS}(Y)=
\{v\in W^{1,s}(Y):P_{\eps}^{+}\gamma v=0\}
$$
is a closed subspace of $W^{1,s}(Y)$.

The range of the projection $P_{\eps}^{-}$ onto the admissible traces is the kernel of our boundary operator $P_{\eps}^{+}$. This is the elliptic spectral condition of \cite[Example~5.12]{BB}, also discussed after Definition~D.2 in \cite{Nguyen}.

We use Nguyen's estimate~\cite[Theorem~D.1(i), equation~(D.8)]{Nguyen}. The Dirac operator has order one, the boundary projection has order zero and acts only on the trace. Thus $m=1$ and $\kappa=0$ in that theorem. Taking both regularity indices equal to zero requires only $1>1/s$. The boundary term in (D.8) is the $\mathcal{T}_{s}$ norm of $P_{\eps}^{+}\gamma v$. It vanishes for admissible spinors, giving
\begin{equation}\label{eq:graph}
\|v\|_{W^{1,s}(Y)}\leq C_{\eps,s}\bigl(\|D_{g}v\|_{L^{s}(Y)}+\|v\|_{L^{s}(Y)}\bigr),\qquad v\in W^{1,s}_{\APS}(Y).
\end{equation}
If $D_{g}v$ is smooth up to the boundary and $v$ satisfies this condition, applying the same theorem at every positive integer regularity index gives $v\in C^{\infty}(\overline{Y})$. In particular, every element of the kernel in $W^{1,s}_{\APS}(Y)$ belongs to $\Dom D_{\eps}$ and hence vanishes by Proposition~\ref{prop:inverseL2}.

\begin{proposition}\label{prop:criticalinverse}
Let $K_{\eps}=D_{\eps}^{-1}$ and equip $E_{\eps}$ with the norm $\|v\|_{E_{\eps}}=\||D_{\eps}|^{1/2}v\|_{2}$. The inverse extends uniquely to a symmetric operator in the real $L^{q}$--$L^{p}$ duality pairing, with
\begin{equation}\label{eq:criticalinverse}
K_{\eps}:L^{q}(Y)\longrightarrow W^{1,q}_{\APS}(Y)\cap E_{\eps},
\quad
\|K_{\eps}f\|_{W^{1,q}}\leq C_{\eps}\|f\|_{q}.
\end{equation}
There exists $C_{S}>0$, independent of small $\eps$, such that
\begin{equation}\label{eq:uniformcritical}
\|w\|_{p}\leq C_{S}\|w\|_{E_{\eps}},\qquad
\|K_{\eps}f\|_{E_{\eps}}\leq C_{S}\|f\|_{q},\qquad
\|K_{\eps}f\|_{p}\leq C_{S}^{2}\|f\|_{q}.
\end{equation}
\end{proposition}
\begin{proof}
Since the kernel is trivial, \cite[Remark~D.1]{Nguyen} allows us to omit the $L^{q}$ term in \eqref{eq:graph} for $s=q$. Thus
$$
\|v\|_{W^{1,q}}\leq C_{\eps}\|D_{g}v\|_{q},
\qquad v\in W^{1,q}_{\APS}(Y).
$$

Let $f_{j}\in C^{\infty}(\overline{Y})$ converge to $f$ in $L^{q}(Y)$. Using the $L^{2}$ inverse we can define $v_{j}=K_{\eps}f_{j}$, that is smooth up to the boundary by the preceding regularity result. Applying the last estimate to the difference of two such solutions yields
$$
\|v_{j}-v_{k}\|_{W^{1,q}}\leq C_{\eps}\|f_{j}-f_{k}\|_{q}.
$$
Hence $v_{j}$ converges in $W^{1,q}_{\APS}(Y)$ to a solution of $D_{g}v=f$. Uniqueness follows from the triviality of the kernel. For $f\in L^{2}(Y)$ this solution agrees with the original inverse since $H^{1}(Y)\subset W^{1,q}(Y)$. The Sobolev embedding gives $\|K_{\eps}f\|_{p}\leq C_{\eps}\|f\|_{q}$.

We now show how to make the $L^{p}$ estimate independent of $\eps$. By \eqref{eq:uniformH1} and \eqref{eq:L2gap},
$$
\|w\|_{H^{1}(Y)}\leq C\|D_{\eps}w\|_{2},\qquad w\in\Dom D_{\eps}.
$$
We use $\|D_{\eps}w\|_{2}$ as the norm on $\Dom D_{\eps}$. Lemma~\ref{lem:ext} gives uniform bounds for the same operator $\mathcal{E}_{\eps}$ from $L^{2}(Y)$ to $L^{2}(M)$ and from $\Dom D_{\eps}$ to $H^{1}(M)$. Interpolating these two maps at $1/2$ gives
$$
\|\mathcal{E}_{\eps}w\|_{H^{1/2}(M)}
\leq C\|w\|_{[L^{2}(Y),\Dom D_{\eps}]_{1/2}}.
$$
To identify the norm on the right, write $w=\sum_{k}w_{k}\varphi_{k}$ in an orthonormal eigenbasis of $D_{\eps}$ with eigenvalues $\mu_{k}$. The two endpoint norms have squares $\sum_{k}|w_{k}|^{2}$ and $\sum_{k}|\mu_{k}|^{2}|w_{k}|^{2}$. By complex interpolation of weighted $\ell^{2}$ spaces, the square of the intermediate norm is $\sum_{k}|\mu_{k}||w_{k}|^{2}=\|w\|_{E_{\eps}}^{2}$, see \cite[Theorem~3.1 and Remark~3.6]{CHM} and the corrigendum cited there. Applying the Sobolev inequality on the fixed closed manifold $M$ now gives
$$
\|w\|_{L^{p}(Y)}
\leq\|\mathcal{E}_{\eps}w\|_{L^{p}(M)}
\leq C\|\mathcal{E}_{\eps}w\|_{H^{1/2}(M)}
\leq C_{S}\|w\|_{E_{\eps}}.
$$

For the second estimate consider the continuous symmetric form
$$
\mathfrak{q}_{\eps}(v,w)=\bigl(\sgn(D_{\eps})|D_{\eps}|^{1/2}v,
|D_{\eps}|^{1/2}w\bigr)_{L^{2},\R}.
$$
Here $(\cdot,\cdot)_{L^{2},\R}$ denotes the real part of the $L^{2}$ inner product. On an eigenspinor of eigenvalue $\mu_{k}$, $\sgn(D_{\eps})$ acts by multiplication by $\mu_{k}/|\mu_{k}|$. Since $\sgn(D_{\eps})$ is an isometric involution, the supremum of $|\mathfrak{q}_{\eps}(v,w)|$ over $\|w\|_{E_{\eps}}=1$ equals $\|v\|_{E_{\eps}}$. Indeed, for $v\neq0$ one can take $w=\sgn(D_{\eps})v/\|v\|_{E_{\eps}}$. For smooth $f$, the spectral expansion gives
$$
\mathfrak{q}_{\eps}(K_{\eps}f,w)=\int_{Y}\Rea\ip{f}{w}\dd v_{g}.
$$
Hence $\|K_{\eps}f\|_{E_{\eps}}\leq C_{S}\|f\|_{q}$ by H\"older's inequality. Applying this to differences of smooth approximations of $f\in L^{q}$ gives convergence in $E_{\eps}$. The limit agrees with the one in \eqref{eq:criticalinverse}, since both convergences imply convergence in $L^{p}$ for fixed $\eps$. The last estimate of \eqref{eq:uniformcritical} follows by composition. Finally, symmetry follows from the self-adjointness of the $L^{2}$ inverse by approximating both arguments in $L^{q}$ by smooth spinors.
\end{proof}

By construction and uniqueness, the identities
$$
D_{g}K_{\eps}f=f\quad(f\in L^{q}(Y)),
\qquad
K_{\eps}D_{g}w=w\quad(w\in W^{1,q}_{\APS}(Y))
$$
hold for the differential expression and the extended inverse. In particular $w\in E_{\eps}$ and $\mathfrak{q}_{\eps}(w,w)=\int_{Y}\Rea\ip{D_{g}w}{w}\dd v_{g}$ for such $w$. We henceforth use
$$
J_{\eps}(w)=\frac12\mathfrak{q}_{\eps}(w,w)-\frac1p\|w\|_{p}^{p},
\qquad w\in E_{\eps}.
$$
This extends the primal energy defined in the introduction on $W^{1,q}_{\APS}(Y)$.

\section{Harmonic filling and boundary exclusion}\label{sec:boundary}
We fix $\eps>0$ sufficiently small and write $Y=Y_{\eps}$ throughout this section and the next. We begin the proof of Theorem~\ref{thm:profiles} by eliminating concentration phenomena near $\partial Y$. This requires a Liouville type result for solutions in the upper half-space.

The APS condition is imposed on the whole boundary, whereas the analysis of concentration takes place near a single point. In order to have a global understanding of the concentration profile, we first extend the sequence across the deleted balls so that the rescaling can be performed on $M$. The extension in Lemma~\ref{lem:ext} controls the Sobolev norm but gives no equation inside the balls. Here we need the extension to be harmonic there. We will show that for a weakly null APS sequence this can be achieved by a correction tending to zero in $W^{1,q}(Y)$.

The following elementary estimates will be used both for the filling correction and for the splitting of densities and nonlinearities on subsets that vary along a sequence.

\begin{lemma}\label{lem:nonlinearsplitting}
Let $S$ be a measurable subset of the domain of two $L^{p}$ spinors $v,w$. Then
\begin{align}
\|F_{p}(v)-F_{p}(w)\|_{L^{q}(S)}
&\leq C(\|v\|_{L^{p}(S)}+\|w\|_{L^{p}(S)})^{p-2}\|v-w\|_{L^{p}(S)},\label{eq:nonlinearcontinuity}\\
\big\||v|^{p}-|w|^{p}\big\|_{L^{1}(S)}
&\leq C(\|v\|_{L^{p}(S)}+\|w\|_{L^{p}(S)})^{p-1}\|v-w\|_{L^{p}(S)}.\label{eq:densitycontinuity}
\end{align}
For two spinors $h,b$ set
\begin{align*}
\mathcal{I}(h,b)&=F_{p}(h+b)-F_{p}(h)-F_{p}(b),\\
\mathcal{M}(h,b)&=|h+b|^{p}-|h|^{p}-|b|^{p}.
\end{align*}
If $\|h\|_{p}+\|b\|_{p}\leq L$, then for every such subset $S$ we have
\begin{equation}\label{eq:interaction}
\|\mathcal{I}(h,b)\|_{L^{q}(S)}
+\|\mathcal{M}(h,b)\|_{L^{1}(S)}
\leq C_{L}\min\{\|h\|_{L^{p}(S)},\|b\|_{L^{p}(S)}\}.
\end{equation}
\end{lemma}
\begin{proof}
Since $p>2$, integrating the differential of the maps $F_{p}$ and $v\mapsto |v|^{p}$ on each spinor fiber gives
\begin{align}
|F_{p}(v)-F_{p}(w)|&\leq C(|v|+|w|)^{p-2}|v-w|,\label{eq:pointwisenonlinear}\\
\big||v|^{p}-|w|^{p}\big|&\leq C(|v|+|w|)^{p-1}|v-w|.\notag
\end{align}
Equations~\eqref{eq:nonlinearcontinuity} and~\eqref{eq:densitycontinuity} follow from H\"older's inequality, using $1/q=(p-1)/p$. Applying these estimates to $v=h+b$ and $w=b$, and using $\|F_{p}(h)\|_{L^{q}(S)}=\|h\|_{L^{p}(S)}^{p-1}$ and $\||h|^{p}\|_{L^{1}(S)}=\|h\|_{L^{p}(S)}^{p}$, gives the bound in \eqref{eq:interaction} with $\|h\|_{L^{p}(S)}$ on the right. Interchanging $h$ and $b$ proves the estimate.
\end{proof}

\subsection{A compact correction of APS traces}
We let $\mathcal{U}=\bigcup_{a=1}^{m}B_{\eps}(p_{a})$ and identify the spinors on the two sides of $\partial \mathcal{U}=\partial Y$ by restriction of the ambient spinor bundle. We denote the trace from $\mathcal{U}$ by $\gamma_{\mathcal{U}}$ and keep $\gamma$ for the trace from $Y$. The two spaces of boundary values we wish to compare are
\begin{align*}
&P_{\eps}^{-}\mathcal{T}_{q},\\
&\qquad \qquad \text{ and }\\
&\mathcal{C}_{\mathcal{U}}=\{\gamma_{\mathcal{U}}u:u\in W^{1,q}(\mathcal{U}),\ D_{g}u=0\text{ in }\mathcal{U}\}.
\end{align*}
The first consists of the traces permitted by the APS condition. The second consists of the traces for which a harmonic extension to $\mathcal{U}$ exists.

By \cite[Theorem~D.2(i)--(iii)]{Nguyen}, applied on each ball with regularity index one and integrability exponent $q$, the space $\mathcal{C}_{\mathcal{U}}$ is closed in $\mathcal{T}_{q}$ and admits a bounded Poisson extension. Let $C_{\mathcal{U}}$ be Seeley's Calder\'on projection onto $\mathcal{C}_{\mathcal{U}}$. Composing $C_{\mathcal{U}}$ with the extension on its range gives a bounded linear operator $\mathcal{P}_{\mathcal{U}}$ such that
\begin{equation}\label{eq:Poissonmap}
\mathcal{P}_{\mathcal{U}}:\mathcal{T}_{q}\longrightarrow W^{1,q}(\mathcal{U}),
\qquad D_{g}\mathcal{P}_{\mathcal{U}}b=0,\quad
\gamma_{\mathcal{U}}\mathcal{P}_{\mathcal{U}}b=C_{\mathcal{U}}b.
\end{equation}
Thus $\mathcal{P}_{\mathcal{U}}b$ is harmonic and has trace $b$ precisely when $C_{\mathcal{U}}b=b$. For a general trace $b$, the part we remove before filling is $(I-C_{\mathcal{U}})b$.

We claim that this correction is compact on the space of APS traces. Denote by $A_{\mathcal{U}}$ the tangential Dirac operator for $\mathcal{U}$ with the convention of Section~\ref{sec:linear}. Reversing the normal changes the sign of the tangential Clifford action and leaves the induced spin connection unchanged. Hence
$$
A_{\mathcal{U}}=-A_{\eps},\qquad P_{\eps}^{-}=P_{>0}(A_{\mathcal{U}}).
$$
For Seeley's Calder\'on projection the comparison theorem of Bandara, Goffeng and Saratchandran~\cite[Section~8]{BGS} gives that $P_{>0}(A_{\mathcal{U}})-C_{\mathcal{U}}$ has order at most $-1$. We use only the resulting gain of one derivative,
\begin{equation}\label{eq:Calderoncompare}
\|(P_{\eps}^{-}-C_{\mathcal{U}})b\|_{H^{1}(\partial Y)}
\leq C_{\eps}\|b\|_{L^{2}(\partial Y)}.
\end{equation}
Indeed, the critical trace exponent is $(n-1)q/(n-q)=2$. By the trace theorem, \eqref{eq:Calderoncompare} and compactness on the closed boundary, we have
$$
\mathcal{T}_{q}\hookrightarrow L^{2}(\partial Y)
\xrightarrow{\ P_{\eps}^{-}-C_{\mathcal{U}}\ }H^{1}(\partial Y)
\hookrightarrow W^{1,q}(\partial Y)\Subset\mathcal{T}_{q}.
$$
Here we used $q<2$ for the inclusion into $W^{1,q}$ and \cite[Theorem~C.6]{Nguyen} for the last embedding. Since $(I-C_{\mathcal{U}})b=(P_{\eps}^{-}-C_{\mathcal{U}})b$ whenever $P_{\eps}^{-}b=b$, this proves the claim.

\begin{lemma}\label{lem:fillingcorrection}
Suppose $w_{j}\rightharpoonup0$ in $W^{1,q}_{\APS}(Y)$. There are $e_{j}\to0$ in $W^{1,q}(Y)$ and $W_{j}\rightharpoonup0$ in $W^{1,q}(M)$ such that
$$
W_{j}|_{Y}=w_{j}-e_{j},\qquad D_{g}W_{j}=0\text{ in }\mathcal{U}.
$$
If, in addition, $D_{g}w_{j}-F_{p}(w_{j})\to0$ in $L^{q}(Y)$, then
\begin{equation}\label{eq:filledPS}
D_{g}W_{j}-\one_{Y}F_{p}(W_{j})\longrightarrow0\quad\text{in }L^{q}(M).
\end{equation}
\end{lemma}
\begin{proof}
The boundedness of the trace operator gives
$$
g_{j}:=\gamma w_{j}\rightharpoonup0\quad\text{in}\quad
\mathcal{T}_{q}=B^{1-1/q}_{q,q}(\partial Y).
$$
The negative APS condition is $P_{\eps}^{-}g_{j}=g_{j}$. Since $C_{\mathcal{U}}$ is a projection, the error in the filling condition is
\begin{equation}\label{eq:traceerror}
h_{j}=(I-C_{\mathcal{U}})g_{j}=(P_{\eps}^{-}-C_{\mathcal{U}})g_{j}.
\end{equation}
By compactness of $P_{\eps}^{-}-C_{\mathcal{U}}$ on $\mathcal{T}_{q}$, the weak convergence of $g_{j}$ implies
$$
\|h_{j}\|_{\mathcal{T}_{q}}\longrightarrow0.
$$
We now lift this small boundary error to a small correction on $Y$.

Let $\mathcal{R}_{\mathrm{tr}}:\mathcal{T}_{q}\to W^{1,q}(Y)$ be a bounded right inverse of the trace operator. We choose
$$
e_{j}=\mathcal{R}_{\mathrm{tr}} h_{j}.
$$
Then $\|e_{j}\|_{W^{1,q}}\to0$. By \eqref{eq:traceerror},
$$
\gamma(w_{j}-e_{j})=g_{j}-h_{j}=C_{\mathcal{U}}g_{j}.
$$
By \eqref{eq:Poissonmap} this is precisely the trace from $\mathcal{U}$ of $\mathcal{P}_{\mathcal{U}}g_{j}$. Define
$$
W_{j}=\begin{cases}
w_{j}-e_{j},&\text{on }Y,\\
\mathcal{P}_{\mathcal{U}}g_{j},&\text{on }\mathcal{U}.
\end{cases}
$$
To compute the weak derivatives of $W_{j}$, integrate by parts on the two sides in a common local spin frame. The two boundary terms cancel because the traces agree and the outward normals are opposite. Thus the weak derivatives are the corresponding piecewise derivatives, which belong to $L^{q}(M)$. In particular, $W_{j}\in W^{1,q}(M)$ and $D_{g}W_{j}$ has no term supported on the interface.

The two pieces are bounded in $W^{1,q}$ by the trace and Poisson estimates. Since $g_{j}\rightharpoonup0$ and the operators used in the construction are bounded and linear, $W_{j}\rightharpoonup0$ in $W^{1,q}(M)$. By construction, $D_{g}W_{j}=0$ on $\mathcal{U}$.

It remains to compare the nonlinear equation. On $Y$ we have
\begin{align*}
D_{g}W_{j}-F_{p}(W_{j})
={}&\bigl(D_{g}w_{j}-F_{p}(w_{j})\bigr)-D_{g}e_{j}\\
&+F_{p}(w_{j})-F_{p}(w_{j}-e_{j}).
\end{align*}
The first term tends to zero by hypothesis, and the second tends to zero in $L^{q}$ since $e_{j}\to0$ in $W^{1,q}$. Sobolev embedding gives $e_{j}\to0$ in $L^{p}$, while $w_{j}$ stays bounded in $L^{p}$. By \eqref{eq:nonlinearcontinuity}, the last term also tends to zero in $L^{q}$. On $\mathcal{U}$ the equation is $D_{g}W_{j}=0$ and the coefficient $\one_{Y}$ vanishes. We have therefore proved \eqref{eq:filledPS} on all of $M$.
\end{proof}

\begin{remark}
The corrected spinor $w_{j}-e_{j}$ need no longer satisfy the APS condition. Its trace now admits a harmonic filling, and its difference from $w_{j}$ tends to zero in $L^{p}(Y)$ by Sobolev embedding. Thus the correction preserves the concentration profiles on $Y$.

\end{remark}

\subsection{The Liouville type result}
We let $H_{+}=\{(y',t)\in \R^{n}:t>0\}$ and $H_{-}=\{t<0\}$. The following whole-space formulation is the one needed after filling.

\begin{lemma}\label{lem:flatLiouville}
The only $W\in\dot{W}^{1,q}(\R^{n})\cap L^{p}(\R^{n})$ solving
\begin{equation}\label{eq:flatstep}
D_{0}W=\one_{H_{+}}|W|^{p-2}W
\end{equation}
distributionally is zero.
\end{lemma}
\begin{proof}
By Lemma~\ref{lem:BK}, $W\in W^{1,s}_{\mathrm{loc}}$ for every finite $s>1$ and has a continuous representative. The cutoff translation argument in Subsection~\ref{app:vanishingtrace}, based on Proposition~\ref{prop:interface}, gives $\int_{\partial H_{+}}|W|^{p}=0$. In particular the trace of $W$ is zero. We consider now $W_{-}$ coinciding with $W$ on $H_{-}$ and equals zero on $H_{+}$. In computing $D_{0}W_{-}$ distributionally, the boundary term is zero because it contains this trace. Thus $D_{0}W_{-}=0$ on all of $\R^{n}$ and $W_{-}\in L^{p}(\R^{n})$. By the Liouville theorem for harmonic spinors~\cite[Lemma~2.1]{BF}, we have $W_{-}=0$.

It follows that $W$ vanishes in the open half-space $H_{-}$. The equation for $W$ has the form $D_{0}W=HW$ with $H=\one_{H_{+}}|W|^{p-2}$ locally bounded. The weak unique continuation theorem for Dirac operators with a locally bounded zeroth order term gives $W=0$ on $\R^{n}$, see \cite[Theorem~2.7]{UCP}.
\end{proof}

\subsection{Excluding boundary profiles}
The boundary enters \eqref{eq:filledPS} only through $\one_{Y}$. We use the following comparison in the Bourguignon--Gauduchon trivialization, both to rescale the bubbles in Section~\ref{sec:profiles} and to construct the test family in Section~\ref{sec:coron}. In normal coordinates based on an initial oriented orthonormal frame at $a$, this trivialization is obtained by orthonormalizing the coordinate frame with the positive symmetric matrix $(g_{k\ell}(y))^{-1/2}$ and lifting the resulting frame to the spin bundle.

\begin{lemma}\label{lem:localDiraccomparison}
In geodesic normal coordinates $y$ at $a\in M$ and the Bourguignon--Gauduchon spin frame, there exist $r_{*}>0$ and $C>0$, independent of $a$ and the initial orthonormal frame, such that for $|y|<r_{*}$,
$$
D_{g}=D_{0}+\sum_{k=1}^{n}A_{a}^{k}(y)\partial_{y_{k}}+B_{a}(y),
\qquad
|A_{a}^{k}(y)|\leq C|y|^{2},\quad |B_{a}(y)|\leq C|y|.
$$
For $v\in W^{1,q}(B_{r_{*}})$, let $\partial v$ denote the weak derivatives of its components in this frame. Then for almost every $y\in B_{r_{*}}$,
\begin{equation}\label{eq:normalDiracerror}
|(D_{g}-D_{0})v(y)|
\leq C\bigl(|y|^{2}|\partial v(y)|+|y||v(y)|\bigr).
\end{equation}
In the same trivialization the ordinary and covariant derivatives satisfy
$$
|\partial v(y)|\leq C\bigl(|\nabla v(y)|+|y||v(y)|\bigr),
\qquad
|\nabla v(y)|\leq C\bigl(|\partial v(y)|+|y||v(y)|\bigr).
$$
The volume density $\mathcal{J}_{a}$, defined by $\dd v_{g}=\mathcal{J}_{a}(y)\dd y$, satisfies
$$
|\mathcal{J}_{a}(y)-1|\leq C|y|^{2},\qquad
\frac{1}{2}\leq \mathcal{J}_{a}(y)\leq 2.
$$
\end{lemma}
The local Dirac expansion is precisely the one in Sire and Xu~\cite[Sections~3.2--3.3, in particular equation~(3.6)]{SireXu}; see also \cite[Sections~3--4]{AGHM}. Their formula in the Bourguignon--Gauduchon trivialization, together with the normal-coordinate estimates $g_{k\ell}=\delta_{k\ell}+O(|y|^{2})$ and $\partial g_{k\ell}=O(|y|)$, gives the stated orders of the coefficients, the connection estimates and the density estimate. These local formulas apply in every dimension considered here. The radius and constants can be chosen uniformly by compactness of the spin frame bundle of $M$.

\begin{proposition}\label{prop:boundaryexclusion}
Fix $\eps>0$ and let $w_{j}\rightharpoonup 0$ in $W^{1,q}_{\APS}(Y)$ with $D_{g}w_{j}-F_{p}(w_{j})\to 0$ in $L^{q}(Y)$. Consider $W_{j}$ the extension given by Lemma~\ref{lem:fillingcorrection}. Every nonzero weak limit of rescalings of $W_{j}$ about points $a_{j}\in M$ at scales $\lambda_{j}\downarrow 0$ is an entire solution of
\begin{equation}\label{eq:entire}
D_{0}U=|U|^{p-2}U\quad\text{on }\R^{n},
\end{equation}
and along the corresponding subsequence $a_{j}\in\operatorname{int}Y$ for $j$ large with
\begin{equation}\label{eq:interiorratio}
d_{g}(a_{j},\partial Y)/\lambda_{j}\longrightarrow\infty.
\end{equation}
\end{proposition}
\begin{proof}
Choose centers $a_{j}\in M$ and scales $\lambda_{j}\downarrow 0$ giving rise to a nonzero weak profile $U$. We allow the centers to lie initially on either side of the boundary. Indeed,
at each $a_{j}$ we use the normal coordinates $x$ and the Bourguignon--Gauduchon spin frame of Lemma~\ref{lem:localDiraccomparison}. We write $A_{j}^{k}=A_{a_{j}}^{k}$, $B_{j}=B_{a_{j}}$ and $\mathcal{J}_{j}=\mathcal{J}_{a_{j}}$. In this frame we identify spinors with functions taking values in the Euclidean spin module. Put
$$
\Phi_{j}(y)=\exp_{a_{j}}(\lambda_{j}y)
$$
and define, for $|y|<r_{*}/\lambda_{j}$,
$$
v_{j}(y)=\lambda_{j}^{\frac{n-1}{2}}W_{j}(\Phi_{j}(y)),
\qquad
b_{j}(y)=\one_{Y}(\Phi_{j}(y)).
$$

\medskip
\noindent
We first provide some estimates for the rescaled sequence. We fix $R>0$ and take $j$ sufficiently large so that $\lambda_{j}R<r_{*}$. Since $p(n-1)/2=n$ and $\mathcal{J}_{j}\geq1/2$, the change of variables $x=\lambda_{j}y$ gives
\begin{align*}
\int_{B_{R}}|v_{j}(y)|^{p}\dd y
&=\int_{B_{\lambda_{j}R}}
|W_{j}(\exp_{a_{j}}x)|^{p}\dd x\\
&\leq C\int_{B_{\lambda_{j}R}(a_{j})}
|W_{j}|^{p}\dd v_{g}.
\end{align*}
Differentiating the components in the same frame gives
$$
\partial_{y_{k}}v_{j}(y)
=\lambda_{j}^{\frac{n+1}{2}}
(\partial_{x_{k}}W_{j})(\lambda_{j}y).
$$
By Lemma~\ref{lem:localDiraccomparison}, the ordinary derivatives satisfy
$$
|\partial W_{j}(x)|
\leq C\bigl(|\nabla W_{j}(x)|+|x||W_{j}(x)|\bigr).
$$
Using $q(n+1)/2=n$, we obtain
$$
\|\partial v_{j}\|_{L^{q}(B_{R})}\leq C\|\nabla W_{j}\|_{L^{q}(B_{\lambda_{j}R}(a_{j}))}+C\lambda_{j}R\|W_{j}\|_{L^{q}(B_{\lambda_{j}R}(a_{j}))}.
$$
Since $W_{j}$ is bounded in $W^{1,q}(M)$, the Sobolev embedding and the preceding estimates yield
\begin{equation}\label{eq:rescaledbounds}
\|v_{j}\|_{L^{p}(B_{R})}
+\|\partial v_{j}\|_{L^{q}(B_{R})}\leq C,
\end{equation}
where $C$ is independent of $R$ and $j$ as long as $\lambda_{j}R<r_{*}$. Moreover, since $1/q-1/p=1/n$, H\"older's inequality gives
$$
\|v_{j}\|_{L^{q}(B_{R})}
\leq |B_{R}|^{1/n}\|v_{j}\|_{L^{p}(B_{R})}
\leq CR.
$$
We next study the rescaled equation. Recall from \eqref{eq:filledPS} that
$$
D_{g}W_{j}=\one_{Y}F_{p}(W_{j})+f_{j},
\qquad
\|f_{j}\|_{L^{q}(M)}\longrightarrow0.
$$
Substituting $x=\lambda_{j}y$ in the expression for $D_{g}$ in Lemma~\ref{lem:localDiraccomparison}, we obtain
$$\lambda_{j}^{\frac{n+1}{2}}
(D_{g}W_{j})(\Phi_{j}(y))=D_{0}v_{j}(y)
+\sum_{k=1}^{n}A_{j}^{k}(\lambda_{j}y)
\partial_{y_{k}}v_{j}(y)
+\lambda_{j}B_{j}(\lambda_{j}y)v_{j}(y).$$
On the other hand, the homogeneity of $F_{p}$ and the identity $(n-1)(p-1)=n+1$ imply
$$
\lambda_{j}^{\frac{n+1}{2}}
F_{p}(W_{j}(\Phi_{j}(y)))=F_{p}(v_{j}(y)).
$$
It follows that
\begin{equation}\label{eq:rescaledequation}
D_{0}v_{j}=b_{j}F_{p}(v_{j})
+\widetilde{f}_{j}+\mathcal{R}_{j}^{\mathrm{diff}}v_{j},
\end{equation}
where
$$
\widetilde{f}_{j}(y)
=\lambda_{j}^{\frac{n+1}{2}}f_{j}(\Phi_{j}(y))
$$
and the first order differential operator $\mathcal{R}_{j}^{\mathrm{diff}}$ is defined by
$$
\mathcal{R}_{j}^{\mathrm{diff}}v
=-\sum_{k=1}^{n}A_{j}^{k}(\lambda_{j}y)
\partial_{y_{k}}v
-\lambda_{j}B_{j}(\lambda_{j}y)v.
$$
We claim that both error terms in \eqref{eq:rescaledequation} converge strongly to zero in $L^{q}_{\mathrm{loc}}(\R^{n})$. Indeed, for $y\in B_{R}$ the coefficient bounds give
$$
|A_{j}^{k}(\lambda_{j}y)|
\leq C\lambda_{j}^{2}|y|^{2},
\qquad
\lambda_{j}|B_{j}(\lambda_{j}y)|
\leq C\lambda_{j}^{2}|y|.
$$
Consequently,
\begin{align*}
\|\mathcal{R}_{j}^{\mathrm{diff}}v_{j}\|_{L^{q}(B_{R})}&\leq C\lambda_{j}^{2}R^{2}\|\partial v_{j}\|_{L^{q}(B_{R})}+C\lambda_{j}^{2}R\|v_{j}\|_{L^{q}(B_{R})}\\
&\leq C\lambda_{j}^{2}R^{2},
\end{align*}
where we used \eqref{eq:rescaledbounds} and the preceding $L^{q}$ estimate for $v_{j}$.
For the other error term, another change of variables gives
\begin{align*}
\|\widetilde{f}_{j}\|_{L^{q}(B_{R})}^{q}
&=\lambda_{j}^{\frac{(n+1)q}{2}}
\int_{B_{R}}|f_{j}(\Phi_{j}(y))|^{q}\dd y\\
&\leq C\lambda_{j}^{\frac{(n+1)q}{2}-n}
\int_{B_{\lambda_{j}R}(a_{j})}|f_{j}|^{q}\dd v_{g}\\
&\leq C\|f_{j}\|_{L^{q}(M)}^{q}.
\end{align*}
Here we used again the identity $(n+1)q/2=n$. We have therefore obtained the estimate
$$
\|D_{0}v_{j}-b_{j}F_{p}(v_{j})\|_{L^{q}(B_{R})}
\leq C\left(\lambda_{j}^{2}R^{2}
+\|f_{j}\|_{L^{q}(M)}\right).
$$
In particular, for every fixed $R>0$,
\begin{equation}\label{eq:rescaledresidual}
D_{0}v_{j}-b_{j}F_{p}(v_{j})
\longrightarrow0\qquad\text{in }L^{q}(B_{R}).
\end{equation}

We now establish the limiting equation. By \eqref{eq:rescaledbounds} and a diagonal extraction, we may assume that, for every $R>0$,
$$
v_{j}\rightharpoonup U\quad\text{in }W^{1,q}(B_{R}),
\qquad
v_{j}\rightharpoonup U\quad\text{in }L^{p}(B_{R}).
$$
Moreover, by the compact Sobolev embedding,
$$
v_{j}\longrightarrow U\quad\text{in }L^{s}(B_{R})
\quad\text{for every }1\leq s<p.
$$
By the choice of the centers and scales, $U\neq0$. The independence of the constant in \eqref{eq:rescaledbounds} from $R$ and the weak lower semicontinuity of the norms imply
$$
\|U\|_{L^{p}(B_{R})}
+\|\partial U\|_{L^{q}(B_{R})}\leq C.
$$
Letting $R\to\infty$, we obtain
$$
U\in L^{p}(\R^{n}),\qquad
\partial U\in L^{q}(\R^{n}).
$$
In particular, $U\in\dot{W}^{1,q}(\R^{n})$.

We next consider the nonlinear term. Since $p-1<p$, the local strong convergence established above gives
$$
v_{j}\longrightarrow U\quad\text{in }L^{p-1}(B_{R}).
$$
Using \eqref{eq:pointwisenonlinear} and H\"older's inequality, we obtain
\begin{align*}
&\|F_{p}(v_{j})-F_{p}(U)\|_{L^{1}(B_{R})}\leq C\left(\|v_{j}\|_{L^{p-1}(B_{R})}+\|U\|_{L^{p-1}(B_{R})}\right)^{p-2}\|v_{j}-U\|_{L^{p-1}(B_{R})}\\
&\qquad\longrightarrow0.
\end{align*}
Furthermore, since $(p-1)q=p$, we have
$$
\|F_{p}(v_{j})\|_{L^{q}(B_{R})}
=\|v_{j}\|_{L^{p}(B_{R})}^{p-1}\leq C.
$$
It follows that
$$
F_{p}(v_{j})\rightharpoonup F_{p}(U)
\quad\text{in }L^{q}(B_{R}).
$$

Suppose now that $b_{j}\to b$ almost everywhere on $\R^{n}$, where the convergence is understood on every fixed ball. Since $0\leq b_{j}\leq1$, for every smooth compactly supported test spinor $\varphi$, the dominated convergence theorem gives
$$
b_{j}\varphi\longrightarrow b\varphi
\quad\text{in }L^{p}(\R^{n}).
$$
Consequently,
$$
\int_{\R^{n}}\Rea\ip{F_{p}(v_{j})}{b_{j}\varphi}
\longrightarrow
\int_{\R^{n}}\Rea\ip{F_{p}(U)}{b\varphi},
$$
where the integrals are taken over the support of $\varphi$. Passing to the limit in \eqref{eq:rescaledresidual}, we conclude that
\begin{equation}\label{eq:limitcoefficient}
D_{0}U=bF_{p}(U)\quad\text{in }\R^{n}
\end{equation}
in the sense of distributions.

We need now to determine the limiting coefficient $b$. Let $\rho$ denote the signed distance to $\partial Y$, with the convention
$$
\rho(x)=
\begin{cases}
d_{g}(x,\partial Y),&x\in Y,\\
-d_{g}(x,\partial Y),&x\in \mathcal{U}.
\end{cases}
$$
After passing to a subsequence, we may assume that
$$
s_{j}:=\frac{\rho(a_{j})}{\lambda_{j}}
\longrightarrow s\in[-\infty,+\infty].
$$
We distinguish three cases.

\medskip
\noindent
\emph{Case 1. $s=+\infty$.} Since the signed distance function is $1$-Lipschitz, for $y\in B_{R}$ we have
\begin{align*}
\rho(\Phi_{j}(y))
&\geq\rho(a_{j})-d_{g}(\Phi_{j}(y),a_{j})\\
&=\rho(a_{j})-\lambda_{j}|y|\\
&\geq\lambda_{j}(s_{j}-R).
\end{align*}
For every fixed $R>0$, the last quantity is positive for $j$ sufficiently large. Thus $\Phi_{j}(B_{R})\subset\operatorname{int}Y$ and $b_{j}=1$ on $B_{R}$. It follows from \eqref{eq:limitcoefficient} that
$$
D_{0}U=F_{p}(U)\quad\text{in }\R^{n}.
$$
Moreover, $a_{j}\in\operatorname{int}Y$ for $j$ large and
$$
\frac{d_{g}(a_{j},\partial Y)}{\lambda_{j}}
=s_{j}\longrightarrow+\infty.
$$
These are precisely \eqref{eq:entire} and \eqref{eq:interiorratio}.

\medskip
\noindent
\emph{Case 2. $s=-\infty$.} In this case, for every $y\in B_{R}$,
$$
\rho(\Phi_{j}(y))
\leq\rho(a_{j})+\lambda_{j}|y|
\leq\lambda_{j}(s_{j}+R)<0
$$
for $j$ sufficiently large. Hence $b_{j}=0$ on $B_{R}$ and \eqref{eq:limitcoefficient} gives
$$
D_{0}U=0\quad\text{in }\R^{n}.
$$
Since $U\in L^{p}(\R^{n})$, \cite[Lemma~2.1]{BF} gives $U=0$, contrary to the choice of the profile.

\medskip
\noindent
\emph{Case 3. $s\in\R$.} Since $\rho(a_{j})=\lambda_{j}s_{j}\to0$, the points $a_{j}$ converge, after extraction, to a point of $\partial Y$. The signed distance function is smooth in a fixed tubular neighborhood of $\partial Y$ and satisfies
$$
|\nabla\rho|=1,\qquad |\nabla^{2}\rho|\leq C_{\eps}
$$
in a smaller tubular neighborhood.

Let $\eta_{j}\in\R^{n}$ denote the components of $\nabla\rho(a_{j})$ in the orthonormal frame at $a_{j}$. Since $|\eta_{j}|=1$, we may assume that $\eta_{j}\to\eta\in\mathbb{S}^{n-1}$. Taylor's formula along the geodesic $t\mapsto\exp_{a_{j}}(t\lambda_{j}y)$ gives
$$
\rho(\Phi_{j}(y))
=\rho(a_{j})+\lambda_{j}\ip{\eta_{j}}{y}
+r_{j}(y),
$$
where
$$
|r_{j}(y)|\leq C_{\eps}\lambda_{j}^{2}|y|^{2}.
$$
Dividing by $\lambda_{j}$, we obtain
\begin{align*}
\sup_{y\in B_{R}}
\left|\frac{\rho(\Phi_{j}(y))}{\lambda_{j}}
-s-\ip{\eta}{y}\right|
&\leq |s_{j}-s|+R|\eta_{j}-\eta|+C_{\eps}\lambda_{j}R^{2}\\
&\longrightarrow0.
\end{align*}
Thus the rescaled signed distance functions converge uniformly on compact subsets of $\R^{n}$ to the affine function $y\mapsto s+\ip{\eta}{y}$. In particular, at every point outside the hyperplane $\{y:\ip{\eta}{y}=-s\}$, the sign of $\rho(\Phi_{j}(y))$ agrees for $j$ sufficiently large with the sign of $s+\ip{\eta}{y}$. Hence
$$
b_{j}\longrightarrow
\one_{\{y:\ip{\eta}{y}>-s\}}
\quad\text{almost everywhere in }\R^{n}.
$$
It follows from \eqref{eq:limitcoefficient} that
$$
D_{0}U=\one_{\{y:\ip{\eta}{y}>-s\}}F_{p}(U)
\quad\text{in }\R^{n}.
$$
A translation and a rotation, together with the corresponding spin lift, reduce this equation to \eqref{eq:flatstep}. Lemma~\ref{lem:flatLiouville} then implies that $U=0$, which is again a contradiction. We conclude that the only possible case is $s=+\infty$.

Finally, on every fixed rescaled ball, we have $W_{j}=w_{j}-e_{j}$ for $j$ sufficiently large. Applying the same change of variables as in \eqref{eq:rescaledbounds} to
$$
\widetilde{e}_{j}(y)
=\lambda_{j}^{\frac{n-1}{2}}e_{j}(\Phi_{j}(y)),
$$
we obtain
$$
\|\widetilde{e}_{j}\|_{L^{p}(B_{R})}
+\|\partial\widetilde{e}_{j}\|_{L^{q}(B_{R})}
\leq C\|e_{j}\|_{W^{1,q}(Y)}
\longrightarrow0.
$$
Thus the original sequence $w_{j}$ and the filled sequence $W_{j}$ give rise to the same profile $U$.
\end{proof}

We have fixed $\eps$ before taking the limit in the signed distance expansion. In fact the bound for its second derivatives is a bound in a fixed collar of $\partial Y$. When the radius and the concentration scale tend to zero together, the limiting boundary can also be a sphere. This regime is not part of the compactness theorem considered here.

\section{Proof of the compactness theorem}\label{sec:profiles}

In this section, we will use the previously established estimates along with the compactness theorem of Isobe~\cite[Theorem~5.2]{Isobe} on $M$ in order to establish the bubbling decomposition in Theorem~\ref{thm:profiles}. There are two points to address in comparison with the result of Isobe. First, the nonlinearity in \eqref{eq:filledPS} is supported in $Y$, whereas the equation on the closed manifold has the same nonlinearity everywhere. Second, the cutoffs used in the decomposition on $M$ need not respect the boundary condition on $Y$. We deal with the first point before applying the theorem and with the second one after locating the bubbles.

\subsection{Vanishing of the mass in the deleted balls}

\begin{lemma}\label{lem:fillingmass}
Let $w_{j}\rightharpoonup 0$ in $W^{1,q}_{\APS}(Y)$ with $D_{g}w_{j}-F_{p}(w_{j})\to 0$ in $L^{q}(Y)$. For the extension $W_{j}$ given by Lemma~\ref{lem:fillingcorrection} we have
$$
\|W_{j}\|_{L^{p}(\mathcal{U})}\longrightarrow 0.
$$
In particular,
\begin{equation}\label{eq:closedPS}
D_{g}W_{j}-F_{p}(W_{j})\longrightarrow 0
\qquad\text{in }L^{q}(M).
\end{equation}
\end{lemma}

\begin{proof}
Suppose that $\|W_{j}\|_{L^{p}(\mathcal{U})}$ stays bounded away from zero along a subsequence. We first show that there are $a_{j}\in\overline{\mathcal{U}}$, $\lambda_{j}\downarrow 0$ and $\delta>0$ such that
\begin{equation}\label{eq:localconcentration}
\lambda_{j}^{-q}\int_{B_{\lambda_{j}}(a_{j})\cap \mathcal{U}}
|W_{j}|^{q}\dd v_{g}\geq\delta.
\end{equation}
It is important here to choose the centers on the filling side. For this purpose we use the refined Sobolev inequality of Palatucci and Pisante~\cite[Section~3]{PP}. With gradient exponent $q$, Sobolev conjugate $p$, $r=q$ and $\theta=q/p$, their inequality raised to the power $p$ reads
$$
\|u\|_{p}^{p}\leq C\|\partial u\|_{q}^{q}
\left(\sup_{x\in\R^{n},\,t>0}
t^{-q}\int_{B_{t}(x)}|u|^{q}\dd y\right)^{(p-q)/q}
$$
for compactly supported $u\in W^{1,q}(\R^{n})$.

Let $\{O_{\alpha}\}_{\alpha=1}^{L}$ be a finite covering of $\overline{\mathcal{U}}$ by coordinate neighborhoods, each of which is either contained in $\mathcal{U}$ or is a boundary chart in which $\partial \mathcal{U}$ is flattened. Let $\{\eta_{\alpha}\}_{\alpha=1}^{L}$ be a smooth nonnegative partition of unity on $\overline{\mathcal{U}}$ subordinate to this covering. Since
$$
W_{j}=\sum_{\alpha=1}^{L}\eta_{\alpha}W_{j}
\quad\text{on }\mathcal{U},
$$
we have
$$
0<c_{\mathrm{loc}}\leq\|W_{j}\|_{L^{p}(\mathcal{U})}
\leq\sum_{\alpha=1}^{L}
\|\eta_{\alpha}W_{j}\|_{L^{p}(\mathcal{U})}.
$$
Consequently, after passing to a subsequence, there exists a fixed index $\alpha$ such that
$$
\|\eta_{\alpha}W_{j}\|_{L^{p}(\mathcal{U})}
\geq\frac{c_{\mathrm{loc}}}{L}.
$$
We write $O=O_{\alpha}$ and $\eta=\eta_{\alpha}$ and let $\kappa:O\longrightarrow I_{n}$ be the corresponding coordinate map, where $I_{n}=(-2,2)^{n}$. We consider the scalar function
$$
v_{j}^{\mathrm{sc}}=(\eta|W_{j}|)\circ\kappa^{-1}.
$$
If $O$ is an interior chart, then $v_{j}^{\mathrm{sc}}$ is defined on $I_{n}$ and has compact support in $I_{n}$. We define then $u_{j}$ on $\mathbb{R}^{n}$ by extending $v_{j}^{\mathrm{sc}}$ by zero outside $I_{n}$. If $O$ is a boundary chart, we choose the coordinates so that
$$
\kappa(O\cap \mathcal{U})=I_{n}^{+}:=I_{n}\cap\{y_{n}>0\},
\qquad
\kappa(O\cap\partial \mathcal{U})=I_{n}\cap\{y_{n}=0\}.
$$
In this case $v_{j}^{\mathrm{sc}}$ is defined on $I_{n}^{+}$. We first extend it to $I_{n}$ by even reflection, namely
$$
\widetilde{v}_{j}^{\mathrm{sc}}(y',y_{n})=v_{j}^{\mathrm{sc}}(y',|y_{n}|).
$$
Since the traces of $\widetilde{v}_{j}^{\mathrm{sc}}$ from the two sides of $\{y_{n}=0\}$ agree, this reflection belongs to $W^{1,q}(I_{n})$ whenever $v_{j}^{\mathrm{sc}}$ belongs to $W^{1,q}(I_{n}^{+})$. Moreover, by a change of variables,
$$
\|\widetilde{v}_{j}^{\mathrm{sc}}\|_{L^{q}(I_{n})}^{q}=2\|v_{j}^{\mathrm{sc}}\|_{L^{q}(I_{n}^{+})}^{q},
\qquad
\|\partial\widetilde{v}_{j}^{\mathrm{sc}}\|_{L^{q}(I_{n})}^{q}
=2\|\partial v_{j}^{\mathrm{sc}}\|_{L^{q}(I_{n}^{+})}^{q}.
$$
The support of $\eta$ is compactly contained in $O$, so that $\widetilde{v}_{j}^{\mathrm{sc}}$ vanishes in a neighborhood of $\partial I_{n}$. Thus its extension by zero outside $I_{n}$, which we denote by $u_{j}$, belongs to $W^{1,q}(\mathbb{R}^{n})$.

In both cases, Kato's inequality yields
$$
|d|W_{j}||_{g}\leq|\nabla W_{j}|_{g}
\qquad\text{a.e. on }M.
$$
Hence,
$$
|d(\eta|W_{j}|)|_{g}
\leq |d\eta|_{g}|W_{j}|
+\eta|\nabla W_{j}|_{g}.
$$
Using the equivalence of the Euclidean and Riemannian norms in the chosen coordinates on the support of $\eta$, together with the preceding reflection estimates in the boundary case, we obtain
$$
\|\partial u_{j}\|_{L^{q}(\mathbb{R}^{n})}
\leq C\left(
\|\nabla W_{j}\|_{L^{q}(M)}
+\|W_{j}\|_{L^{q}(M)}
\right)
\leq C'.
$$
Similarly,
$$
\|u_{j}\|_{L^{q}(\mathbb{R}^{n})}
\leq C\|W_{j}\|_{L^{q}(M)}.
$$
Since $W_{j}\rightharpoonup0$ in $W^{1,q}(M)$ and the embedding of $W^{1,q}(M)$ into $L^{q}(M)$ is compact, we deduce that
$$
\|u_{j}\|_{L^{q}(\mathbb{R}^{n})}
\longrightarrow0.
$$
Finally, the comparison of the Euclidean and Riemannian volume elements on the support of $\eta$ gives
$$
\|u_{j}\|_{L^{p}(\mathbb{R}^{n})}
\geq C^{-1}\|\eta W_{j}\|_{L^{p}(\mathcal{U})}
\geq C^{-1}\frac{c_{\mathrm{loc}}}{L}.
$$
Thus $\{u_{j}\}$ is a bounded sequence in $W^{1,q}(\mathbb{R}^{n})$ converging strongly to zero in $L^{q}(\mathbb{R}^{n})$, while its $L^{p}$-norm remains bounded away from zero. Since $\liminf_{j}\|u_{j}\|_{p}>0$, we obtain $x_{j}$ and $t_{j}>0$ such that
$$
0<\delta_{0}\leq t_{j}^{-q}\int_{B_{t_{j}}(x_{j})}|u_{j}|^{q}
\leq t_{j}^{-q}\|u_{j}\|_{q}^{q}.
$$
In particular $t_{j}\to 0$. To return to $\mathcal{U}$ in a boundary chart, put $\mathcal{R}_{\mathrm{ref}}(y',y_{n})=(y',|y_{n}|)$. This map is $1$-Lipschitz and is an isometry on each half-space. Thus
$$
\int_{B_{t_{j}}(x_{j})}|u_{j}|^{q}\dd y
\leq 2\int_{B_{t_{j}}(\mathcal{R}_{\mathrm{ref}}(x_{j}))\cap I_{n}^{+}}
|v_{j}^{\mathrm{sc}}(y)|^{q}\dd y .
$$
We may recenter the ball on the support of the cutoff on this side by doubling its radius. In an interior chart we do the same without the reflection. Uniform comparison of distances and volume elements now gives \eqref{eq:localconcentration} with $\lambda_{j}=Ct_{j}$ and a possibly smaller positive constant, after passing to a subsequence.

We now rescale the spinors $W_{j}$ on $M$, using the Bourguignon--Gauduchon spin frame at $a_{j}$ as in Proposition~\ref{prop:boundaryexclusion}. Put $v_{j}(y)=\lambda_{j}^{(n-1)/2}W_{j}(\exp_{a_{j}}(\lambda_{j}y))$ in this frame. Since $(n-1)q/2-n=-q$, we have
$$
\int_{B_{1}}|v_{j}|^{q}\dd y
\geq c\lambda_{j}^{-q}\int_{B_{\lambda_{j}}(a_{j})\cap \mathcal{U}}
|W_{j}|^{q}\dd v_{g}\geq c\delta.
$$
The bounds \eqref{eq:rescaledbounds} give weak convergence in $W^{1,q}$ on every fixed ball after a diagonal extraction. Strong convergence in $L^{q}(B_{1})$ makes then this limit nonzero. We can then use Proposition~\ref{prop:boundaryexclusion} to get $a_{j}\in\operatorname{int}Y$ for large $j$, contrary to the choice of the centers. This proves the vanishing of the mass. Finally,
$$
\|D_{g}W_{j}-F_{p}(W_{j})\|_{L^{q}(M)}
\leq\|D_{g}W_{j}-\one_{Y}F_{p}(W_{j})\|_{L^{q}(M)}
+\|W_{j}\|_{L^{p}(\mathcal{U})}^{p-1},
$$
so \eqref{eq:closedPS} follows from \eqref{eq:filledPS}.
\end{proof}

\subsection{Proof of Theorem~\ref{thm:profiles}}

\begin{proof}
We first extract the weak limit. So we define $R(v)=D_{g}v-F_{p}(v)$. After passing to a subsequence, $\psi_{j}\rightharpoonup\psi_{\infty}$ in $W^{1,q}(Y)$ and $\psi_{j}\to\psi_{\infty}$ almost everywhere. The APS condition passes to the limit since the trace followed by the boundary projection is continuous and linear. As in the proof of Proposition~\ref{prop:boundaryexclusion}, almost everywhere convergence and the $L^{q}$ bound on $F_{p}(\psi_{j})$ give $F_{p}(\psi_{j})\rightharpoonup F_{p}(\psi_{\infty})$ in $L^{q}$. Hence $R(\psi_{\infty})=0$.

So we set $w_{j}=\psi_{j}-\psi_{\infty}$. We will use a splitting of Brezis--Lieb type~\cite{BL} for both the density and the nonlinearity. More precisely, we claim that
\begin{align}
\big\||\psi_{j}|^{p}-|\psi_{\infty}|^{p}-|w_{j}|^{p}\big\|_{1}
&\longrightarrow0,\label{eq:BLmass}\\
\|F_{p}(\psi_{j})-F_{p}(\psi_{\infty})-F_{p}(w_{j})\|_{q}
&\longrightarrow0.\label{eq:BLderiv}
\end{align}
Indeed, given $\eta>0$, Egorov's theorem and the absolute continuity of the integral provide a set $S\subset Y$ such that $\|\psi_{\infty}\|_{L^{p}(S)}<\eta$ and $w_{j}\to 0$ uniformly on $Y\setminus S$. We then apply \eqref{eq:interaction} with $h=w_{j}$ and $b=\psi_{\infty}$, using $b$ on $S$ and $h$ on its complement. The upper limit of the sum of the two errors is at most $C\eta$. Letting $\eta\to 0$ leads to both assertions. By \eqref{eq:BLderiv}, $R(w_{j})=R(\psi_{j})+\mathcal{I}(w_{j},\psi_{\infty})\to 0$ in $L^{q}(Y)$.

The next step consists of obtaining the decomposition on the closed manifold. So we apply Lemmas~\ref{lem:fillingcorrection} and~\ref{lem:fillingmass} to $w_{j}$ in order to obtain a weakly null sequence $W_{j}$ in $W^{1,q}(M)$ with $W_{j}|_{Y}=w_{j}-e_{j}$, $\|e_{j}\|_{W^{1,q}(Y)}\to 0$ and $R(W_{j})\to 0$ in $L^{q}(M)$. We then consider the functional
$$
J_{M}(W)=\frac{1}{2}\int_{M}\Rea\ip{D_{g}W}{W}\dd v_{g}
-\frac{1}{p}\int_{M}|W|^{p}\dd v_{g}
$$
on $H^{1/2}(M)$, where the first integral is understood by duality. This is the classical energy functional for the spinorial Yamabe problem. We refer here to the work of \cite{Isobe} with spectral parameter zero, which is outside the spectrum of $D_{g}$ by \eqref{eq:closedinvertible}. We therefore, have
$$
W_{j}\rightharpoonup 0\quad\text{in }H^{1/2}(M),\quad \text{and}\quad
J_{M}'(W_{j})\to0\quad\text{in }H^{-1/2}(M).
$$
Indeed, $J_{M}'(W_{j})$ is represented by $R(W_{j})$ under the real integrated pairing on $M$, so the second assertion follows by duality from $H^{1/2}(M)\hookrightarrow L^{p}(M)$. For the first one we use $W^{1,q}(M)\hookrightarrow H^{1/2}(M)$, which also follows by applying $D_{g}^{-1}:H^{-1/2}(M)\to H^{1/2}(M)$ to the derivative $D_{g}W_{j}$, see \cite[Section~3]{Isobe}.

Pairing the residual $R$ with the spinor on each domain and using $1/2-1/p=1/(2n)$ yields
\begin{align}
J_{M}(W_{j})
&=\frac{1}{2n}\int_{M}|W_{j}|^{p}\dd v_{g}+o(1)\notag\\
&=\frac{1}{2n}\int_{Y}|w_{j}|^{p}\dd v_{g}+o(1)\notag\\
&=J_{\eps}(\psi_{j})-J_{\eps}(\psi_{\infty})+o(1).
\label{eq:closedenergy}
\end{align}
In the second equality we used Lemma~\ref{lem:fillingmass} and $\|e_{j}\|_{p}\to0$, and in the last one we used \eqref{eq:BLmass}. Passing to a subsequence on which the bounded energies converge, we obtain a Palais--Smale sequence for $J_{M}$.

By \cite[Theorem~5.2]{Isobe}, there exist finitely many nonzero $U^{\alpha}\in\dot{H}^{1/2}(\R^{n})\cap L^{p}(\R^{n})$ satisfying $D_{0}U^{\alpha}=F_{p}(U^{\alpha})$, with centers $a_{j}^{\alpha}\in M$ and scales $\lambda_{j}^{\alpha}\downarrow 0$, such that
\begin{equation}\label{eq:isobedecomp}
W_{j}=\sum_{\alpha=1}^{k}\omega_{j}^{\alpha}+z_{j}^{k},
\qquad z_{j}^{k}\longrightarrow0\quad\text{in }H^{1/2}(M),
\end{equation}
and
$$
J_{M}(W_{j})
=\sum_{\alpha=1}^{k}J_{\R^{n}}(U^{\alpha})+o(1).
$$
The weak limit on $M$ is zero and the sum may be empty. The last identity and \eqref{eq:closedenergy} prove \eqref{eq:energysplit}.

Let us specify the cutoffs in \eqref{eq:isobedecomp}. For each $\alpha$ we have $a_{j}^{\alpha}\to a^{\alpha}\in M$. In the spinor identification of \cite[Section~5]{Isobe}, the components of the corresponding spinor are
$$
\omega_{j}^{\alpha}(\exp_{a_{j}^{\alpha}}y)
=\beta_{\alpha}(\exp_{a_{j}^{\alpha}}y)
(\lambda_{j}^{\alpha})^{-(n-1)/2}
U^{\alpha}(y/\lambda_{j}^{\alpha}).
$$
Here $\beta_{\alpha}$ is a fixed smooth cutoff supported in a normal neighborhood and equal to one near $a^{\alpha}$. Its support may meet $\mathcal{U}$. We will replace it by a cutoff supported in $\operatorname{int}Y$ once we have located $a_{j}^{\alpha}$ relative to $\partial Y$.

Now we proceed to separating the parameters and analyzing the energy splitting. We use one additional fact from the proof of Isobe's theorem. If we number the profiles in their order of extraction and put
$$
z_{j}^{0}=W_{j},\qquad z_{j}^{\alpha}
=z_{j}^{\alpha-1}-\omega_{j}^{\alpha},\qquad
B_{j}^{\alpha}(R)=B_{R\lambda_{j}^{\alpha}}(a_{j}^{\alpha}),
$$
then at step $\alpha$, Isobe's Lemma~5.5 applies to the rescaling of the current remainder $z_{j}^{\alpha-1}$ about $a_{j}^{\alpha}$ at scale $\lambda_{j}^{\alpha}$. It gives therefore strong convergence of this rescaling to $U^{\alpha}$ in $H^{1/2}_{\mathrm{loc}}(\R^{n})$ and hence in $L^{p}$ on every fixed ball. On such a ball the rescaled cutoff is one for large $j$. Subtracting the profile and changing variables back, we obtain
\begin{equation}\label{eq:vanishingprevious}
\lim_{j\to\infty}\|z_{j}^{\alpha}\|_{L^{p}(B_{j}^{\alpha}(R))}=0
\qquad\text{for each fixed }R>0.
\end{equation}
On the other hand, the change of variables $y=\lambda_{j}^{\alpha}z$ and the bounds on the volume density provide
$$
\limsup_{j\to\infty}
\|\omega_{j}^{\alpha}\|_{L^{p}(M\setminus B_{j}^{\alpha}(R))}
\leq C\|U^{\alpha}\|_{L^{p}(\R^{n}\setminus B_{R})}
\longrightarrow0\qquad\text{as }R\to\infty.
$$

So now, we can apply \eqref{eq:interaction} to $z_{j}^{\alpha}$ and $\omega_{j}^{\alpha}$, which are bounded in $L^{p}(M)$. On $B_{j}^{\alpha}(R)$ we use \eqref{eq:vanishingprevious} and outside this ball we use the last estimate. Letting first $j\to\infty$ and then $R\to\infty$, we get
\begin{align}
\big\||z_{j}^{\alpha-1}|^{p}-|z_{j}^{\alpha}|^{p}
-|\omega_{j}^{\alpha}|^{p}\big\|_{L^{1}(M)}
&\longrightarrow0,\label{eq:iteratedmass}\\
\|F_{p}(z_{j}^{\alpha-1})-F_{p}(z_{j}^{\alpha})
-F_{p}(\omega_{j}^{\alpha})\|_{L^{q}(M)}
&\longrightarrow0.\label{eq:iteratednonlinearity}
\end{align}
The $L^{1}$ estimate is valid on every sequence of measurable subsets. Thus, if $\beta>\alpha$, we may sum \eqref{eq:iteratedmass} from $\alpha+1$ to $k$ and integrate over $B_{j}^{\alpha}(R)$. Since the other densities are nonnegative,
\begin{equation}\label{eq:laterprofilevanishing}
\int_{B_{j}^{\alpha}(R)}|\omega_{j}^{\beta}|^{p}\dd v_{g}
\leq\int_{B_{j}^{\alpha}(R)}|z_{j}^{\alpha}|^{p}\dd v_{g}+o(1)\longrightarrow 0.
\end{equation}
If \eqref{eq:orthogonality} failed, the two scales would be comparable and $d_{g}(a_{j}^{\alpha},a_{j}^{\beta})\leq C\lambda_{j}^{\alpha}$ along a subsequence. So if we choose $R_{0}$ with $\int_{B_{R_{0}}}|U^{\beta}|^{p}>0$, then for some fixed $R$ we would have $B_{j}^{\beta}(R_{0})\subset B_{j}^{\alpha}(R)$. The mass of $\omega_{j}^{\beta}$ on the smaller ball converges to this positive integral, contradicting \eqref{eq:laterprofilevanishing}, which proves the separation.

We focus next on identifying the location of the centers. Summing \eqref{eq:iteratedmass} and \eqref{eq:iteratednonlinearity} and using $z_{j}^{k}\to0$ in $L^{p}(M)$, we obtain
\begin{equation}\label{eq:closedsplit}
\left\||W_{j}|^{p}-\sum_{\alpha=1}^{k}|\omega_{j}^{\alpha}|^{p}\right\|_{L^{1}(M)}
+\left\|F_{p}(W_{j})-\sum_{\alpha=1}^{k}F_{p}(\omega_{j}^{\alpha})\right\|_{L^{q}(M)}
\longrightarrow0.
\end{equation}
In particular, Lemma~\ref{lem:fillingmass} implies $\|\omega_{j}^{\alpha}\|_{L^{p}(\mathcal{U})}\to0$ for every $\alpha$. We explain why this forces each center to lie in the interior at a distance from the boundary much larger than its scale. Indeed, fix one profile and omit the index $\alpha$. Let $\rho$ be the signed distance used in Proposition~\ref{prop:boundaryexclusion}. If $\rho(a_{j})/\lambda_{j}$ does not tend to $+\infty$, we pass to a subsequence on which it tends to $-\infty$ or to a finite number $s$. In the first case every fixed rescaled ball lies in $\mathcal{U}$ for large $j$, and the vanishing of the mass in $\mathcal{U}$ gives $U=0$. In the second case the signed distance expansion in that proposition gives, in suitable orthonormal coordinates,
$$
\lambda_{j}^{-1}\rho(\exp_{a_{j}}(\lambda_{j}z))
\longrightarrow s+z_{n}
$$
uniformly on compact sets. Each compact subset of $\{z_{n}<-s\}$ therefore lies in the rescaled filling for large $j$. Changing variables in its mass integral shows that $U$ vanishes in this open half-space. By Lemma~\ref{lem:BK} with coefficient one, $|U|^{p-2}$ is locally bounded. Using again weak unique continuation \cite[Theorem~2.7]{UCP} applied to $D_{0}U=|U|^{p-2}U$ gives $U=0$, again a contradiction. It follows that $a_{j}\in\operatorname{int}Y$ eventually and $\delta_{j}/\lambda_{j}\to\infty$, where $\delta_{j}=d_{g}(a_{j},\partial Y)$.

The last step of the proof consists of estimating the remainder. So we first check the gradient regularity in the definition of an entire solution. As observed after (5.27) in \cite{Isobe}, $D_{0}U=F_{p}(U)\in L^{q}(\R^{n})$ gives $\partial U\in L^{q}$. Indeed, with $\eta_{R}(z)=\chi(z/R)$ the flat Dirac estimate then yields
$$
\|\partial(\eta_{R}U)\|_{q}
\leq C\bigl(\|F_{p}(U)\|_{q}
+\|\partial\eta_{R}\|_{n}\|U\|_{L^{p}(|z|>R/2)}\bigr).
$$
Here $\|\partial v\|_{q}\leq C\|D_{0}v\|_{q}$ for compactly supported $v$ follows from $D_{0}^{2}=-\Delta$ and the $L^{q}$ bounds for the second order Riesz transforms. Since $\|\partial\eta_{R}\|_{n}$ is independent of $R$, exhaustion provides the asserted bound on $\partial U$. The last term tends to zero, so $\partial(\eta_{R}U)\to\partial U$ in $L^{q}$. Smoothing each cutoff spinor proves $U\in\dot{W}^{1,q}(\R^{n})$.

We set $\rho_{j}=(\lambda_{j}\delta_{j})^{1/2}$. Then $\rho_{j}\to 0$, $\lambda_{j}/\rho_{j}\to0$ and $\rho_{j}<\delta_{j}$ for large $j$. In the Bourguignon--Gauduchon spin frame at $a_{j}$ put
$$
V_{j}(y)=\chi(y/\rho_{j})\lambda_{j}^{-(n-1)/2}U(y/\lambda_{j})
$$
and denote its transplant, extended by zero, by $U_{j}$. It has zero trace on $\partial Y$. We claim that
$$
\|U_{j}-\omega_{j}\|_{L^{p}(M)}\longrightarrow 0.
$$
Indeed, on each fixed rescaled ball both cutoffs equal one for $j$ large. We match the initial frame at the center with the one used for $\omega_{j}$. The change of spin frame is then a smooth unitary matrix $S_{j}(y)$ with $S_{j}(0)=\mathrm{Id}$. The normal coordinate identifications and the Bourguignon--Gauduchon trivializations depend smoothly on the center and the initial frame. On a common coordinate ball their first derivatives are uniformly bounded by compactness, as in Lemma~\ref{lem:localDiraccomparison}. Thus
$$
\sup_{|z|\leq R}|S_{j}(\lambda_{j}z)-\mathrm{Id}|
\leq CR\lambda_{j}\longrightarrow0.
$$
Outside this ball the two $L^{p}$ norms are bounded by $C\|U\|_{L^{p}(\R^{n}\setminus B_{R})}$. This proves the claim by letting $R\to\infty$.

It remains to check that the new cutoffs give small errors in the equation. Put $t_{j}=\|U\|_{L^{p}(|z|>\rho_{j}/(2\lambda_{j}))}$. The derivative of $\chi(y/\rho_{j})$ is supported where $\rho_{j}/2\leq|y|\leq\rho_{j}$ and its $L^{n}$ norm is independent of $\rho_{j}$. Since $1/q=1/n+1/p$, its product with the rescaled spinor has $L^{q}$ norm at most $Ct_{j}$. The nonlinear error on the same annulus contains the bounded factor $\chi-|\chi|^{p-2}\chi$ and has $L^{q}$ norm at most $Ct_{j}^{p-1}$. Using the equation for $U$ and the invariance of the $L^{q}$ norm of its rescaled gradient, we obtain
$$
\|D_{0}V_{j}-F_{p}(V_{j})\|_{q}\leq C(t_{j}+t_{j}^{p-1}),
\qquad \|\partial V_{j}\|_{q}\leq C.
$$
Also $\|V_{j}\|_{q}\leq C\rho_{j}\|V_{j}\|_{p}\leq C'\rho_{j}$. It follows from \eqref{eq:normalDiracerror} that
\begin{align}
\|R(U_{j})\|_{L^{q}(Y)}
&\leq C\bigl(t_{j}+t_{j}^{p-1}+\rho_{j}^{2}\|\partial V_{j}\|_{q}
+\rho_{j}\|V_{j}\|_{q}\bigr)\notag\\
&\leq C'\bigl(t_{j}+t_{j}^{p-1}+\rho_{j}^{2}\bigr)\longrightarrow0.
\label{eq:transplantresidual}
\end{align}

We now restore the index $\alpha$. Since $W_{j}|_{Y}=w_{j}-e_{j}$ and $\|e_{j}\|_{p}\to0$, we may replace $W_{j}$ by $w_{j}$ and $\omega_{j}^{\alpha}$ by $U_{j}^{\alpha}$ in \eqref{eq:closedsplit} restricted to $Y$. Indeed, $v\mapsto |v|^{p}$ and $F_{p}$ are continuous on bounded sets of $L^{p}$ with values in $L^{1}$ and $L^{q}$, respectively, by the same estimates as in Lemma~\ref{lem:nonlinearsplitting}. Adding back the weak limit by \eqref{eq:BLmass} and \eqref{eq:BLderiv} proves \eqref{eq:densitysplit} and gives
$$
\left\|F_{p}(\psi_{j})-F_{p}(\psi_{\infty})
-\sum_{\alpha=1}^{k}F_{p}(U_{j}^{\alpha})\right\|_{q}\to0.
$$
Finally $r_{j}=\psi_{j}-\psi_{\infty}-\sum_{\alpha=1}^{k}U_{j}^{\alpha}$ satisfies the APS condition since each $U_{j}^{\alpha}$ has zero trace. We have
$$
D_{g}r_{j}=R(\psi_{j})-\sum_{\alpha=1}^{k}R(U_{j}^{\alpha})
+F_{p}(\psi_{j})-F_{p}(\psi_{\infty})
-\sum_{\alpha=1}^{k}F_{p}(U_{j}^{\alpha}).
$$
By \eqref{eq:strongPS}, \eqref{eq:transplantresidual} and the preceding convergence the right-hand side tends to zero in $L^{q}$. Proposition~\ref{prop:criticalinverse} therefore gives
$$
\|r_{j}\|_{W^{1,q}(Y)}+\|r_{j}\|_{E_{\eps}}
\leq (C_{\eps}+C_{S})\|D_{g}r_{j}\|_{q}\longrightarrow0.
$$
This proves \eqref{eq:profiledecomp} and completes the proof.
\end{proof}

\section{The dual problem and a decreasing map}\label{sec:dual}
We follow the dual formulation of Isobe~\cite[Section~3]{Isobe}, using the inverse of the APS realization constructed in Proposition~\ref{prop:criticalinverse}. Our purpose is to deform a family of test spinors while preserving the phase action. We will construct a map on a sublevel of the normalized dual functional and estimate the error in the Dirac equation in terms of the decrease under this map. This will allow us to apply Theorem~\ref{thm:profiles}.

Fix $\eps>0$ as in Proposition~\ref{prop:criticalinverse} and write $Y=Y_{\eps}$ and $K=K_{\eps}$. We use the real integrated pairing
$$
(u,v)_{Y}=\int_{Y}\Rea\ip{u}{v}\dd v_{g}
$$
whenever the integrand is integrable. In particular it is defined on $L^{q}(Y)\times L^{p}(Y)$ and in the reverse order, and $(u,v)_{Y}=(v,u)_{Y}$. We omit the subscript $Y$ when the domain is fixed.
By the proof of Proposition~\ref{prop:criticalinverse},
$$
\mathfrak{q}_{\eps}(Ku,w)=(u,w)\qquad\text{for every }w\in E_{\eps}.
$$

\subsection{The Legendre transform and the dual functional}
For $\mathcal{H}(\psi)=\|\psi\|_{p}^{p}/p$ the Legendre transform with respect to the real pairing is
$$
\mathcal{H}^{*}(u)=
\sup_{\psi\in L^{p}(Y)}\{(u,\psi)-\mathcal{H}(\psi)\}
=\frac{1}{q}\|u\|_{q}^{q}.
$$
The Fenchel--Young inequality then yields
\begin{equation}\label{eq:fenchelgap}
\mathcal{H}(\psi)+\mathcal{H}^{*}(u)-(u,\psi)\geq0,
\end{equation}
with equality precisely when $u=F_{p}(\psi)$, or equivalently $\psi=F_{q}(u)$. As in \cite[Lemma~3.1]{Isobe}, this leads to a functional on $L^{q}(Y)$.

Indeed, consider
$$
\mathcal{L}_{\eps}(\psi,u)=\frac{1}{2}\mathfrak{q}_{\eps}(\psi,\psi)
-(u,\psi)+\mathcal{H}^{*}(u)
\qquad\text{on }E_{\eps}\times L^{q}(Y).
$$
For fixed $\psi$, minimizing in $u$ gives $J_{\eps}(\psi)$ by \eqref{eq:fenchelgap}. For fixed $u$, the quadratic form in $\psi$ is indefinite. Its stationary equation is $\mathfrak{q}_{\eps}(\psi-Ku,w)=0$ for all $w\in E_{\eps}$, hence $\psi=Ku$. Substitution gives the dual functional
$$
I_{\eps}(u)=\mathcal{H}^{*}(u)-\frac{1}{2}(u,Ku),
\qquad
I_{\eps}'(u)[h]=(h,F_{q}(u)-Ku),
$$
where we used the symmetry of $K$. Thus $I_{\eps}'(u)=0$ if and only if $\psi=Ku$ solves \eqref{eq:main} and $u=F_{p}(\psi)$.

We will also use the difference between the two energies away from a critical point. Since $\mathfrak{q}_{\eps}(Ku,Ku)=(u,Ku)$, we have
\begin{equation}\label{eq:dualenergygap}
I_{\eps}(u)-J_{\eps}(Ku)
=\mathcal{H}^{*}(u)+\mathcal{H}(Ku)-(u,Ku)\geq0.
\end{equation}
In Lemma~\ref{lem:residual} we will see how this difference controls $\|D_{g}(Ku)-F_{p}(Ku)\|_{q}$.

\subsection{Normalization and maximization along rays}
For a nonzero solution $\psi$, the dual variable $u=F_{p}(\psi)$ satisfies $(u,Ku)=\|\psi\|_{p}^{p}>0$. We set
\begin{equation}\label{eq:dual}
\mathcal{B}(f)=(f,Kf),\qquad X_{\eps}=\{f\in L^{q}(Y):\mathcal{B}(f)=1\},\qquad
G_{\eps}(f)=\frac{1}{2n}\|f\|_{q}^{2n}.
\end{equation}
For the fixed $\eps$ we write $X=X_{\eps}$ and $G=G_{\eps}$, and suppress the dependence on $\eps$ also in $\mathcal{B}$. Every $u$ with $\mathcal{B}(u)>0$ is uniquely written as $u=tf$, where $t=\sqrt{\mathcal{B}(u)}>0$ and $f\in X$. For $b>0$ we write $X^{b}=\{f\in X:G(f)\leq b\}$. By a critical point in $X^{b}$ we mean a critical point of $G|_{X}$ with critical value at most $b$. Both $\mathcal{B}$ and $G$ are invariant under $f\mapsto\zeta f$ for $|\zeta|=1$.

By \eqref{eq:uniformcritical}, on $X$ we have $1\leq\|f\|_{q}\|Kf\|_{p}\leq C_{S}^{2}\|f\|_{q}^{2}$. In particular,
\begin{equation}\label{eq:dualbound}
G(f)\geq c_{0},\qquad
c_{0}=\min\left\{\frac{C_{S}^{-2n}}{2n},\frac{\cstar}{2}\right\}>0.
\end{equation}
This choice of $c_{0}$ is independent of $\eps$. To explain the exponent in $G$, fix $f\in X$ and put
\begin{equation}\label{eq:psiscaling}
\alpha(f)=\|f\|_{q},\qquad \beta(f)=\frac{1}{\|Kf\|_{p}},\qquad
\Psi(f)=\alpha(f)^{n}Kf .
\end{equation}
Write $\alpha=\alpha(f)$ and $\beta=\beta(f)$. Since $\mathcal{B}(f)=\mathfrak{q}_{\eps}(Kf,Kf)=1$, the two functionals on the corresponding rays are
$$
I_{\eps}(tf)=\frac{\alpha^{q}}{q}t^{q}-\frac{t^{2}}{2},
\qquad
J_{\eps}(tKf)=\frac{t^{2}}{2}-\frac{t^{p}}{p\beta^{p}}.
$$
Since $q<2<p$, the maxima occur at $t^{2-q}=\alpha^{q}$ and $t^{p-2}=\beta^{p}$, respectively. Using $q/(2-q)=p/(p-2)=n$, we obtain
\begin{align*}
\max_{t>0}I_{\eps}(tf)
&=I_{\eps}(\alpha^{n}f)=\frac{\alpha^{2n}}{2n}=G(f),\\
\max_{t>0}J_{\eps}(tKf)
&=J_{\eps}(\beta^{n}Kf)=\frac{\beta^{2n}}{2n}.
\end{align*}
Thus $\Psi(f)$ is obtained by applying $K$ to the maximizer of the dual functional on the ray through $f$. The two maximizing parameters agree exactly when $\alpha=\beta$. By H\"older's inequality $1=(f,Kf)\leq \alpha/\beta$. We therefore define the variational defect
$$
\mathfrak{d}(f)=\alpha(f)-\beta(f)\geq0.
$$
There is a useful interpretation of this difference. Indeed, we normalize first the two spinors separately by setting
$$
\widehat{f}=\frac{f}{\alpha},\qquad
\widehat{\psi}=\beta Kf.
$$
Since $\|\widehat{f}\|_{q}=\|\widehat{\psi}\|_{p}=1$ and $(\widehat{f},\widehat{\psi})=\beta/\alpha$, we have
\begin{equation}\label{eq:normalizedgap}
\mathcal{H}(\widehat{\psi})+\mathcal{H}^{*}(\widehat{f})
-(\widehat{f},\widehat{\psi})
=\frac{1}{p}+\frac{1}{q}-\frac{\beta}{\alpha}=\frac{\mathfrak{d}(f)}{\alpha(f)}.
\end{equation}
Thus $\mathfrak{d}(f)/\alpha(f)$ is the Fenchel--Young gap for the normalized pair. By \eqref{eq:fenchelgap} it vanishes if and only if $\widehat{f}=F_{p}(\widehat{\psi})$. The equality case also tells us in which direction to move $f$ when $\mathfrak{d}(f)>0$. In fact, if we define
$$
v_{f}=\beta F_{p}(\widehat{\psi})
=\frac{F_{p}(Kf)}{\|Kf\|_{p}^{p}}.
$$
Then $(v_{f},Kf)=1$ and $\|v_{f}\|_{q}=\beta$. For any $h\in L^{q}(Y)$ with $(h,Kf)=1$, H\"older's inequality gives $\|h\|_{q}\geq \beta$. Thus $v_{f}$ minimizes $\mathcal{H}^{*}$ on this affine hyperplane. The minimizer is unique by strict convexity. In particular
$$
\mathfrak{d}(f)=\|f\|_{q}-\|v_{f}\|_{q},\qquad
\mathfrak{d}(f)=0\quad\Longleftrightarrow\quad f=v_{f}.
$$

\begin{lemma}\label{lem:dualconversion}
A point $f\in X$ is critical for $G|_{X}$ if and only if $\mathfrak{d}(f)=0$. The map $f\mapsto\Psi(f)$ induces a bijection from these critical points to the nonzero weak solutions of \eqref{eq:main}. Its inverse is
$$
\psi\longmapsto \frac{F_{p}(\psi)}{\|\psi\|_{p}^{p/2}}.
$$
Both maps commute with the phase action and $J_{\eps}(\Psi(f))=G(f)$ at a critical point.
\end{lemma}
\begin{proof}
Write $\alpha=\alpha(f)$ and $\beta=\beta(f)$. The symmetry of $K$ gives $\mathcal{B}'(f)[h]=2(h,Kf)$. Since $\mathcal{B}'(f)[f]=2$ on $X$, the constraint is a smooth real hypersurface. We also have $G'(f)[h]=\alpha^{2n-q}(h,F_{q}(f))$. If $G'(f)=\lambda \mathcal{B}'(f)$, evaluation on $f$ yields $2\lambda=\alpha^{2n}$. Hence the equation for a constrained critical point is
\begin{equation}\label{eq:dualeuler}
F_{q}(f)=\alpha^{q}Kf .
\end{equation}
Taking the $L^{p}$ norms gives $\alpha^{q-1}=\alpha^{q}/\beta$, so $\alpha=\beta$. Conversely, if $\alpha=\beta$, equality holds in \eqref{eq:fenchelgap} for the pair in \eqref{eq:normalizedgap}. Thus $F_{q}(f/\alpha)=\beta Kf$, which gives \eqref{eq:dualeuler} by homogeneity.

If $\mathfrak{d}(f)=0$, then $\alpha=\beta$ and $f=v_{f}=\beta^{p}F_{p}(Kf)$. Since $n(p-2)=p$, we obtain
$$
F_{p}(\Psi(f))=\alpha^{n(p-1)}F_{p}(Kf)=\alpha^{n}f=D_{g}\Psi(f).
$$
The APS condition follows from $Kf\in W^{1,q}_{\APS}(Y)$, and the equality of the two maximizing parameters provides us with $J_{\eps}(\Psi(f))=G(f)$.

Let now $\psi$ be a nonzero solution and put $A=\|\psi\|_{p}^{p}$. For $f=A^{-1/2}F_{p}(\psi)$ we have $Kf=A^{-1/2}\psi$ by uniqueness. Hence $\mathcal{B}(f)=1$ and
$$
\|f\|_{q}=A^{1/q-1/2}=A^{1/(2n)}
=A^{1/2-1/p}=\|Kf\|_{p}^{-1}.
$$
It follows that $\mathfrak{d}(f)=0$ and $\Psi(f)=\psi$. Conversely, if $f$ is a critical point of $G|_{X}$, then $F_{p}(\Psi(f))=\alpha(f)^{n}f$ and $\|\Psi(f)\|_{p}^{p/2}=\alpha(f)^{n}$. Hence the inverse map in the statement recovers $f$. Equivariance follows from the complex linearity of $K$ and $F_{p}(\zeta\psi)=\zeta F_{p}(\psi)$ for $|\zeta|=1$.
\end{proof}

In particular every nonzero weak solution has energy at least $c_{0}$. We will use this estimate to exclude the simultaneous occurrence of a nonzero weak limit and a bubble.

\subsection{The quotient and the phase bundle}\label{subsec:reduction}
By Lemma~\ref{lem:dualconversion}, to count solutions up to phase we have to count the phase orbits of critical points of $G|_{X}$. We describe the quotient and its principal circle bundle.

For the space of phase orbits, we denote by $\mathbb{P}(L^{q}(Y))$ the space of complex lines in $L^{q}(Y)$ and by $[u]$ the line spanned by $u\neq 0$. Since $\mathcal{B}(\lambda u)=|\lambda|^{2}\mathcal{B}(u)$ for $\lambda\in\C$, a line meets $X$ if and only if $\mathcal{B}(u)>0$. In this case its intersection with $X$ is given by
$$
\left\{\zeta\frac{u}{\sqrt{\mathcal{B}(u)}}:|\zeta|=1\right\}.
$$
Consequently, the quotient is the open set of positive lines
$$
\mathcal{M}_{\eps,\C}=X/\Sph^{1}
\simeq\{[u]\in\mathbb{P}(L^{q}(Y)):\mathcal{B}(u)>0\}.
$$
We denote the projection by $\varpi_{\C}:X\to\mathcal{M}_{\eps,\C}$. In the complex case we abbreviate these to $\mathcal{M}_{\eps}$ and $\varpi$.

Let us describe its local sections. Fix $f_{0}\in X$ and a continuous complex linear functional $\ell$ with $\ell(f_{0})\neq0$. On the set of lines on which $\ell$ does not vanish, the formula $u_{\ell}=u/\ell(u)$ gives the unique representative satisfying $\ell(u_{\ell})=1$. This identifies the set of positive lines in this chart with an open subset of the affine hyperplane $\ell=1$. The changes of coordinates are smooth since they are obtained by dividing by a nonvanishing linear functional. The map
$$
s([u])=\frac{u_{\ell}}{\sqrt{\mathcal{B}(u_{\ell})}}
$$
is a smooth local section of $\varpi$. Every $f\in X$ over this chart is uniquely written as
$$
f=\frac{\ell(f)}{|\ell(f)|}\,s([f]).
$$
This gives a local trivialization of $\varpi$ as a principal circle bundle. In particular $d\varpi_{f}$ is onto and its kernel is the line $\R\,(if)$ tangent to the orbit.

We denote by $L_{\mathrm{taut}}$ the tautological line bundle over $\mathcal{M}_{\eps}$. Its fiber at $[u]$ is $\C u$. The restriction of $\mathcal{B}$ to this line is the square of a Hermitian norm. Thus $X$ is the unit circle bundle of $L_{\mathrm{taut}}$. We will use this description in Section~\ref{sec:orientation}.

Evaluating $G$ from \eqref{eq:dual} at $u/\sqrt{\mathcal{B}(u)}$ gives the functional on the quotient (see also~\cite[Equation~(6.1)]{Isobe})
$$
\overline{G}_{\eps,\C}([u])=\frac{1}{2n}\frac{\|u\|_{q}^{2n}}{\mathcal{B}(u)^{n}},
\qquad \mathcal{B}(u)>0.
$$
We abbreviate $\overline{G}_{\eps,\C}$ by $\overline{G}$ when considering the complex quotient. Since $G|_{X}=\overline{G}\circ\varpi$ and $d\varpi_{f}$ is onto, $[f]$ is critical for $\overline{G}$ if and only if $f$ is critical for $G|_{X}$. By Lemma~\ref{lem:dualconversion}, each such point corresponds to one phase orbit of nonzero solutions of \eqref{eq:main}, of energy $\overline{G}([f])$. The constraint also has a symplectic interpretation, which we discuss in Appendix~\ref{app:symplectic}. Only the principal bundle will be needed for the multiplicity proof.

\subsection{A map on the sublevel}
Starting at $f\in X$, we move a short distance towards $v_{f}$, the point of least norm in the hyperplane $(h,Kf)=1$. We then normalize to return to $X$. Since the direction $v_{f}-f$ is tangent to $X$, this normalization changes the norm only by a term of second order in the step size. We give the details since the same map will later be iterated on the whole sublevel.

\begin{lemma}\label{lem:step}
For every $b>c_{0}$ there is a continuous map $T=T_{\eps,b}:X^{b}\to X^{b}$ commuting with the phase action and satisfying
\begin{equation}\label{eq:descent}
G(f)-G(Tf)\geq c\,\mathfrak{d}(f)^{2},\qquad
\|Tf-f\|_{q}\leq C \mathfrak{d}(f).
\end{equation}
Here $c>0$ and $C$ can be chosen in terms of $b$, $n$ and $C_{S}$. The fixed points of $T$ are precisely the critical points in $X^{b}$.
\end{lemma}
\begin{proof}
For $f\in X^{b}$, write $\alpha=\alpha(f)$ and $\beta=\beta(f)$. Proposition~\ref{prop:criticalinverse} gives
\begin{equation}\label{eq:subbounds}
(C_{S}^{2}R_{b})^{-1}\leq \beta\leq \alpha\leq R_{b},\quad \text{ with }\quad
R_{b}=(2nb)^{1/(2n)}.
\end{equation}
Let $\tau=\kappa \mathfrak{d}(f)$ and $g=f+\tau(v_{f}-f)$, where $\kappa>0$ will be fixed below. If $\kappa R_{b}\leq1$, then $0\leq\tau\leq1$, so
$$
\|g\|_{q}\leq(1-\tau)\alpha+\tau \beta=\alpha-\kappa \mathfrak{d}(f)^{2}.
$$
On the other hand $(v_{f}-f,Kf)=0$. By symmetry,
$$
\mathcal{B}(g)=1+\tau^{2}\mathcal{B}(v_{f}-f),\qquad
|\mathcal{B}(v_{f}-f)|\leq C_{S}^{2}(\alpha+\beta)^{2}\leq C_{1},
$$
where $C_{1}=1+4C_{S}^{2}R_{b}^{2}$. Choose $\kappa$ so that in addition $C_{1}\kappa^{2}R_{b}^{2}\leq1/2$ and $2C_{1}R_{b}\kappa\leq1/2$. Then $\mathcal{B}(g)\geq1/2$ and we may put
$$
Tf=\frac{g}{\sqrt{\mathcal{B}(g)}}.
$$
Since $(1-x)^{-1/2}\leq1+2x$ for $0\leq x\leq1/2$, we have
\begin{align*}
\|Tf\|_{q}
&\leq (\alpha-\kappa \mathfrak{d}(f)^{2})(1+2C_{1}\kappa^{2}\mathfrak{d}(f)^{2})\\
&\leq \alpha-\kappa(1-2C_{1}R_{b}\kappa)\mathfrak{d}(f)^{2}
\leq \alpha-\frac{\kappa}{2}\mathfrak{d}(f)^{2}.
\end{align*}
This shows that $Tf\in X^{b}$. Since $\|Tf\|_{q}\geq C_{S}^{-1}$, the mean value theorem applied to $s^{2n}/(2n)$ leads to the first inequality of \eqref{eq:descent}. For the second we use
$$
\|Tf-f\|_{q}
\leq |\mathcal{B}(g)^{-1/2}-1|\|g\|_{q}+\tau\|v_{f}-f\|_{q}
\leq C(\tau^{2}+\tau)\leq C \mathfrak{d}(f).
$$
Notice that all the operations are continuous on $X^{b}$ by \eqref{eq:subbounds} and the continuity of $F_{p}:L^{p}\to L^{q}$. They also commute with multiplication by a constant phase. Finally, the two inequalities in \eqref{eq:descent} and Lemma~\ref{lem:dualconversion} characterize the fixed points.
\end{proof}

By equivariance, $T$ induces a continuous map on the reduced sublevel
$$
\mathcal{M}_{\eps}^{b}=\varpi(X^{b})
=\{[u]\in\mathcal{M}_{\eps}:\overline{G}([u])\leq b\},\qquad
\overline{T}([f])=[Tf],\quad f\in X^{b}.
$$
If $\overline{T}([f])=[f]$, then $G(Tf)=G(f)$, so \eqref{eq:descent} gives $\mathfrak{d}(f)=0$. Conversely, if $\mathfrak{d}(f)=0$, then $Tf=f$. Thus the fixed points of $\overline{T}$ are exactly the critical points of $\overline{G}$ in $\mathcal{M}_{\eps}^{b}$.

\subsection{Sequences for which the decrease tends to zero}
In the proof of \cite[Lemma~3.4, equations~(3.33)--(3.35)]{Isobe} the passage from a dual Palais--Smale sequence to the original equation starts with $F_{q}(u_{j})-Ku_{j}\to0$ in $L^{p}$. Here we only know that the decrease of $G$ under $T$ tends to zero. We use \eqref{eq:dualenergygap} to pass directly from this information to an estimate in $L^{q}$.

\begin{lemma}\label{lem:residual}
Let $b>c_{0}$ and let $T$ be the map of Lemma~\ref{lem:step}. For every $f\in X^{b}$, with $\psi=\Psi(f)$ as in \eqref{eq:psiscaling}, we have
\begin{equation}\label{eq:residualidentity}
\begin{aligned}
\|D_{g}\psi-F_{p}(\psi)\|_{q}^{2}
&\leq C_{b}\bigl(G(f)-J_{\eps}(\psi)\bigr)\\
&\leq C_{b}'\mathfrak{d}(f)
\leq C_{b}''\bigl(G(f)-G(Tf)\bigr)^{1/2}.
\end{aligned}
\end{equation}
The constants are independent of sufficiently small $\eps$. In particular, fix $\eps$ and suppose $f_{j}\in X^{b}$ and $G(f_{j})-G(Tf_{j})\to0$. Then $\psi_{j}=\Psi(f_{j})$ is bounded in $W^{1,q}_{\APS}(Y)\cap E_{\eps}$ and satisfies \eqref{eq:strongPS}. Moreover,
\begin{equation}\label{eq:PSenergy}
\|\psi_{j}\|_{p}^{p}=\|f_{j}\|_{q}^{2n}+o(1),\qquad
J_{\eps}(\psi_{j})=G(f_{j})+o(1).
\end{equation}
\end{lemma}
\begin{proof}
We keep using the notation $\alpha=\alpha(f)$, $\beta=\beta(f)$ and put
$$
u=\alpha^{n}f,\qquad \psi=Ku,\quad \text{ and } \quad v=F_{p}(\psi).
$$
Thus $u-v=D_{g}\psi-F_{p}(\psi)$ and $F_{q}(v)=\psi$. Since $I_{\eps}(u)=G(f)$, we can use \eqref{eq:dualenergygap} and the equality $\mathcal{H}(\psi)+\mathcal{H}^{*}(v)=(v,\psi)$ to write
$$
G(f)-J_{\eps}(\psi)
=\mathcal{H}^{*}(u)-\mathcal{H}^{*}(v)-(u-v,F_{q}(v)).
$$
We first bound this expression from below. On each spinor fiber the smallest eigenvalue of the real Hessian of $H_{q}(z)=|z|^{q}/q$ at $z\neq0$ is $(q-1)|z|^{q-2}$. Since $1<q<2$ and $|v+t(u-v)|\leq |u|+|v|$ for $0\leq t\leq1$, Taylor's formula with integral remainder gives
$$
G(f)-J_{\eps}(\psi)\geq\frac{q-1}{2}
\int_{Y}(|u|+|v|)^{q-2}|u-v|^{2}\dd v_{g}.
$$
We set the integrand equal to zero where $u=v=0$. If the segment passes through zero at some $t_{0}$, the second derivative along it has an integrable singularity of order $|t-t_{0}|^{q-2}$, so the same formula applies. Writing $S=|u|+|v|$, H\"older's inequality with exponents $2/q$ and $2/(2-q)$ yields
$$
\|u-v\|_{q}^{2}
\leq\left(\int_{Y}S^{q-2}|u-v|^{2}\dd v_{g}\right)
\|S\|_{q}^{2-q}.
$$
Here $\|u\|_{q}=\alpha^{n+1}$ and $\|v\|_{q}=\|\psi\|_{p}^{p-1} =(\alpha^{n}/\beta)^{p-1}$ are uniformly bounded by \eqref{eq:subbounds}. This proves the first inequality in \eqref{eq:residualidentity}.

For the upper bound we use $\mathcal{B}(u)=\alpha^{2n}$ and $n(p-2)=p$ to obtain
\begin{align*}
\|\psi\|_{p}^{p}&=\alpha^{2n}\left(\frac{\alpha}{\beta}\right)^{p},\\
G(f)-J_{\eps}(\psi)
&=\frac{\alpha^{2n}}{p}\left(\left(\frac{\alpha}{\beta}\right)^{p}-1\right)
\leq C_{b}(\alpha-\beta).
\end{align*}
The last estimate follows from the mean value theorem since $\beta$ is bounded away from zero and $\beta\leq \alpha\leq R_{b}$. We now use \eqref{eq:descent} to conclude \eqref{eq:residualidentity}.

In particular the $L^{q}$ norm of the error in the equation is at most $C\bigl(G(f)-G(Tf)\bigr)^{1/4}$. For the sequence in the statement, $\mathfrak{d}(f_{j})\to0$, so $\alpha(f_{j})/\beta(f_{j})\to1$. The two identities above imply \eqref{eq:PSenergy}, and \eqref{eq:residualidentity} gives \eqref{eq:strongPS}. The bounds in $W^{1,q}_{\APS}(Y)$ and $E_{\eps}$ follow by applying Proposition~\ref{prop:criticalinverse} to $\psi_{j}=K(\alpha(f_{j})^{n}f_{j})$.
\end{proof}

\begin{remark}\label{rem:PS}
The same conclusion holds for a bounded constrained Palais--Smale sequence. Write $\alpha_{j}=\alpha(f_{j})$ and $\beta_{j}=\beta(f_{j})$. To see this, for $h\in L^{q}$ set $\Pi_{j}h=h-(h,Kf_{j})f_{j}$. Then $\Pi_{j}h\in T_{f_{j}}X$ and $\|\Pi_{j}h\|_{q}\leq C\|h\|_{q}$. If the norm of the constrained differential tends to zero, we have
$$
\alpha_{j}^{2n-q}\bigl(h,F_{q}(f_{j})-\alpha_{j}^{q}Kf_{j}\bigr)
=G'(f_{j})[\Pi_{j}h]=o(1)\|h\|_{q}.
$$
Taking the supremum for $\|h\|_{q}\leq1$ and using $\alpha_{j}\geq C_{S}^{-1}$, we obtain $\|F_{q}(f_{j})-\alpha_{j}^{q}Kf_{j}\|_{p}\to0$. Consequently $|\alpha_{j}^{q-1}-\alpha_{j}^{q}/\beta_{j}|\to0$ and $\mathfrak{d}(f_{j})\to0$. The first two inequalities in \eqref{eq:residualidentity} now give \eqref{eq:strongPS}. The two energy identities in the proof of Lemma~\ref{lem:residual} again yield \eqref{eq:PSenergy}.
\end{remark}

\subsection{The first concentration level}\label{sec:ground}
We finish this section by studying the energy levels and the profile of Palais-Smale sequences in a specific energy window. Lemma~\ref{lem:residual} allows us to apply Theorem~\ref{thm:profiles} to $\Psi(f_{j})$ whenever $G(f_{j})-G(Tf_{j})\to 0$ on a fixed sublevel. We want to choose the energy sublevel so that any failure of compactness is due to a single Euclidean ground state. For this purpose we first determine which energies can occur in the splitting \eqref{eq:energysplit} near $\cstar$.

The classification of the Euclidean ground states is due to Borrelli, Malchiodi and Wu~\cite{BMW}. The stability of the sharp spinorial Sobolev inequality was subsequently established by Wang and Zhang~\cite{WangZhang}. Here we need the isolation of the ground-state energy among the energies of entire solutions, for which we use~\cite[Corollary~4.4]{Xu}.

\begin{proposition}\label{thm:groundgap}
There exists $\delta_{E}>0$, depending only on $n$, such that every nonzero entire solution $U$ satisfies either
$$
J_{\R^{n}}(U)=\cstar
\qquad\text{or}\qquad
J_{\R^{n}}(U)\geq\cstar+\delta_{E}.
$$
\end{proposition}

This follows from the Sobolev embedding $\dot{H}^{1/2}(\R^{n})\hookrightarrow L^{p}(\R^{n})$ and duality. Indeed, we have
$$
\|U\|_{\dot{H}^{1/2}}=\|D_{0}U\|_{\dot{H}^{-1/2}}\leq C\|D_{0}U\|_{q}.
$$
Consequently, our entire solutions belong to the energy space considered in~\cite{Xu}. The conclusion then follows directly from~\cite[Corollary~4.4]{Xu}, since
$$
J_{\R^{n}}(U)=\frac{1}{2n}
\int_{\R^{n}}|U|^{p}\dd z.
$$

We can now decide the energy window where we would investigate the existence of critical points for $G|_{X}$. Fix a number $b$ satisfying
\begin{equation}\label{eq:band}
\cstar<b<\min\{2\cstar,\cstar+\delta_{E},\cstar+c_{0}\}.
\end{equation}
Here $c_{0}$ is the number in \eqref{eq:dualbound}. We use the map $T$ of Lemma~\ref{lem:step} on $X^{b}$. For every $f\in X^{b}$ we define a probability measure on the compact manifold with boundary $Y$ by
\begin{equation}\label{eq:measure}
\mu_{f}=\frac{|Kf|^{p}\dd v_{g}}{\|Kf\|_{p}^{p}}
=\frac{|\Psi(f)|^{p}\dd v_{g}}{\|\Psi(f)\|_{p}^{p}}.
\end{equation}
Both expressions are unchanged by the phase action.

\begin{lemma}\label{lem:firstlevel}
Suppose $f_{j}\in X^{b}$, $G(f_{j})\to c$ and $G(f_{j})-G(Tf_{j})\to 0$. After extracting a subsequence one of the following alternatives holds.
\begin{enumerate}
\item[(i)] The sequence converges strongly in $L^{q}$ to a critical point of $G|_{X}$ at level $c$.
\item[(ii)] We have $c=\cstar$ and $\mu_{f_{j}}\rightharpoonup\delta_{y}$ for some $y\in Y$, where convergence is tested against continuous functions on $Y$.
\end{enumerate}
\end{lemma}
\begin{proof}
By Lemma~\ref{lem:residual}, $\psi_{j}=\Psi(f_{j})$ satisfies the hypotheses of Theorem~\ref{thm:profiles} and $J_{\eps}(\psi_{j})\to c$. Consequently
$$
c=J_{\eps}(\psi_{\infty})+\sum_{\alpha=1}^{k}J_{\R^{n}}(U^{\alpha}).
$$
Each term is nonnegative. If $k=0$, \eqref{eq:profiledecomp} implies strong convergence in $W^{1,q}$. Since $\alpha(f_{j})\to(2nc)^{1/(2n)}>0$, we get
$$
f_{j}=\alpha(f_{j})^{-n}D_{g}\psi_{j}
\longrightarrow (2nc)^{-1/2}D_{g}\psi_{\infty}\quad\text{in }L^{q}.
$$
By \eqref{eq:PSenergy}, $\|\psi_{\infty}\|_{p}^{p}=2nc>0$. Since $\psi_{\infty}$ solves \eqref{eq:main}, we can write the limit as
$$
f_{\infty}=\frac{D_{g}\psi_{\infty}}{\sqrt{2nc}}
=\frac{F_{p}(\psi_{\infty})}{\|\psi_{\infty}\|_{p}^{p/2}}.
$$
By Lemma~\ref{lem:dualconversion}, $f_{\infty}$ is a critical point of $G|_{X}$ with $G(f_{\infty})=J_{\eps}(\psi_{\infty})=c$. This proves (i).

Suppose $k\geq1$. Each bubble has energy at least $\cstar$ by Proposition~\ref{thm:groundgap}. Since $c<2\cstar$, there is only one bubble. The inequality $c<\cstar+\delta_{E}$ forces its energy to be $\cstar$. Finally, if $\psi_{\infty}\neq 0$, Lemma~\ref{lem:dualconversion} and \eqref{eq:dualbound} would give $c\geq\cstar+c_{0}$. The last restriction in \eqref{eq:band} excludes this possibility. Thus $\psi_{\infty}=0$ and $c=\cstar$.

By compactness of $Y$, we may assume, after passing to a subsequence, that the center of the bubbling sequence $a_{j}^{1}\to y\in Y$. Recall that the transplanted bubble $U_{j}^{1}$ satisfies
$$
\supp U_{j}^{1}\subset B_{\rho_{j}^{1}}(a_{j}^{1})
\subset Y,
\qquad \rho_{j}^{1}\to0.
$$
In particular, for every $x\in\supp U_{j}^{1}$, we have
$$
d_{g}(x,y)\leq \rho_{j}^{1}+d_{g}(a_{j}^{1},y)
\longrightarrow 0
$$
uniformly in $x$. Notice that this remains valid when $y\in\partial Y$. Since $\psi_{\infty}=0$ and there is only one bubble, \eqref{eq:densitysplit} gives
$$
\big\||\psi_{j}|^{p}-|U_{j}^{1}|^{p}\big\|_{L^{1}(Y)}
\longrightarrow 0.
$$
Moreover, by \eqref{eq:PSenergy} and the fact that $G(f_{j})\to\cstar$, we have
$$
\int_{Y}|\psi_{j}|^{p}\dd v_{g}
\longrightarrow 2n\cstar=\Astar.
$$
Consequently,
$$
\int_{Y}|U_{j}^{1}|^{p}\dd v_{g}\longrightarrow\Astar.
$$

Let now $\xi\in C(Y)$. Since $Y$ is compact, $\xi$ is uniformly continuous. The preceding estimate on the support
of $U_{j}^{1}$ therefore gives
$$
\sup_{x\in\supp U_{j}^{1}}|\xi(x)-\xi(y)|
\longrightarrow0.
$$
It follows that
\begin{align*}
&\left|\int_{Y}\xi|U_{j}^{1}|^{p}\dd v_{g}
-\xi(y)\int_{Y}|U_{j}^{1}|^{p}\dd v_{g}\right|\\
&\qquad\leq
\sup_{x\in\supp U_{j}^{1}}|\xi(x)-\xi(y)|
\int_{Y}|U_{j}^{1}|^{p}\dd v_{g}
\longrightarrow0.
\end{align*}
On the other hand, by \eqref{eq:densitysplit}, we have
$$
\left|\int_{Y}\xi
\big(|\psi_{j}|^{p}-|U_{j}^{1}|^{p}\big)\dd v_{g}\right|
\leq\|\xi\|_{\infty}
\big\||\psi_{j}|^{p}-|U_{j}^{1}|^{p}\big\|_{1}
\longrightarrow0.
$$
Combining these estimates, we obtain
$$
\int_{Y}\xi|\psi_{j}|^{p}\dd v_{g}
\longrightarrow\Astar\,\xi(y).
$$
Using the definition of $\mu_{f_{j}}$ in \eqref{eq:measure},
we conclude that
$$
\int_{Y}\xi\dd\mu_{f_{j}}=\frac{\displaystyle\int_{Y}\xi|\psi_{j}|^{p}\dd v_{g}}
{\displaystyle\int_{Y}|\psi_{j}|^{p}\dd v_{g}}
\longrightarrow \xi(y).
$$
Thus $\mu_{f_{j}}\rightharpoonup\delta_{y}$, which proves (ii).
\end{proof}

At the energy $\cstar$ both alternatives have to be taken into account. In particular, nothing in this argument rules out the existence of a solution on $Y$ with the same energy as a Euclidean ground state.

\section{An open cover of the dual sublevel}\label{sec:cover}
We keep $\eps$ and $b$ fixed as in \eqref{eq:band}. The two alternatives in Lemma~\ref{lem:firstlevel} provide different information about a sequence. Strong convergence in $L^{q}$ allows us to choose a phase near an orbit of critical points. In the case of concentration, the measures $\mu_{f_{j}}$ determine a point of $Y$ independently of the phase. We will use these two observations to construct an open cover of $X^{b}$ and then pull it back to the parameter space of our test spinors.

\subsection{A center for the concentrating measures}
We give the space $\mathcal{P}(Y)$ of probability measures the topology of weak convergence. For instance, since $Y$ is compact, a metric inducing this topology is
$$
d_{\mathcal{P}}(\mu,\nu)=
\sup_{\|\xi\|_{\infty}+\operatorname{Lip}(\xi)\leq1}
\left|\int_{Y}\xi\dd\mu-\int_{Y}\xi\dd\nu\right|.
$$
Here the Lipschitz constant may be computed using the distance of $M$ restricted to $Y$. The class of test functions is compact in $C(Y)$ by the Arzel\`a--Ascoli theorem, so weak convergence is uniform on it. Conversely Lipschitz functions are dense in $C(Y)$.

\begin{lemma}\label{lem:center}
There is an open neighborhood $\mathcal{N}$ of $\{\delta_{y}:y\in Y\}$ in $\mathcal{P}(Y)$ and a continuous map $\mathfrak{b}_{0}:\mathcal{N}\to Y$ with $\mathfrak{b}_{0}(\delta_{y})=y$. The set
$$
\mathcal{U}_{\mathrm{conc}}=\{f\in X^{b}:\mu_{f}\in\mathcal{N}\}
$$
is relatively open and invariant under the phase action. The map $\mathfrak{b}(f)=\mathfrak{b}_{0}(\mu_{f})$ on $\mathcal{U}_{\mathrm{conc}}$ is continuous and constant on each phase orbit.
\end{lemma}
\begin{proof}
Embed the closed manifold $M$ smoothly into a Euclidean space by $\iota:M\to\R^{L}$. A tubular neighborhood of $\iota(M)$ admits a continuous projection onto $\iota(M)$. We also have a retraction of a neighborhood of $Y$ in $M$ onto $Y$. In fact, in the part of each deleted ball given by $\eps/2<r\leq\eps$, send $\exp_{p_{a}}(r\theta)$ to $\exp_{p_{a}}(\eps\theta)$ and keep every point of $Y$ fixed. Composing the two projections and $\iota^{-1}$ in the appropriate order gives a continuous map $\mathcal{R}_{Y}:O\to Y$ on an open neighborhood $O$ of $\iota(Y)$ with $\mathcal{R}_{Y}(\iota(y))=y$. Now put
$$
m(\mu)=\int_{Y}\iota(x)\dd\mu(x),\qquad
\mathcal{N}=m^{-1}(O),\qquad \mathfrak{b}_{0}=\mathcal{R}_{Y}\circ m.
$$
The coordinates of $\iota$ are continuous, so the first moment is continuous, and $m(\delta_{y})=\iota(y)$. For the assertion on the dual sublevel we establish a useful estimate. If $v,w$ have $L^{p}$ norms between two fixed positive constants, then
\begin{align*}
\left\|\frac{|v|^{p}}{\|v\|_{p}^{p}}
-\frac{|w|^{p}}{\|w\|_{p}^{p}}\right\|_{1}
&\leq \frac{2}{\|v\|_{p}^{p}}\big\||v|^{p}-|w|^{p}\big\|_{1}\\
&\leq C(\|v\|_{p}+\|w\|_{p})^{p-1}\|v-w\|_{p}.
\end{align*}
The first inequality follows by adding and subtracting $|w|^{p}/\|v\|_{p}^{p}$ and using $|\|v\|_{p}^{p}-\|w\|_{p}^{p}|\leq\big\||v|^{p}-|w|^{p}\big\|_{1}$. For the second use \eqref{eq:densitycontinuity}. Taking $v=Kf$, $w=K\widetilde{f}$ and using \eqref{eq:subbounds} and \eqref{eq:uniformcritical}, we obtain
\begin{equation}\label{eq:masscontinuity}
d_{\mathcal{P}}(\mu_{f},\mu_{\widetilde{f}})
\leq C\|f-\widetilde{f}\|_{q}\qquad(f,\widetilde{f}\in X^{b}).
\end{equation}
The assertions follow since $|K(\zeta f)|=|Kf|$ for $|\zeta|=1$.
\end{proof}

\subsection{A choice of representative near the critical points}\label{subsec:representatives}
We now isolate the construction of local representatives in a form that applies to either symmetry group. Let $\mathbb{K}=\C$ or $\mathbb{K}=\mathbb{H}$ and let
$$
\mathcal{G}_{\mathbb{K}}=\{\tau\in\mathbb{K}:|\tau|=1\},
\qquad d_{\mathbb{K}}=\dim_{\R}\mathbb{K}.
$$
We write the actions on the right, with $f\cdot\tau=\tau f$ in the complex case, and use the quotient notation
$$
\mathcal{M}_{\eps,\mathbb{K}}=X/\mathcal{G}_{\mathbb{K}},
\quad
\varpi_{\mathbb{K}}:X\longrightarrow\mathcal{M}_{\eps,\mathbb{K}},
\quad
\mathcal{M}_{\eps,\mathbb{K}}^{b}=\varpi_{\mathbb{K}}(X^{b}).
$$
For $\mathbb{K}=\C$ this is the quotient constructed in Subsection~\ref{subsec:reduction}. For the argument below we assume a right $\mathbb{K}$-module structure on the spinor fibers with $|f\cdot\lambda|=|\lambda||f|$ for $\lambda\in\mathbb{K}$, preserving $X$ and $G$ under the unit group. These assumptions imply freeness on $X$ and invariance of $X^{b}$, and $G|_{X}$ descends to $\overline{G}_{\eps,\mathbb{K}}$. They hold for the complex action by Section~\ref{sec:dual}. For $\mathbb{K}=\mathbb{H}$ they will be verified in Subsection~\ref{subsec:quaternionic}, in dimensions $n\equiv2,3,4\pmod{8}$. The argument for the local representatives is independent of that verification.

When there are finitely many distinct critical values $c_{1},\ldots,c_{k}$ in $X^{b}$, put
$$
\mathcal{K}_{i}=\{f\in X:G(f)=c_{i},\ (G|_{X})'(f)=0\}.
$$
If there are no critical points, we set $k=0$. All neighborhoods below are relative to $X^{b}$.

\begin{lemma}\label{lem:phase}
Suppose there are only finitely many $\mathcal{G}_{\mathbb{K}}$-orbits of critical points in $X^{b}$. For each $i$ there exist an invariant open neighborhood $\mathcal{V}_{i}$ of $\mathcal{K}_{i}$ in $X^{b}$ and a continuous map
\begin{equation}\label{eq:phasemap}
\sigma_{i}:\mathcal{V}_{i}\longrightarrow\mathcal{G}_{\mathbb{K}},
\qquad \sigma_{i}(f\cdot\tau)=\sigma_{i}(f)\tau.
\end{equation}
In particular $[f]\mapsto f\cdot\sigma_{i}(f)^{-1}$ is a continuous section of the quotient map on the image of $\mathcal{V}_{i}$.
\end{lemma}
\begin{proof}
Let $f_{0}\in X$ and let $(e_{0},\ldots,e_{d_{\mathbb{K}}-1})$ be the standard real orthonormal basis of $\mathbb{K}$, with $e_{0}=1$. We use the real pairing $(\cdot,\cdot)$ of Section~\ref{sec:dual} and define the real linear map
$$
L_{f_{0}}(f)=\frac{1}{\|f_{0}\|_{q}^{q}}
\sum_{\alpha=0}^{d_{\mathbb{K}}-1}e_{\alpha}
(F_{q}(f_{0}\cdot e_{\alpha}),f).
$$
Here $F_{q}(f_{0}\cdot e_{\alpha})\in L^{p}$ since $(q-1)p=q$. The norm identity for the module gives $F_{q}(f_{0}\cdot e_{\alpha})=F_{q}(f_{0})\cdot e_{\alpha}$. Thus for $\zeta\in\mathbb{K}$,
$$
\Rea(\overline{\zeta}L_{f_{0}}(f))
=\frac{(F_{q}(f_{0})\cdot\zeta,f)}{\|f_{0}\|_{q}^{q}}.
$$
Taking the supremum over $|\zeta|=1$ and using H\"older's inequality gives $|L_{f_{0}}(f)|\leq\|f\|_{q}/\|f_{0}\|_{q}$. Polarizing the pointwise identity $|f_{0}\cdot\zeta|^{2}=|f_{0}|^{2}|\zeta|^{2}$ over $\R$ gives
$$
\Rea\ip{f_{0}\cdot\zeta}{f_{0}}=|f_{0}|^{2}\Rea(\overline{\zeta}).
$$
It follows that $L_{f_{0}}(f_{0})=1$.

Simultaneous right multiplication by $\tau^{-1}$ for $\tau\in\mathcal{G}_{\mathbb{K}}$ preserves the real pairing, by polarization of the same norm identity. Hence
\begin{align*}
\Rea(\overline{\zeta}L_{f_{0}}(f\cdot\tau))
&=\Rea(\overline{\zeta\tau^{-1}}L_{f_{0}}(f))\\
&=\Rea(\overline{\zeta}L_{f_{0}}(f)\tau).
\end{align*}
In the last equality we used $\tau^{-1}=\overline{\tau}$ and $\Rea(ab)=\Rea(ba)$, valid also for quaternions. Consequently $L_{f_{0}}(f\cdot\tau)=L_{f_{0}}(f)\tau$ and $L_{f_{0}}(f_{0}\cdot\tau)=\tau$. Using the norm bound for $L_{f_{0}}$ we have
$$
|L_{f_{0}}(f)|\geq 1-
\frac{\dist_{L^{q}}(f,f_{0}\cdot\mathcal{G}_{\mathbb{K}})}{\|f_{0}\|_{q}}.
$$
On the invariant open neighborhood
$$
\mathcal{V}(f_{0},r)=
\{f\in X:\dist_{L^{q}}(f,f_{0}\cdot\mathcal{G}_{\mathbb{K}})<r\},
\qquad 0<r<\frac{\|f_{0}\|_{q}}{2},
$$
we may therefore put $\sigma_{f_{0}}(f)=L_{f_{0}}(f)/|L_{f_{0}}(f)|$. This map is continuous and satisfies \eqref{eq:phasemap}. Notice that
$$
(f\cdot\tau)\cdot\sigma_{f_{0}}(f\cdot\tau)^{-1}
=f\cdot\sigma_{f_{0}}(f)^{-1}.
$$
The resulting local trivialization also proves the principal-bundle property in the quaternionic case; in the complex case it is an explicit choice of the local sections of Subsection~\ref{subsec:reduction}.

For each $i$, the critical set $\mathcal{K}_{i}$ is a finite disjoint union of compact orbits. Choose the radii of their neighborhoods smaller than one third of the least distance between distinct orbits at level $c_{i}$ if there is more than one orbit. Intersecting with $X^{b}$ and taking the union gives an invariant open neighborhood $\mathcal{V}_{i}$. On its disjoint orbit neighborhoods define $\sigma_{i}$ by the corresponding $\sigma_{f_{0}}$. The map is continuous and equivariant on the union, which proves the lemma.
\end{proof}

Thus one open set suffices for all the orbits at a given critical value, even if several such orbits have the same energy. The finiteness assumption is made separately for each group; in particular the argument for quaternionic orbits does not require finiteness of phase orbits.

\subsection{The covering argument}
In place of the classical deformation lemma in Lusternik--Schnirelmann theory, we use the iterates of the map $T$ of Lemma~\ref{lem:step}. Since compactness may fail at $\cstar$, one must account not only for neighborhoods of critical sets but also for sequences concentrating at this level. Indeed, if $f_{j}\in X^{b}$ satisfies
$$
G(f_{j})-G(Tf_{j})\longrightarrow0,
$$
we may assume, after passing to a subsequence, that $G(f_{j})$ converges. By Lemma~\ref{lem:firstlevel}, a further subsequence either converges strongly in $L^{q}$ to a critical point or concentrates at a point of $Y$ at level $\cstar$ in the sense of the measures $\mu_{f_{j}}$. In the first case Lemma~\ref{lem:phase} gives a continuous choice of representative near the critical orbit; in the second case Lemma~\ref{lem:center} gives a center of concentration.

The cover will have one open set for each critical value and an additional open set for concentration. For each critical level we need to choose a single iterate of $T$, independently of the initial point $f\in X^{b}$: if two different iterates of $f$ belong to $\mathcal{V}_{i}$, there is no reason for the representatives obtained from them to agree. We use these continuous choices in Section~\ref{sec:orientation} to estimate the number of critical values.

\begin{proposition}\label{prop:cover}
Suppose that $G|_{X}$ has finitely many distinct critical values $c_{1},\ldots,c_{k}$ in $[c_{0},b]$, and let $\mathcal{V}_{i}$ be any relative open neighborhood of the whole critical set $\mathcal{K}_{i}$ at level $c_{i}$. There exist nonnegative integers $j_{*},j_{1},\ldots,j_{k}$ such that
\begin{equation}\label{eq:cover}
X^{b}=(T^{j_{*}})^{-1}(\mathcal{U}_{\mathrm{conc}})\ \cup\
\bigcup_{i=1}^{k}(T^{j_{i}})^{-1}(\mathcal{V}_{i}).
\end{equation}
On the first set we have the center $\mathfrak{b}\circ T^{j_{*}}$. Whenever the neighborhoods are invariant under a group action commuting with $T$, so are the corresponding inverse images. For the neighborhoods of Lemma~\ref{lem:phase}, when $T$ commutes with the corresponding group and $\mathfrak{b}$ is invariant under it, we obtain an invariant center and the equivariant maps $\sigma_{i}\circ T^{j_{i}}$.
\end{proposition}
\begin{proof}
For $f\in X^{b}$ put
$$
\Delta_{T}(f)=G(f)-G(Tf)\geq0.
$$
By Lemma~\ref{lem:firstlevel}, if $\Delta_{T}(f_{j})\to0$ and $G(f_{j})\to s$, then $s$ belongs to the finite set
$$
\mathcal{L}=\{\cstar,c_{1},\ldots,c_{k}\}.
$$
We arrange the distinct elements of $\mathcal{L}$ in decreasing order $s_{1}>\cdots>s_{L}$. To each $s\in\mathcal{L}$ we associate the invariant open set
$$
O_{s}=
\begin{cases}
\mathcal{V}_{i},&s=c_{i}\neq\cstar,\\
\mathcal{U}_{\mathrm{conc}},&s=\cstar\notin\{c_{1},\ldots,c_{k}\},\\
\mathcal{U}_{\mathrm{conc}}\cup\mathcal{V}_{i},&s=\cstar=c_{i}.
\end{cases}
$$
If $c_{i}=\cstar$, we must account for both alternatives in Lemma~\ref{lem:firstlevel}. The set $\mathcal{V}_{i}$ contains a neighborhood of every critical point at level $\cstar$, while $\mathcal{U}_{\mathrm{conc}}$ accounts for sequences whose mass concentrates at a point. This explains the union in the last case.

\smallskip
\noindent
\emph{Claim 1.} For every $s\in\mathcal{L}$ there exists $\eta_{s}>0$ such that
\begin{equation}\label{eq:dropband}
G(f)\leq s+\eta_{s},\qquad f\notin O_{s}
\quad\Longrightarrow\quad G(Tf)<s-\eta_{s}.
\end{equation}
Thus, once the energy is at most $s+\eta_{s}$, either $f$ belongs to $O_{s}$ or one more application of $T$ takes the energy below $s-\eta_{s}$.

Indeed, if the claim fails, taking $\eta_{s}=1/j$ and using $G(Tf)\leq G(f)$, we find $f_{j}\in X^{b}\setminus O_{s}$ with
$$
s-\frac{1}{j}\leq G(Tf_{j})\leq G(f_{j})\leq s+\frac{1}{j}.
$$
In particular, $G(f_{j})\to s$ and $0\leq\Delta_{T}(f_{j})\leq2/j\to0$. In the first alternative of Lemma~\ref{lem:firstlevel}, a subsequence converges strongly in $L^{q}$ to a critical point $f_{\infty}$ at level $s$. Thus $s=c_{i}$ for some $i$ and $f_{\infty}\in\mathcal{K}_{i}$. Since $\mathcal{V}_{i}$ is an open neighborhood of $\mathcal{K}_{i}$, the terms of this subsequence eventually belong to $\mathcal{V}_{i}\subset O_{s}$. In the second alternative, $s=\cstar$ and, along a subsequence, $\mu_{f_{j}}\rightharpoonup\delta_{y}$ for some $y\in Y$. The neighborhood $\mathcal{N}$ of Lemma~\ref{lem:center} contains $\delta_{y}$. Thus $\mu_{f_{j}}\in\mathcal{N}$ for large $j$ along this subsequence, which gives $f_{j}\in\mathcal{U}_{\mathrm{conc}}\subset O_{s}$. Both alternatives contradict the choice of $f_{j}$.

Notice that decreasing the $\eta_{s}$ preserves \eqref{eq:dropband}. We may therefore assume that the intervals
$$
I_{s}=(s-\eta_{s},s+\eta_{s}),\qquad s\in\mathcal{L},
$$
have pairwise disjoint closures. We allow $s=b$, since \eqref{eq:dropband} only concerns points of $X^{b}$.

\smallskip
\noindent
\emph{Claim 2.} There exists an integer $J\geq1$ such that for every $f\in X^{b}$ at least one of the points
$$
f,Tf,\ldots,T^{J-1}f
$$
has energy in $\bigcup_{s\in\mathcal{L}}I_{s}$.

To see the uniformity in $f$, observe that the total decrease over any number of iterations is bounded. Indeed, by \eqref{eq:dualbound},
$$
\sum_{\nu=0}^{J-1}\Delta_{T}(T^{\nu}f)
=G(f)-G(T^{J}f)\leq b-c_{0},
$$
where $T^{0}$ denotes the identity. If the claim fails, for every $J\geq1$ we can choose $f_{J}\in X^{b}$ such that the energies of all these $J$ points lie outside the indicated intervals. At least one of the $J$ terms in the sum is no greater than their average. Hence there exists $0\leq\nu_{J}<J$ such that, for $g_{J}=T^{\nu_{J}}f_{J}$, we have
$$
0\leq\Delta_{T}(g_{J})\leq\frac{b-c_{0}}{J},\qquad
G(g_{J})\notin\bigcup_{s\in\mathcal{L}}I_{s}.
$$
Since $c_{0}\leq G(g_{J})\leq b$, we can pass to a subsequence for which $G(g_{J})\to c$. Lemma~\ref{lem:firstlevel} gives $c\in\mathcal{L}$. But then $G(g_{J})\in I_{c}$ for large $J$, a contradiction. This proves the claim.

Since $T$ maps $X^{b}$ into itself, we can apply Claim 2 with $T^{a}f$ in place of $f$ for any integer $a\geq0$. Thus every block of $J$ consecutive iterates contains a point whose energy belongs to one of the intervals $I_{s}$. The same $J$ works for all $a$ and all $f\in X^{b}$.

\smallskip
\noindent
We claim now that we can choose the iterate. Indeed, We show that
$$
X^{b}=\bigcup_{r=1}^{L}(T^{rJ})^{-1}(O_{s_{r}}).
$$
Suppose otherwise and choose $f\in X^{b}$ such that $T^{rJ}f\notin O_{s_{r}}$ for every $1\leq r\leq L$. Write $E_{\nu}=G(T^{\nu}f)$. The sequence $(E_{\nu})$ is nonincreasing.

By Claim 2, at least one of $E_{1},\ldots,E_{J}$ belongs to one of the intervals $I_{s}$. Since $I_{s_{1}}$ is the highest of these intervals, we have $E_{J}\leq s_{1}+\eta_{s_{1}}$. Now $T^{J}f\notin O_{s_{1}}$, so \eqref{eq:dropband} gives
$$
E_{J+1}<s_{1}-\eta_{s_{1}}.
$$
In particular, no subsequent energy can belong to $I_{s_{1}}$.

Suppose inductively that $2\leq r\leq L$ and that
$$
E_{(r-1)J+1}<s_{r-1}-\eta_{s_{r-1}}.
$$
All the energies in the next block
$$
E_{(r-1)J+1},\ldots,E_{rJ}
$$
lie below the first $r-1$ intervals. By Claim 2, one of these energies belongs to $I_{s_{\ell}}$ for some $\ell\geq r$. Since $E_{rJ}$ is the smallest energy in the block, it follows that $E_{rJ}\leq s_{r}+\eta_{s_{r}}$. Using $T^{rJ}f\notin O_{s_{r}}$ in \eqref{eq:dropband}, we obtain
$$
E_{rJ+1}<s_{r}-\eta_{s_{r}}.
$$
This proves the induction. For $r=L$ we conclude that every energy from $E_{LJ+1}$ onwards lies below all the intervals $I_{s}$. This contradicts Claim 2 applied to $T^{LJ+1}f$ and proves the asserted covering.

We now take $j_{*}=rJ$ when $s_{r}=\cstar$ and $j_{i}=rJ$ when $s_{r}=c_{i}$. If $c_{i}=\cstar$, the two integers coincide and
$$
(T^{rJ})^{-1}(O_{s_{r}})
=(T^{rJ})^{-1}(\mathcal{U}_{\mathrm{conc}})\cup(T^{rJ})^{-1}(\mathcal{V}_{i}).
$$
This gives \eqref{eq:cover}, including the case $k=0$, in which $X^{b}=(T^{J})^{-1}(\mathcal{U}_{\mathrm{conc}})$. Every inverse image in \eqref{eq:cover} is relatively open since $T$ is continuous. If the respective neighborhood is invariant under a group action commuting with $T$, its inverse image is invariant under that action as well. For the phase action this commutation follows from Lemma~\ref{lem:step}; for the quaternionic action it will be verified in Subsection~\ref{subsec:quaternionic}. For either action the equivariance of the representative maps follows from Lemma~\ref{lem:phase}.
\end{proof}

The integers in \eqref{eq:cover} may depend on $\eps$ and $b$, but they are fixed on the entire sublevel. In particular we can first fix $j_{*}$ and then apply Lemma~\ref{lem:linkrecovery} to choose the boundary of the parameter disk uniformly in the center and the spinor orientation.

\section{A family of test spinors with all orientations}\label{sec:coron}
The test family to which we apply Proposition~\ref{prop:cover} is parametrized by the open unit disk in $\R^{n}$ times the unit sphere in $\Delta_{n}\simeq\C^{N}$. For each spinorial orientation the center moves from a puncture towards its linking sphere while the scale tends to zero. The difficulty is to keep the energy below $b_{\eps}$ as the center crosses the deleted ball and to recover the linking map near the boundary of the parameter disk after the iteration in \eqref{eq:cover}, uniformly with respect to the spinorial orientation.

\subsection{Euclidean spinors and their transplantation}\label{subsec:euclideanbubbles}
For $|\Phi|=1$ in the Euclidean spin module $\Delta_{n}$ consider
\begin{equation}\label{eq:bubble}
U_{\Phi}(z)=n^{(n-1)/2}(1+|z|^{2})^{-n/2}(\operatorname{Id}-c(z))\Phi ,
\end{equation}
where $c(z)$ is the model Clifford action. This is the standard family with center zero and scale one, see \cite[Section~5.1]{AGHM} and \cite{BMW}. In the notation of \cite[Equations~(6.4)--(6.6)]{Isobe}, take $\psi_{0}=\Phi/\sqrt{2}$ and multiply the resulting spinor by $(n/2)^{(n-1)/2}$. This gives
$$
|U_{\Phi}(z)|=\left(\frac{n}{1+|z|^{2}}\right)^{(n-1)/2},
\qquad D_{0}U_{\Phi}=\frac{n}{1+|z|^{2}}U_{\Phi}=F_{p}(U_{\Phi}).
$$
Integrating with the volume density of the round sphere in stereographic coordinates gives $\int_{\R^{n}}|U_{\Phi}|^{p}\dd z=(n/2)^{n}\vol(\Sn)=\Astar$. Moreover $U_{\zeta\Phi}=\zeta U_{\Phi}$ for every $\zeta\in\Sph^{1}$.

For $\lambda>0$ we set
$$
U_{\lambda,\Phi}(y)=\lambda^{-\frac{n-1}{2}}U_{\Phi}(y/\lambda).
$$
The translated spinor $U_{\lambda,\Phi}(y-a)$ has center $a\in\R^{n}$ and scale $\lambda$, and
$$
|U_{\lambda,\Phi}(y-a)|^{p}
=\left(\frac{n\lambda}{\lambda^{2}+|y-a|^{2}}\right)^{n}.
$$
In particular the $p$-mass is independent of $a$, $\lambda$ and $\Phi$, while the density is independent of $\Phi$. For $n\geq3$, this density agrees, up to a dimensional constant, with the critical mass density of the positive scalar bubble with the same center and scale.

We will use the estimates
\begin{equation}\label{eq:bubbledecay}
|U_{\Phi}(z)|\leq C(1+|z|)^{1-n},\qquad
|\partial U_{\Phi}(z)|\leq C(1+|z|)^{-n},
\end{equation}
which follow directly from \eqref{eq:bubble} with a constant independent of $\Phi$.

For a fixed $p_{a}\in P$ and $R$ as in \eqref{eq:link}, we can decrease $R$ if necessary so that the closed ball of radius $2R$ misses every other puncture. We also fix a smooth spin frame on this ball. In particular we may interpret the same $\Phi\in\Delta_{n}$ as a spinor at each point $x\in\overline{B}_{R}(p_{a})$. Then we can use the associated orthonormal frame at $x$ for normal coordinates and extend the spin frame at $x$ using the Bourguignon--Gauduchon trivialization of Lemma~\ref{lem:localDiraccomparison}. Denote the resulting fiberwise isometry at $\exp_{x}y$ by $P_{x}(y)$. All these choices vary smoothly with $x$ and $y$ on a sufficiently small common coordinate ball.

Choose $r_{0}<R/10$ smaller than both this common radius and the radius $r_{*}$ in Lemma~\ref{lem:localDiraccomparison}. Let $\chi\in C^{\infty}_{c}(B_{r_{0}}(0))$ satisfy $0\leq\chi\leq1$ and $\chi=1$ on $B_{r_{0}/2}(0)$. Following the local construction in \cite{AGHM}, set
$$
Z_{x,\lambda,\Phi}(\exp_{x}y)=
\chi(y)P_{x}(y)U_{\lambda,\Phi}(y)
$$
and extend by zero. Take a real function $0\leq\eta_{\eps}\leq1$ vanishing in the balls of radius $2\eps$ about $P$, equal to one outside those of radius $3\eps$, with $|d\eta_{\eps}|\leq C/\eps$. On $Y$ we put
$$
W=\eta_{\eps}Z_{x,\lambda,\Phi}.
$$
The spinor $W$ has zero trace and therefore $KD_{g}W=W$. We first estimate its energy for arbitrary $x\in\overline{B}_{R}(p_{a})$ and $\lambda>0$ small, allowing $x$ to lie inside the ball removed from $M$.

\subsection{The choice of the dual test function}
To evaluate the quotient in \cite[Equation~(6.1)]{Isobe} with the APS inverse we must choose a dual variable associated to $W$. In \cite[Section~6.2]{Isobe} the test spinor is obtained by applying the Dirac operator to the truncated spinor. We use the nonlinear term as our dual variable. This choice will allow us to estimate the contribution of the inverse by the square of the error in the equation. Put
$$
u=F_{p}(W),\qquad R_{W}=D_{g}W-u,\qquad
L=\int_{Y}|W|^{p}\dd v_{g},\qquad e=(R_{W},W).
$$
Since $Ku=W-KR_{W}$, symmetry gives
\begin{align*}
\mathcal{B}(u)&=(u,W)-(u,KR_{W})\\
&=L-(R_{W},Ku)=L-e+(R_{W},KR_{W}).
\end{align*}
Also $\|u\|_{q}^{q}=L$. Whenever $\mathcal{B}(u)>0$ we can normalize and obtain
\begin{equation}\label{eq:dualtest}
f=\frac{u}{\sqrt{\mathcal{B}(u)}}\in X,\qquad
G(f)=\frac{L^{n+1}}{2n\bigl(L-e+(R_{W},KR_{W})\bigr)^{n}} .
\end{equation}
Here we used $2n/q=n+1$. The term involving the inverse satisfies
$$
|(R_{W},KR_{W})|\leq C_{S}^{2}\|R_{W}\|_{q}^{2}
$$
by \eqref{eq:uniformcritical}. Thus only the real pairing $e$ has to be estimated to first order in the term $R_{W}$. In this pairing the derivatives of the real cutoff functions make no contribution.

\subsection{Uniform estimates for the family}
To distinguish the part of the family affected by the deleted ball, put
$$
\vartheta=
\begin{cases}
\eps/\lambda,&
B_{r_{0}}(x)\cap\displaystyle\bigcup_{a'=1}^{m}B_{3\eps}(p_{a'})\neq\varnothing,\\
0,&\text{otherwise},
\end{cases}
\qquad
A_{n}(\lambda)=
\begin{cases}
\lambda,& n=2,\\
\lambda^{2}(1+|\log\lambda|),& n=3,\\
\lambda^{2},& n\geq4.
\end{cases}
$$

\begin{lemma}\label{lem:bubbleestimates}
For $\lambda$ and $\vartheta$ sufficiently small, uniformly in $x$, $\eps$ and $|\Phi|=1$, we have
\begin{align}
|L-\Astar|+|e|&\leq C\bigl(A_{n}(\lambda)+\vartheta^{n}\bigr),\label{eq:bubblemass}\\
\|R_{W}\|_{q}^{2}&\leq C\bigl(A_{n}(\lambda)+\vartheta^{n-1}\bigr).\label{eq:holecutoff}
\end{align}
Consequently $\mathcal{B}(u)>0$ and the test function $f$ defined by \eqref{eq:dualtest} satisfies
\begin{equation}\label{eq:familyenergy}
|G(f)-\cstar|\leq C\bigl(A_{n}(\lambda)+\vartheta^{n-1}\bigr).
\end{equation}
\end{lemma}
\begin{proof}
We work in the coordinates centered at $x$ and suppress the isometry $P_{x}$ in the notation. Write $\rho=|y|$, $V=U_{\lambda,\Phi}$ and $\zeta=\chi(\eta_{\eps}\circ\exp_{x})$, so that $W=\zeta V$ in the frame. All integrals involving $W$ may be taken over the whole coordinate ball since $W$ vanishes in a neighborhood of the deleted balls. By \eqref{eq:bubbledecay} we have
\begin{align*}
|V|&\leq C\lambda^{-(n-1)/2},\qquad
|\partial V|\leq C\lambda^{-(n+1)/2} &&(\rho\leq\lambda),\\
|V|&\leq C\lambda^{(n-1)/2}\rho^{1-n},\qquad
|\partial V|\leq C\lambda^{(n-1)/2}\rho^{-n} &&(\rho\geq\lambda).
\end{align*}

The Euclidean mass of $V$ is $\Astar$ by scaling. Outside the ball of radius $r_{0}/2$ the mass is bounded by $C\lambda^{n}\int_{r_{0}/2}^{\infty}\rho^{-n-1}\dd\rho=O(\lambda^{n})$. On the support of $1-\eta_{\eps}$ the bound $|V|^{p}\leq C\lambda^{-n}$ gives a loss of at most $C\eps^{n}\lambda^{-n}=C\vartheta^{n}$ if the cutoff is active. If $\vartheta=0$ there is no loss from this cutoff. Finally, by Lemma~\ref{lem:localDiraccomparison}, $|\mathcal{J}_{x}(y)-1|\leq C\rho^{2}$ uniformly in the center $x$. Thus the error in replacing $\dd v_{g}$ by $\dd y$ is at most
$$
C\int_{\rho<r_{0}}\rho^{2}|V|^{p}\dd y
\leq C\lambda^{2}+C\lambda^{n}\int_{\lambda}^{r_{0}}\rho^{1-n}\dd\rho .
$$
For $n=2$ this is $O(\lambda^{2}(1+|\log\lambda|))=O(\lambda)$, and for $n\geq3$ it is $O(\lambda^{2})$. This proves the bound for $|L-\Astar|$.

For the real pairing, the equation for $V$ yields
\begin{equation}\label{eq:cuterror}
R_{W}=c(d\zeta)V+\zeta(D_{g}-D_{0})V
+(\zeta-\zeta^{p-1})F_{p}(V).
\end{equation}
Since $\zeta$ is real, $\Rea\ip{c(d\zeta)V}{\zeta V}=0$ pointwise. The last term paired with $W$ gives $(\zeta^{2}-\zeta^{p})|V|^{p}$. Its integral is bounded by $C(\lambda^{n}+\vartheta^{n})$ by the cutoff estimates just proved. For the middle term in \eqref{eq:cuterror}, we combine the comparison \eqref{eq:normalDiracerror} at the center $x$ with the bounds on $V$ and $\partial V$ to obtain
$$
|(D_{g}-D_{0})V|
\leq C\bigl(\rho^{2}|\partial V|+\rho|V|\bigr)
\leq C
\begin{cases}
\lambda^{(3-n)/2},&\rho\leq\lambda,\\
\lambda^{(n-1)/2}\rho^{2-n},&\lambda<\rho<r_{0}.
\end{cases}
$$
The constants are independent of $x$ and $\Phi$. On $\rho\leq\lambda$, multiplying by $|V|$ and integrating gives a bound of $C\lambda^{(3-n)/2}\lambda^{-(n-1)/2}\lambda^{n}=C\lambda^{2}$. On the remaining annulus the contribution to the pairing is at most
$$
C\lambda^{n-1}\int_{\lambda}^{r_{0}}\rho^{2-n}\dd\rho
\leq C
\begin{cases}
\lambda,& n=2,\\
\lambda^{2}(1+|\log\lambda|),& n=3,\\
\lambda^{2},& n\geq4 .
\end{cases}
$$
Combining these estimates proves \eqref{eq:bubblemass}.

We now estimate all three terms of \eqref{eq:cuterror}. On the fixed annulus supporting $d\chi$, the norm of $c(d\chi)V$ is at most $C\lambda^{(n-1)/2}$ in $L^{q}$. For the other derivative we use the volume of the annulus supporting $d\eta_{\eps}$ to obtain
$$
\|\chi c(d\eta_{\eps})V\|_{q}
\leq C\eps^{-1}\lambda^{-(n-1)/2}\eps^{n/q}
=C\vartheta^{(n-1)/2}
$$
whenever $\vartheta>0$. This term is zero when $\vartheta=0$. Since $(p-1)q=p$, the term containing $F_{p}(V)$ is bounded by $C(\lambda^{n}+\vartheta^{n})^{1/q}$, using again the mass on the two transition regions.

For $\zeta(D_{g}-D_{0})V$ we use the same two pointwise bounds obtained from \eqref{eq:normalDiracerror}. On $\rho\leq\lambda$ the $L^{q}$ norm is at most $C\lambda^{(3-n)/2+n/q}=C\lambda^{2}$. On the remaining annulus the square of its norm is at most
$$
C\lambda^{n-1}
\left(\int_{\lambda}^{r_{0}}\rho^{n-1+q(2-n)}\dd\rho\right)^{2/q}.
$$
To evaluate this integral, observe that $n+q(2-n)=n(5-n)/(n+1)$. The resulting bound is $C\lambda^{n-1}$ for $n<5$, $C\lambda^{4}(1+|\log\lambda|)^{2/q}$ for $n=5$, and $C\lambda^{4}$ for $n>5$. Each of these is at most $C A_{n}(\lambda)$ for small $\lambda$. Squaring the bounds on the cutoff terms gives \eqref{eq:holecutoff}, since $2n/q=n+1$ and $0\leq\vartheta\leq1$.

It now follows from \eqref{eq:bubblemass}--\eqref{eq:holecutoff} that
$$
|\mathcal{B}(u)-\Astar|\leq |L-\Astar|+|e|+C_{S}^{2}\|R_{W}\|_{q}^{2}
\leq C(A_{n}(\lambda)+\vartheta^{n-1}).
$$
In particular $\mathcal{B}(u)\geq\Astar/2$ for small $\lambda,\vartheta$. The function $(s,t)\mapsto s^{n+1}/(2nt^{n})$ is smooth in a neighborhood of $(\Astar,\Astar)$ and has value $\cstar$ there. Applying the mean value theorem in \eqref{eq:dualtest} completes the proof of \eqref{eq:familyenergy}.
\end{proof}

\subsection{The moving centers and the choice of the scale}
For $0\leq t<1$ and $\theta\in\Sph^{n-1}$ let
$$
x(t,\theta)=\exp_{p_{a}}(Rt\theta),\qquad
\lambda(t)=\lambda_{0}(1-t).
$$
Whenever $\mathcal{B}(u)>0$, we denote by $f(t,\theta,\Phi)$ the point of $X$ defined by \eqref{eq:dualtest} for these parameters and $\Phi$. At $t=0$ the center is $p_{a}$ and $f(0,\theta,\Phi)$ is independent of $\theta$ for each $\Phi$. For $t\leq1/2$ we have $\lambda(t)\geq\lambda_{0}/2$ and hence $\vartheta\leq2\eps/\lambda_{0}$. For $t\geq1/2$ the center has distance at least $R/2$ from $p_{a}$. Since $r_{0}<R/10$, for small $\eps$ the support misses all the balls of radius $3\eps$. Thus $\vartheta=0$ throughout this second part of the family, even for $\lambda(t)$ smaller than $\eps$.

\begin{proposition}\label{prop:testfamily}
For all sufficiently small $\eps$ one can choose $\lambda_{0}$ so that the family is continuous, equivariant in $\Phi$ and satisfies
$$
\sup_{t,\theta,\Phi}|G(f(t,\theta,\Phi))-\cstar|\leq C' s_{n}(\eps).
$$
In particular, we can choose $C$ in \eqref{eq:levels} so that the family belongs to $X^{b_{\eps}}$ and \eqref{eq:band} holds for $b=b_{\eps}$.
\end{proposition}
\begin{proof}
For small $\lambda_{0}$ the function $A_{n}$ is increasing on $(0,\lambda_{0}]$. By \eqref{eq:familyenergy} and the preceding discussion it suffices to bound
$$
A_{n}(\lambda_{0})+\left(\frac{\eps}{\lambda_{0}}\right)^{n-1}.
$$
We choose
$$
\lambda_{0}=
\begin{cases}
\eps^{1/2},& n=2,\\
\eps^{1/2}(1+|\log\eps|)^{-1/4},& n=3,\\
\eps^{(n-1)/(n+1)},& n\geq4 .
\end{cases}
$$
In all three cases $\lambda_{0}\to0$ and $\eps/\lambda_{0}\to0$. For $n=2$ both terms equal $\eps^{1/2}$. For $n\geq4$ we have $\lambda_{0}^{2}=(\eps/\lambda_{0})^{n-1}=\eps^{2(n-1)/(n+1)}$. When $n=3$, write $L_{\eps}=1+|\log\eps|$. Then $1+|\log\lambda_{0}|\leq C L_{\eps}$ and
$$
\lambda_{0}^{2}(1+|\log\lambda_{0}|)
\leq C\eps L_{\eps}^{1/2},\qquad
(\eps/\lambda_{0})^{2}=\eps L_{\eps}^{1/2}.
$$
This gives the asserted estimate uniformly on the whole family. For $t<1$ all scales are positive. The choice of the local frames and the fixed support cutoff give continuous dependence of $W$ in $L^{p}$ on the parameters. Thus $u$ varies continuously in $L^{q}$ and the bound $\mathcal{B}(u)\geq\Astar/2$ gives continuity after normalization. The construction is equivariant since $U_{\zeta\Phi}=\zeta U_{\Phi}$ and $F_{p}(\zeta W)=\zeta F_{p}(W)$ when $|\zeta|=1$.

Finally choose $C>C'$ in \eqref{eq:levels}. Since $s_{n}(\eps)\to0$ and $c_{0},\delta_{E}$ are independent of $\eps$, we can decrease $\eps_{0}$ so that $C s_{n}(\eps)<\min\{\cstar,\delta_{E},c_{0}\}$ for $0<\eps<\eps_{0}$. This is \eqref{eq:band}.
\end{proof}

\subsection{Recovery of the linking sphere after iteration}
From now on fix $0<\eps<\eps_{0}$, set $b=b_{\eps}$ and construct $T$ on $X^{b}$. The family need not have a limit in $L^{q}$ as $t$ tends to one. The information we need at this end of the family concerns the measures in \eqref{eq:measure}.

\begin{lemma}\label{lem:linkrecovery}
For every fixed nonnegative integer $j$, as $t\uparrow1$,
$$
G(f(t,\theta,\Phi))\longrightarrow\cstar,\qquad
d_{\mathcal{P}}\left(\mu_{T^{j}f(t,\theta,\Phi)},\delta_{\ell_{a}(\theta)}\right)
\longrightarrow0
$$
uniformly in $\theta$ and $\Phi$. In particular, for $t$ close to one all $T^{j}f(t,\theta,\Phi)$ belong to $\mathcal{U}_{\mathrm{conc}}$ and their centers converge uniformly to $\ell_{a}(\theta)$.
\end{lemma}
\begin{proof}
Write $f=f(t,\theta,\Phi)$, $x=x(t,\theta)$ and $\lambda=\lambda(t)$. For $t\geq1/2$ the inner cutoff has no effect. By Lemma~\ref{lem:bubbleestimates}, $L\to\Astar$, $\|R_{W}\|_{q}\to0$ and $\mathcal{B}(u)\to\Astar$ uniformly. Thus $G(f)\to\cstar$ and
$$
\left\|Kf-\frac{W}{\sqrt{\Astar}}\right\|_{p}
\leq\left|\frac{1}{\sqrt{\mathcal{B}(u)}}-\frac{1}{\sqrt{\Astar}}\right|\|W\|_{p}
+\frac{C_{S}^{2}}{\sqrt{\mathcal{B}(u)}}\|R_{W}\|_{q}\longrightarrow0 .
$$
It follows from the normalized density estimate in Lemma~\ref{lem:center} that the measures $\mu_{f}$ and $|W|^{p}\dd v_{g}/L$ differ by a quantity tending to zero in total variation.

For every fixed $\delta>0$ we have
$$
\int_{Y\setminus B_{\delta}(x)}|W|^{p}\dd v_{g}
\leq C\int_{|z|>\delta/\lambda}|U_{\Phi}(z)|^{p}\dd z
\longrightarrow0,
$$
uniformly since $|U_{\Phi}|$ is independent of $\Phi$. For a test function in the definition of $d_{\mathcal{P}}$, the difference between its value on $B_{\delta}(x)$ and its value at $\ell_{a}(\theta)$ is at most $\delta+R(1-t)$. Outside this ball the difference is at most two. Letting $t\uparrow1$ and then $\delta\downarrow0$ proves the convergence for $j=0$.

To pass to any fixed iterate, observe that
$$
\alpha(f)=\frac{L^{1/q}}{\sqrt{\mathcal{B}(u)}}\longrightarrow\Astar^{1/q-1/2},
\qquad
\beta(f)=\|Kf\|_{p}^{-1}\longrightarrow\Astar^{1/2-1/p}.
$$
Both exponents equal $1/(2n)$, hence $\mathfrak{d}(f)\to0$ uniformly. Furthermore $\mathfrak{d}$ is Lipschitz on $X^{b}$. Indeed $\|Kf\|_{p}\geq1/R_{b}$ by \eqref{eq:subbounds}, so
$$
|\beta(f)-\beta(\widetilde{f})|\leq R_{b}^{2}\|K(f-\widetilde{f})\|_{p}
\leq R_{b}^{2}C_{S}^{2}\|f-\widetilde{f}\|_{q}.
$$
Since $\alpha$ is Lipschitz with constant one, if $L_{\mathfrak{d}}$ denotes a Lipschitz constant of $\mathfrak{d}$, then \eqref{eq:descent} gives
$$
\mathfrak{d}(Tf)\leq \mathfrak{d}(f)+L_{\mathfrak{d}}\|Tf-f\|_{q}\leq(1+CL_{\mathfrak{d}})\mathfrak{d}(f).
$$
Iterating and summing the distances between successive iterates, we get
$$
\|T^{j}f-f\|_{q}\leq C \mathfrak{d}(f)\sum_{\nu=0}^{j-1}(1+CL_{\mathfrak{d}})^{\nu}
\longrightarrow0
$$
for every fixed $j\geq1$. The convergence of the measures now follows from \eqref{eq:masscontinuity}. Finally the set of point masses is compact in $\mathcal{P}(Y)$ and $\mathfrak{b}_{0}(\delta_{y})=y$. If the last assertion failed, we could extract a sequence with $\ell_{a}(\theta)$ converging to some $y$, and the corresponding measures would converge to $\delta_{y}\in\mathcal{N}$, contradicting openness of $\mathcal{N}$ or continuity of $\mathfrak{b}_{0}$ at $\delta_{y}$.
\end{proof}

\section{Proof of the multiplicity and existence results}\label{sec:orientation}
We fix $\eps$ as in Proposition~\ref{prop:testfamily} and let $b=b_{\eps}$. The construction of the open cover in Section~\ref{sec:cover} is independent of the group once the hypotheses on the action have been verified. The required properties of the complex action follow from Sections~\ref{sec:dual}--\ref{sec:coron}. We first verify their quaternionic counterparts, including the equivariance of the test family. The parameter-space cover and the relative cohomological index argument will then be common to both actions.

\subsection{The quaternionic structure and equivariance}\label{subsec:quaternionic}
Assume in this subsection that $n\equiv2,3,4\pmod{8}$. We verify successively the module structure required in Subsection~\ref{subsec:representatives}, compatibility with the APS problem, equivariance of the decreasing map and the center used in Proposition~\ref{prop:cover}, and equivariance of the test family.

\paragraph{The quaternionic action.}

In these dimensions the complex spin module $\Delta_{n}$ admits an anti-linear isometry $\mathsf{J}_{0}$ which commutes with Clifford multiplication by real tangent vectors and satisfies $\mathsf{J}_{0}^{2}=-\operatorname{Id}$. This follows from the classification of the real Clifford algebras with the convention $c(v)^{2}=-|v|^{2}$; see~\cite[Chapter I, Table III]{LM} and~\cite[Section~1]{IsobeXu}. Since $\mathsf{J}_{0}$ commutes with the spin representation, it induces a globally defined anti-linear isometry $\mathsf{J}$ on $\Sig$. In a spin frame the spin connection is the derivative plus a linear combination, with real coefficients, of products of two Clifford matrices. Thus $\mathsf{J}$ is parallel and
$$
\mathsf{J}^{2}=-\operatorname{Id},\qquad
\mathsf{J}c(v)=c(v)\mathsf{J},\qquad
D_{g}\mathsf{J}=\mathsf{J}D_{g}.
$$
We regard the spinor bundle as a right quaternionic vector bundle of rank $N_{\mathbb{H}}=N/2$. To fix the convention, write a quaternion as $a+\mathbf{j}b$ with $a,b\in\C$, where $\mathbf{j}^{2}=-1$ and $\mathbf{j}a=\overline{a}\mathbf{j}$. We put
$$
\psi\cdot(a+\mathbf{j}b)=a\psi+b\mathsf{J}\psi.
$$
The anti-linearity of $\mathsf{J}$ and the identity $\mathsf{J}^{2}=-\operatorname{Id}$ give the right module identities. Since $\mathsf{J}$ is anti-unitary,
$$
\ip{\mathsf{J}\psi}{\mathsf{J}(\mathsf{J}\psi)}
=\overline{\ip{\psi}{\mathsf{J}\psi}}.
$$
On the left we have $-\ip{\mathsf{J}\psi}{\psi}=-\overline{\ip{\psi}{\mathsf{J}\psi}}$. Hence $\ip{\psi}{\mathsf{J}\psi}=0$, and
\begin{equation}\label{eq:quaternionicnorm}
|\psi\cdot\tau|^{2}=|\tau|^{2}|\psi|^{2}
\qquad(\tau\in\mathbb{H}).
\end{equation}
In particular, the group
$$
\mathrm{Sp}(1)=\{\tau\in\mathbb{H}:|\tau|=1\}
$$
acts by real linear isometries on every $L^{s}$ space of spinors. This is the fiberwise norm identity used in Lemma~\ref{lem:phase}.

\paragraph{The APS condition and the inverse.} We check that the action preserves the spectral boundary condition. The extrinsic tangential operator $A_{\eps}$ of Section~\ref{sec:linear} is the Dirac operator for the induced spin connection $\nabla^{\partial}$ on $\partial Y_{\eps}$, with tangential Clifford multiplication $c^{\partial}(v)=c(\nu)c(v)$. By the formula in that section, the induced connection differs from the ambient connection along the boundary by a real linear combination of products of Clifford matrices. Both the tangential Clifford action and this connection commute with $\mathsf{J}$. Consequently $A_{\eps}\mathsf{J}=\mathsf{J}A_{\eps}$ on smooth boundary spinors. Its eigenvalues are real, so if $A_{\eps}\varphi=\lambda\varphi$, then $A_{\eps}(\mathsf{J}\varphi)=\lambda\mathsf{J}\varphi$. It follows, by expansion in an orthonormal eigenbasis, that
$$
P_{\eps}^{+}\mathsf{J}=\mathsf{J}P_{\eps}^{+}.
$$
The identity holds also on the trace spaces by continuity. Using the commutation of $\mathsf{J}$ with $D_{g}$ and the uniqueness of the solution in Proposition~\ref{prop:criticalinverse}, we obtain
\begin{equation}\label{eq:quaternionicinverse}
K(f\cdot\tau)=(Kf)\cdot\tau
\qquad(\tau\in\mathrm{Sp}(1)).
\end{equation}
Since $F_{s}(v\cdot\tau)=F_{s}(v)\cdot\tau$ for unit $\tau$ by \eqref{eq:quaternionicnorm}, the original nonlinear equation also commutes with the action. In particular the orbit of a nonzero solution consists of solutions with the same energy.

\paragraph{The dual problem, decreasing map and center.} The polarization of \eqref{eq:quaternionicnorm} over $\R$ shows that simultaneous right multiplication by a unit quaternion preserves the real part of the Hermitian pairing. Together with \eqref{eq:quaternionicinverse} this gives $\mathcal{B}(f\cdot\tau)=\mathcal{B}(f)$. Thus $X$ and $X^{b}$ are invariant, $G(f\cdot\tau)=G(f)$ and
$$
\alpha(f\cdot\tau)=\alpha(f),\qquad \beta(f\cdot\tau)=\beta(f),\qquad
\mathfrak{d}(f\cdot\tau)=\mathfrak{d}(f),\qquad v_{f\cdot\tau}=v_{f}\cdot\tau.
$$
For the last identity we use $v_{f}=\beta(f)^{p}F_{p}(Kf)$, which follows from its definition in Section~\ref{sec:dual}. In the construction of $T$ in Lemma~\ref{lem:step}, the step size $\kappa \mathfrak{d}(f)$ and the positive normalization factor are therefore invariant. Hence
\begin{equation}\label{eq:quaternionicT}
T(f\cdot\tau)=(Tf)\cdot\tau.
\end{equation}
The two maps in Lemma~\ref{lem:dualconversion} commute with this action by the same identities, and the critical orbits in $X^{b}$ correspond bijectively to the quaternionic orbits of nontrivial solutions having energy at most $b$. In the notation of Subsection~\ref{subsec:representatives} the quotient is $\mathcal{M}_{\eps,\mathbb{H}}$.

By \eqref{eq:quaternionicinverse} and \eqref{eq:quaternionicnorm}, the measure $\mu_{f}$ of \eqref{eq:measure}, the set $\mathcal{U}_{\mathrm{conc}}$ and the center $\mathfrak{b}$ of Lemma~\ref{lem:center} are invariant under $\mathrm{Sp}(1)$. Thus the hypotheses used in Lemma~\ref{lem:phase} and in the equivariant part of Proposition~\ref{prop:cover} are satisfied.

\paragraph{The test family.} In the frame used in Section~\ref{sec:coron}, the action of $\mathrm{Sp}(1)$ on the unit spin module is the right action on the sphere in $\mathbb{H}^{N_{\mathbb{H}}}$. Since $\mathsf{J}_{0}$ commutes with all Clifford matrices, the formula \eqref{eq:bubble} gives
$$
U_{\Phi\cdot\tau}=U_{\Phi}\cdot\tau.
$$
The Bourguignon--Gauduchon identification $P_{x}(y)$ of Subsection~\ref{subsec:euclideanbubbles} intertwines $\mathsf{J}_{0}$ and $\mathsf{J}$ since it is defined by a spin frame and $\mathsf{J}_{0}$ commutes with the spin representation. The cutoffs are real. Therefore the truncated spinors $W$ satisfy the corresponding equivariance. Applying $F_{p}$ and normalizing by $\sqrt{\mathcal{B}(F_{p}(W))}$ in \eqref{eq:dualtest} preserves this equivariance, as both operations commute with the action. In particular the test family of Proposition~\ref{prop:testfamily} satisfies
$$
f(t,\theta,\Phi\cdot\tau)=f(t,\theta,\Phi)\cdot\tau.
$$
All the estimates of Section~\ref{sec:coron}, including Lemma~\ref{lem:linkrecovery}, remain the same.

\subsection{The cover of the parameter space}
Let $\mathbb{K}=\C$, or $\mathbb{K}=\mathbb{H}$ in the quaternionic dimensions, and set
$$
N_{\C}=N,\qquad N_{\mathbb{H}}=N/2,\qquad
Q_{\mathbb{K}}=\mathbb{K}P^{N_{\mathbb{K}}-1}.
$$
We use the notation $\mathcal{G}_{\mathbb{K}}$ and $d_{\mathbb{K}}$ of Lemma~\ref{lem:phase}. For the chosen group, if there are infinitely many orbits of solutions in \eqref{eq:levels}, the orbit multiplicity assertion is immediate. Otherwise, Lemma~\ref{lem:dualconversion} and the equivariance checked above identify these orbits with finitely many orbits of critical points in $X^{b}$. Their distinct critical values $c_{1},\ldots,c_{k}$ are the distinct solution energies in the given interval. We apply Proposition~\ref{prop:cover} with the neighborhoods of Lemma~\ref{lem:phase}, making this choice independently for each group.

Put
$$
Z_{\mathbb{K}}=\overline{D}^{\,n}\times Q_{\mathbb{K}},\qquad
A_{\mathbb{K}}=\Sph^{n-1}\times Q_{\mathbb{K}}.
$$
For this construction we omit the subscript $\mathbb{K}$ from $Z,A,Q$. We write $\pi:A\to\Sph^{n-1}$ and $\operatorname{pr}_{2}:Z\to Q$ for the projections. The product of the disk with the Hopf fibration is
$$
\pi_{0}:\overline{D}^{\,n}\times\Sph^{d_{\mathbb{K}}N_{\mathbb{K}}-1}\longrightarrow Z,
\qquad \pi_{0}(z,\Phi)=(z,[\Phi]).
$$
Here $[\Phi]$ denotes the right $\mathbb{K}$-line generated by the unit spinor $\Phi$.

Fix a puncture $p_{a}$ and $0<t_{0}<1$. Restrict the family of Proposition~\ref{prop:testfamily} to the disk of radius $t_{0}$ and parametrize it by the unit disk:
$$
\widetilde{F}(z,\Phi)=
\begin{cases}
f(t_{0}|z|,z/|z|,\Phi),&z\neq0,\\
f(0,\theta_{0},\Phi),&z=0,
\end{cases}
$$
where $\theta_{0}$ is any fixed unit vector. The center is $\exp_{p_{a}}(Rt_{0}z)$ and the scale is $\lambda_{0}(1-t_{0}|z|)>0$. In particular the value at $z=0$ is independent of $\theta_{0}$. The family is continuous and equivariant under the right action of $\mathcal{G}_{\mathbb{K}}$. The same holds for $T^{j}\widetilde{F}$ for all $j\geq0$, so these maps descend to maps $\overline{F}_{j}:Z\to\mathcal{M}_{\eps,\mathbb{K}}^{b}$.

By Subsections~\ref{subsec:reduction} and~\ref{subsec:representatives}, the quotient map $\varpi_{\mathbb{K}}$ is the unit sphere bundle of the tautological $\mathbb{K}$-line bundle $L_{\mathrm{taut},\mathbb{K}}$ with fiber $f\cdot\mathbb{K}$ at $[f]$ (with norm $\mathcal{B}^{1/2}$). Here homogeneity on each line follows from invariance under the unit group. Let $\mathcal{L}_{\mathbb{K}}$ denote the tautological line on $Q$. We have
\begin{equation}\label{eq:phasepullback}
\overline{F}_{j}^{*}L_{\mathrm{taut},\mathbb{K}}
\simeq \operatorname{pr}_{2}^{*}\mathcal{L}_{\mathbb{K}}.
\end{equation}
Indeed, on each fiber the isomorphism from right to left is
$$
\Phi\cdot\lambda\longmapsto T^{j}\widetilde{F}(z,\Phi)\cdot\lambda,
\qquad \lambda\in\mathbb{K}.
$$
Replacing the representative by $\Phi\cdot\tau$ replaces $\lambda$ by $\tau^{-1}\lambda$. Equivariance therefore makes the isomorphism independent of the representative. It is continuous, as one sees by choosing unit representatives locally, and is a linear isomorphism on every fiber. Since $\mathcal{B}(T^{j}\widetilde{F})=1$, the isomorphism identifies the unit sphere bundles. Thus the pullback of $\varpi_{\mathbb{K}}$ along $\overline{F}_{j}$ is precisely $\pi_{0}$.

\begin{proposition}\label{prop:parametercover}
For every puncture $p_{a}$ and for the chosen group with finitely many critical orbits, the space $Z=Z_{\mathbb{K}}$ has an open cover
\begin{equation}\label{eq:parametercover}
Z=\mathcal{W}\cup V_{1}\cup\cdots\cup V_{k},
\qquad A\subset\mathcal{W},
\end{equation}
such that:
\begin{enumerate}
\item[(i)] There exists a continuous map $\mathcal{C}:\mathcal{W}\to Y$ whose restriction to $A$ is homotopic to $\ell_{a}\circ\pi$ inside $B_{2R}(p_{a})\setminus\overline{B}_{R/2}(p_{a})$.
\item[(ii)] On each $V_{i}$ there is a continuous section of $\pi_{0}$.
\end{enumerate}
\end{proposition}
\begin{proof}
Choose the integers $j_{*},j_{1},\ldots,j_{k}$ in \eqref{eq:cover}. By Lemma~\ref{lem:linkrecovery} with $j=j_{*}$, we can choose $t_{0}<1$ sufficiently close to one so that $T^{j_{*}}f(t_{0},\theta,\Phi)\in\mathcal{U}_{\mathrm{conc}}$ for every $\theta,\Phi$ and
$$
d_{g}(\mathfrak{b}(T^{j_{*}}f(t_{0},\theta,\Phi)),\ell_{a}(\theta))
<\min\{R/4,\operatorname{inj}(M,g)/2\}.
$$
The unique short minimizing geodesic between these two points varies continuously and stays in the annulus in (i), which lies in $Y$ since $\eps<R/2$.

For this choice of $t_{0}$, let
\begin{align*}
\widetilde{\mathcal{W}}&=(T^{j_{*}}\circ\widetilde{F})^{-1}(\mathcal{U}_{\mathrm{conc}}),\\
\widetilde{V}_{i}&=(T^{j_{i}}\circ\widetilde{F})^{-1}(\mathcal{V}_{i}),\qquad 1\leq i\leq k.
\end{align*}
These open sets are invariant under the group and cover the domain of $\widetilde{F}$. Their images $\mathcal{W},V_{i}$ under $\pi_{0}$ form the open cover \eqref{eq:parametercover}; openness follows because the preimage of each image is the original open set. The map
$$
\mathcal{C}(z,[\Phi])=\mathfrak{b}(T^{j_{*}}\widetilde{F}(z,\Phi))
$$
is independent of the representative by invariance of $\mathfrak{b}$. It is continuous on $\mathcal{W}$, and the geodesic homotopy above gives (i).

On $\widetilde{V}_{i}$ put $\gamma_{i}=\sigma_{i}\circ T^{j_{i}}\circ\widetilde{F}$. It satisfies $\gamma_{i}(z,\Phi\cdot\tau)=\gamma_{i}(z,\Phi)\tau$. Therefore
$$
s_{i}(z,[\Phi])=(z,\Phi\cdot\gamma_{i}(z,\Phi)^{-1})
$$
is independent of the unit representative, since $(\gamma_{i}\tau)^{-1}=\tau^{-1}\gamma_{i}^{-1}$. This is a continuous section of $\pi_{0}$ on $V_{i}$, proving (ii). It is precisely the pulled-back section of the principal bundle via \eqref{eq:phasepullback}.
\end{proof}

\subsection{The cohomological index of the orientation space}\label{subsec:cuplength}
We now use the cover of Proposition~\ref{prop:parametercover} to estimate the number of critical values. Recall that the sets $V_{i}$ come from the neighborhoods of the critical sets at distinct critical values $c_{i}$ of the dual functional. On each $V_{i}$ the proposition gives a continuous choice of a unit spinor representing the spinorial orientation. The topology of the Hopf fibration imposes a restriction on the number of open sets on which we can make such choices.

Throughout the topological proof we use singular cohomology over a field $\mathbb{F}$; in the one-puncture case we take the field in Theorem~\ref{thm:multiplicity}(ii). Recall that $Q_{\mathbb{K}}$ is the space of $\mathbb{K}$-lines in the model spin module. Its tautological line bundle is
$$
\mathcal{L}_{\mathbb{K}}=\{([\Phi],v)\in Q_{\mathbb{K}}\times\mathbb{K}^{N_{\mathbb{K}}}:v\in\Phi\cdot\mathbb{K}\}.
$$
The unit sphere bundle of $\mathcal{L}_{\mathbb{K}}$ is the Hopf fibration
$$
\mathcal{G}_{\mathbb{K}}\longrightarrow
\Sph^{d_{\mathbb{K}}N_{\mathbb{K}}-1}
\longrightarrow Q_{\mathbb{K}}.
$$
A section on an open subset of $Q_{\mathbb{K}}$ assigns to each line a unit vector in that line. If $e$ is such a section, then every vector in the line at $[\Phi]$ is uniquely written as $e([\Phi])\cdot\lambda$, with $\lambda\in\mathbb{K}$. This identifies the restriction of the tautological line bundle with a product bundle. Conversely, a trivialization gives a continuous choice of a unit vector by normalizing a nowhere zero section. We measure the obstruction to such a trivialization by the characteristic classes
$$
h_{\C}=c_{1}(\mathcal{L}_{\C}^{*}),\qquad
h_{\mathbb{H}}=c_{2}(\mathcal{L}_{\mathbb{H}}),
$$
where in the second expression we regard the quaternionic line bundle as a complex vector bundle of rank two. Both classes vanish on a set where the corresponding line bundle is trivial. By change of coefficients from $\Z$ to $\mathbb{F}$ we regard them as classes of degrees $d_{\mathbb{K}}=2,4$, respectively.

The cohomology rings of the orientation spaces are
\begin{equation}\label{eq:projectivering}
H^{*}(Q_{\mathbb{K}};\mathbb{F})=\mathbb{F}[h_{\mathbb{K}}]/(h_{\mathbb{K}}^{N_{\mathbb{K}}}).
\end{equation}
In the complex case this is the usual cohomology ring of complex projective space~\cite[Theorem~3.19]{Hatcher}.
The quaternionic projective space has one cell in each dimension $0,4,\ldots,4(N_{\mathbb{H}}-1)$. The Euler class of the underlying oriented real rank-four bundle is the second Chern class above. To see that this class generates the ring, set $S=\Sph^{4N_{\mathbb{H}}-1}$, the total space of its unit sphere bundle. For $N_{\mathbb{H}}>1$, the relevant part of the Gysin sequence with integer coefficients is
$$
H^{4j+3}(S)
\longrightarrow H^{4j}(Q_{\mathbb{H}})
\xrightarrow{\ \smile h_{\mathbb{H}}\ }
H^{4j+4}(Q_{\mathbb{H}})
\longrightarrow H^{4j+4}(S).
$$
For $0\leq j<N_{\mathbb{H}}-1$ the two outer groups vanish, so multiplication by $h_{\mathbb{H}}$ is an isomorphism. Starting with the generator $1$ of $H^{0}(Q_{\mathbb{H}};\Z)$, we obtain the successive generators of the cohomology groups in degrees $4,8,\ldots,4(N_{\mathbb{H}}-1)$. These groups are free over $\Z$ and the other groups in positive degrees vanish. This proves \eqref{eq:projectivering} after change of coefficients to $\mathbb{F}$. For $N_{\mathbb{H}}=1$ the projective space is a point and the formula still holds. The property of \eqref{eq:projectivering} that we will use is
$$
h_{\mathbb{K}}^{j}\neq0\quad\text{for }0\leq j<N_{\mathbb{K}},
\qquad h_{\mathbb{K}}^{N_{\mathbb{K}}}=0,
$$
where $h_{\mathbb{K}}^{0}=1$.

We recall the cohomological index of Fadell and Rabinowitz~\cite{FRindex} in the case of a free action. For the groups considered here, the universal principal $\mathcal{G}_{\mathbb{K}}$-bundle is the Hopf bundle over the infinite projective space $B\mathcal{G}_{\mathbb{K}}=\mathbb{K}P^{\infty}$. Its cohomology ring over $\mathbb{F}$ is a polynomial ring on a generator $\eta_{\mathbb{K}}$ of degree $d_{\mathbb{K}}$. We take the generator to be the characteristic class chosen above for the corresponding universal line bundle. On a principal $\mathcal{G}_{\mathbb{K}}$-bundle over a paracompact space $S$, a classifying map $\chi:S\to B\mathcal{G}_{\mathbb{K}}$ pulls this class back to the characteristic class of the associated line bundle. The cohomological index is the smallest nonnegative integer for which a power of $\chi^{*}\eta_{\mathbb{K}}$ vanishes. We use cohomology on the base of the principal bundle, which in the free-action setting here computes equivariant cohomology: the projection of the Borel construction onto the quotient is a locally trivial bundle with contractible fiber $E\mathcal{G}_{\mathbb{K}}$. In this form we need only the characteristic class on the base and its cup powers.

Since the disk is contractible, the projection $\operatorname{pr}_{2}:Z\to Q$ induces an isomorphism in cohomology. We write $h=\operatorname{pr}_{2}^{*}h_{\mathbb{K}}$ and identify $H^{*}(Q)$ with $H^{*}(Z)$ in this way. For a subspace $U\subset Z$ we define
$$
i_{h}(U)=\inf\{r\in\mathbb{N}\cup\{0\}:h^{r}|_{U}=0\}.
$$
Thus $i_{h}(U)$ is the cohomological index of the restriction of the Hopf bundle $\pi_{0}$ to $U$. More generally, we use the same notation for a space equipped with a class $h$ of degree $d>0$. We set $i_{h}(U)=+\infty$ if no power vanishes. In our parameter space all the indices are finite by \eqref{eq:projectivering}.

We list the properties of the index that will be used in the multiplicity proof, giving the arguments for each of them.
\begin{enumerate}
\renewcommand{\theenumi}{I\arabic{enumi}}
\renewcommand{\labelenumi}{(\theenumi)}
\item\label{prop:index-normalization} \textbf{Normalization and detection by powers.}
We have $i_{h}(\varnothing)=0$ and $i_{h}(U)\geq1$ for every nonempty set $U$. Indeed, $H^{0}(\varnothing)=0$, while $h^{0}=1$ restricts to the unit in $H^{0}(U)$ when $U$ is nonempty. Moreover, for any integer $r\geq0$,
$$
i_{h}(U)\leq r\quad\Longleftrightarrow\quad h^{r}|_{U}=0.
$$
This follows from the definition and the fact that, once a power of $h$ vanishes, all higher powers vanish as well. Equivalently, $h^{r}|_{U}\neq0$ implies $i_{h}(U)\geq r+1$.

\item\label{prop:index-monotonicity} \textbf{Naturality and monotonicity.}
If $f:S\to S'$ is a continuous map and the characteristic classes satisfy $h_{S}=f^{*}h_{S'}$, then
$$
(h_{S'})^{r}=0\quad\Longrightarrow\quad
(h_{S})^{r}=f^{*}((h_{S'})^{r})=0.
$$
Hence $i_{h_{S}}(S)\leq i_{h_{S'}}(S')$. In particular, the index is monotone with respect to inclusions when the class on the subspace is the restriction of the ambient class. Naturality also applies to the map of quotients induced by an equivariant map of free actions, since the principal bundle on the domain is the pullback of that on the target.

\item\label{prop:index-section} \textbf{Local sections.}
If the restricted principal bundle admits a section on a nonempty set $U$, then its associated line bundle is trivial and $h|_{U}=0$. Thus $i_{h}(U)=1$ by (\ref{prop:index-normalization}). We only need this implication, not its converse. For the empty set the index is zero. In particular, each orbit of a free action has index one, since the quotient of the orbit is a point and the bundle over that point admits a section.

\item\label{prop:index-subadditivity} \textbf{Subadditivity.}
For a finite open cover $U=\bigcup_{i=1}^{k}U_{i}$, with $U_{i}$ open in $U$, the index satisfies
$$
i_{h}(U)\leq\sum_{i=1}^{k}i_{h}(U_{i}).
$$
We give the argument since it will be used in conjunction with the relative cohomology of the parameter space. Let $r_{i}=i_{h}(U_{i})$ and assume that all $r_{i}$ are finite, since otherwise the inequality is immediate. Property~(\ref{prop:index-normalization}) gives $h^{r_{i}}|_{U_{i}}=0$. Consider the following part of the exact sequence of the pair $(U,U_{i})$:
$$
H^{dr_{i}}(U,U_{i})
\xrightarrow{\ j_{i}^{*}\ } H^{dr_{i}}(U)
\xrightarrow{\ \iota_{i}^{*}\ } H^{dr_{i}}(U_{i}).
$$
Here $j_{i}^{*}$ is the map from relative to absolute cohomology and $\iota_{i}^{*}$ is the restriction to $U_{i}$. Since $\iota_{i}^{*}(h^{r_{i}}|_{U})=0$, exactness gives a relative class $\widetilde{h}_{i}\in H^{dr_{i}}(U,U_{i})$ such that
$$
j_{i}^{*}\widetilde{h}_{i}=h^{r_{i}}|_{U}.
$$
In terms of singular cochains, this means that we can choose a representative of $h^{r_{i}}|_{U}$ vanishing on chains in $U_{i}$. The relative cup product for the open cover (see~\cite[Section~3.2]{Hatcher}) gives, with $r_{0}=\sum_{i=1}^{k}r_{i}$,
$$
\widetilde{h}_{1}\smile\cdots\smile\widetilde{h}_{k}
\in H^{dr_{0}}(U,U_{1}\cup\cdots\cup U_{k})
=H^{dr_{0}}(U,U)=0.
$$
The map from relative to absolute cohomology takes this product to the product of the images of its factors, which is $h^{r_{0}}|_{U}$. Thus $h^{r_{0}}|_{U}=0$, proving subadditivity.

\item\label{prop:index-genus} \textbf{Comparison with the Schwarz genus.}
The index gives a lower bound for the Schwarz genus~\cite{Schwarz} of a principal bundle. By genus we mean the least number of open sets covering the base on each of which the bundle admits a continuous section. Unlike the usual Lusternik--Schnirelmann category~\cite{CLOT}, we do not require these sets to be contractible in the base. If $\pi_{0}|_{U}$ has genus $g$, the sets in such a cover have index at most one by (\ref{prop:index-section}), and (\ref{prop:index-subadditivity}) gives $i_{h}(U)\leq g$.

\item\label{prop:index-hopf} \textbf{Index and genus of the Hopf bundle.}
By \eqref{eq:projectivering} and (\ref{prop:index-normalization}), the index of the whole parameter space is $i_{h}(Z)=N_{\mathbb{K}}$. The same is true of the index of $Q$ with its class $h_{\mathbb{K}}$. The genus of the Hopf bundle on $Q$ is also $N_{\mathbb{K}}$. Indeed, (\ref{prop:index-genus}) gives the lower bound. For the upper bound, we use the $N_{\mathbb{K}}$ affine charts of $Q$. In an orthonormal $\mathbb{K}$-basis of the model spin module, on the chart where $\Phi_{i}\neq0$ we choose the representative $\Phi\cdot(\overline{\Phi_{i}}/|\Phi_{i}|)$, whose $i$th coordinate is real and positive. This description works in both cases with the indicated order of multiplication. For instance, in the case of $\C P^{1}\simeq\Sph^{2}$ the nonvanishing of the first Chern class prevents a continuous choice of a unit vector on the whole sphere. The above construction gives such a choice on each of the two affine charts, and the genus of the Hopf fibration $\Sph^{3}\to\Sph^{2}$ is two.
\end{enumerate}

The ideal-valued index of Fadell and Husseini~\cite{FH} retains the kernel of the homomorphism from the cohomology of the classifying space to equivariant cohomology. Here the homomorphism is $\eta_{\mathbb{K}}\mapsto h|_{U}$, and, since the ring of the classifying space has a single generator, the kernel is generated by $\eta_{\mathbb{K}}^{i_{h}(U)}$ when the index is finite. We will use only the numerical index and the relative version below. For relative equivariant category we refer to Ramsay~\cite{Ramsay}.

We now apply these properties to the cover of Proposition~\ref{prop:parametercover}. The section on $V_{i}$ given by part (ii) selects a unit vector in each line of the pullback of $\mathcal{L}_{\mathbb{K}}$ to $V_{i}$. Consequently, by (\ref{prop:index-section}), $h|_{V_{i}}=0$ and $i_{h}(V_{i})\leq1$. By \eqref{eq:phasepullback}, it is the same characteristic class for all $i$, even though the iterates used in constructing the sections may be different. Let $V=\bigcup_{i=1}^{k}V_{i}$; properties~(\ref{prop:index-subadditivity}) and~(\ref{prop:index-normalization}) give
\begin{equation}\label{eq:cupvanishing}
i_{h}(V)\leq k,\qquad h^{k}|_{V}=0.
\end{equation}
For $k=0$ we take $V=\varnothing$ and use (\ref{prop:index-normalization}). In particular, if $h^{r}|_{V}\neq0$ for some $r\geq0$, then (\ref{prop:index-normalization}) gives $k\geq i_{h}(V)\geq r+1$.

If the cover of $Z$ consisted only of the sets $V_{1},\ldots,V_{k}$, as in the usual application of the cohomological index to a variational problem with compactness, we would have $N_{\mathbb{K}}=i_{h}(Z)\leq k$. Here the cover also has the concentration region $\mathcal{W}$. Since $A\subset\mathcal{W}$ contains a copy of $Q$ obtained by fixing a point of $\Sph^{n-1}$, (\ref{prop:index-monotonicity}) gives $i_{h}(\mathcal{W})=N_{\mathbb{K}}$. Thus the absolute index of $\mathcal{W}$ can already account for the entire index of $Z$, and by (\ref{prop:index-subadditivity}) the estimate $i_{h}(Z)\leq i_{h}(\mathcal{W})+i_{h}(V)$ gives no lower bound on $k$. On $\mathcal{W}$, however, we have the center map $\mathcal{C}$ whose restriction to $A$ recovers the linking sphere up to homotopy. We will use the relative cohomology class associated with this sphere to estimate $i_{h}(\mathcal{W}\cap V)$, which is bounded above by $k$ by (\ref{prop:index-monotonicity}) and \eqref{eq:cupvanishing}.

\subsection{The relative cohomological index}\label{subsec:relativeobstruction}
We give the topological argument independently of the spinorial setting. Let $Q$ be a nonempty finite CW complex such that $H^{*}(Q;\mathbb{F})=\mathbb{F}[h]/(h^{s})$, where $s\geq1$ and $h$ has degree $d>0$. Let $Z=\overline{D}^{\,n}\times Q$, $A=\Sph^{n-1}\times Q$ and suppose that $Z=\mathcal{W}\cup V_{1}\cup\cdots\cup V_{k}$ is an open cover, $A\subset\mathcal{W}$ and $h|_{V_{i}}=0$. As above we regard $h$ as a class on $Z$ and write $V=\bigcup_{i=1}^{k}V_{i}$. In particular $i_{h}(Z)=s$ and, by properties~(\ref{prop:index-normalization}) and~(\ref{prop:index-subadditivity}), the argument of \eqref{eq:cupvanishing} gives $i_{h}(V)\leq k$. We assume $n\geq2$ as in the spinorial problem.

Let $B\subset U\subset Z$ and let $z\in H^{*}(U,B)$. Since relative cohomology is a module over absolute cohomology via the cup product
$$
H^{*}(U,B)\otimes_{\mathbb{F}}H^{*}(U)
\longrightarrow H^{*}(U,B),
$$
we can multiply a relative class on $(U,B)$ by the restriction of any power of $h$. Following the relative version of the cohomological index in Rademacher~\cite[Section~2]{Rademacher}, we define the order of $z$ with respect to $h$ by
$$
\operatorname{ord}_{h}(z)
=\inf\{r\in\mathbb{N}\cup\{0\}:z\smile(h^{r}|_{U})=0\}.
$$
If no power annihilates $z$, the order is $+\infty$. We also define the relative index of the pair by
$$
i_{h}(U,B)=\inf\{r\in\mathbb{N}\cup\{0\}:z\smile(h^{r}|_{U})=0
\text{ for every }z\in H^{*}(U,B)\}.
$$
As before, the infimum of the empty set is $+\infty$. In our application all the relative indices and orders are finite since $h^{s}=0$ on $Z$.

We list the relative properties separately from those of the absolute index. We include the properties of the cup product and of the connecting homomorphism which will allow us to estimate the order of the linking class.
\begin{enumerate}
\renewcommand{\theenumi}{RI\arabic{enumi}}
\renewcommand{\labelenumi}{(\theenumi)}
\item\label{prop:relative-normalization} \textbf{Normalization and comparison with the absolute index.}
The order of $z$ is zero if and only if $z=0$, since multiplication by $h^{0}|_{U}=1$ leaves $z$ unchanged. More generally, for an integer $r\geq0$, the order of $z$ is at most $r$ if and only if $z\smile(h^{r}|_{U})=0$, since all higher powers also annihilate $z$. In particular,
$$
\operatorname{ord}_{h}(z)\leq i_{h}(U,B)\leq i_{h}(U).
$$
The first inequality follows from the definition of $i_{h}(U,B)$. For the second, if $h^{r}|_{U}=0$ in absolute cohomology, multiplication by this class annihilates every relative class. When $B=\varnothing$, taking $z=1_{U}$ gives
$$
i_{h}(U,\varnothing)=i_{h}(U)=\operatorname{ord}_{h}(1_{U}).
$$
If the relative cohomology of $(U,B)$ is generated by a single class $z_{0}$ as a module over $\mathbb{F}[h]$, then
$$
i_{h}(U,B)=\operatorname{ord}_{h}(z_{0}).
$$
Indeed, if $z_{0}\smile(h^{r}|_{U})=0$, then multiplication by $h^{r}|_{U}$ also annihilates all classes of the form $z_{0}\smile P(h|_{U})$, where $P$ is a polynomial. These classes exhaust the relative cohomology by the assumption.

\item\label{prop:relative-naturality} \textbf{Naturality of the order.}
Let $f:(U',B')\to(U,B)$ be a continuous map of pairs and let $h'=f^{*}(h|_{U})$. For any $z\in H^{*}(U,B)$ we have
$$
\operatorname{ord}_{h'}(f^{*}z)\leq\operatorname{ord}_{h}(z).
$$
Indeed, if $z\smile(h^{r}|_{U})=0$, then $f^{*}z\smile (h')^{r}=f^{*}(z\smile(h^{r}|_{U}))=0$ by naturality of the cup product. In particular the order of a relative class cannot increase when we restrict it from $(Z,A)$ to $(\mathcal{W},A)$. This assertion concerns the order of a given class; we do not claim monotonicity of the index of the entire relative cohomology under arbitrary maps of pairs.

\item\label{prop:relative-product} \textbf{Compatibility of the relative and absolute cup products.}
For $a,b\in H^{*}(U,B)$, denote by $\overline{b}$ the image of $b$ under the map $H^{*}(U,B)\to H^{*}(U)$. Then
$$
a\smile b=a\smile\overline{b}\quad\text{in }H^{*}(U,B).
$$
Indeed, a relative cochain on $(U,B)$ is an absolute cochain vanishing on chains in $B$. If $x,y$ are relative cocycles representing $a,b$, the cochain $x\smile y$ represents the same relative class when $y$ is regarded as an absolute cocycle, since $x$ vanishes on chains in $B$. Moreover, $\overline{b}|_{B}=0$ by exactness of
$$
H^{*}(U,B)\longrightarrow H^{*}(U)\longrightarrow H^{*}(B).
$$
By associativity, for every $r\geq0$,
$$
(a\smile b)\smile(h^{r}|_{U})=a\smile(\overline{b}\smile(h^{r}|_{U})).
$$
Consequently, to annihilate a relative product it suffices to annihilate the absolute image of one of its factors. In particular, if $\overline{b}\smile(h^{r}|_{U})=0$, then $\operatorname{ord}_{h}(a\smile b)\leq r$.

\item\label{prop:relative-extension} \textbf{The extension obstruction.}
The obstruction to extending a class from a subspace to the ambient space is given by the connecting homomorphism in the long exact sequence of the pair. More generally, if $\iota:B\hookrightarrow S$ is the inclusion of a subspace, the long exact sequence contains
$$
H^{r}(S)\xrightarrow{\ \iota^{*}\ }H^{r}(B)
\xrightarrow{\ \delta_{S,B}\ }H^{r+1}(S,B)
\longrightarrow H^{r+1}(S).
$$
Thus $\delta_{S,B}(\beta)=0$ if and only if $\beta$ is the restriction of a class in $H^{r}(S)$. Notice that we are asking for an extension of a cohomology class, not just of a cochain. The latter extension is always possible. The issue is whether the extending cochain can be taken to be closed.

To describe the map explicitly, represent $\beta$ by a cocycle $z$ on $B$ and extend $z$ to a cochain $\widetilde{z}$ on $S$. For instance, we can set $\widetilde{z}$ equal to zero on the singular simplices whose images are not contained in $B$. Since $dz=0$, the coboundary $d\widetilde{z}$ vanishes on chains in $B$ and represents $\delta_{S,B}(\beta)$ in relative cohomology. Two such extensions differ by a relative cochain, so their coboundaries give the same relative class. Here a relative cochain on $(S,B)$ is an absolute cochain that vanishes on chains in $B$. If $[d\widetilde{z}]=0$ in relative cohomology, we can write $d\widetilde{z}=d\eta$ with $\eta$ a relative cochain. Then $\widetilde{z}-\eta$ is a closed cochain on $S$ whose restriction to $B$ is still $z$. This is the cochain interpretation of the exactness used above.

If $C$ is a relative $(r+1)$-cycle, then $\partial C$ lies in $B$ and
$$
\la\delta_{S,B}(\beta),[C]\ra
=(d\widetilde{z})(C)=z(\partial C)
=\la\beta,[\partial C]\ra.
$$
Here the brackets denote evaluation of a cohomology class on a homology class. The last formula can be viewed as a cohomological version of Stokes' formula: the obstruction is detected by evaluating the given class on the boundary of a relative cycle. The construction commutes with pullback by maps of pairs, since pullback commutes with the coboundary. See \cite[Section~3.1]{Hatcher}.

\item\label{prop:relative-connecting} \textbf{Compatibility of the connecting homomorphism with multiplication by absolute classes.}
Let $\beta\in H^{l}(B)$ and $w\in H^{j}(S)$, where $B\subset S$. Then
$$
\delta_{S,B}(\beta\smile(w|_{B}))=\delta_{S,B}(\beta)\smile w.
$$
Indeed, let $\widetilde{z}$ be a cochain on $S$ extending a cocycle representing $\beta$ on $B$ and let $\gamma$ be a cocycle representing $w$ on $S$. Then $\widetilde{z}\smile\gamma$ extends a representative of $\beta\smile(w|_{B})$, and
$$
d(\widetilde{z}\smile\gamma)=d\widetilde{z}\smile\gamma
$$
since $d\gamma=0$. The right-hand side is a relative cochain representing $\delta_{S,B}(\beta)\smile w$. This proves the identity. In particular, taking $w=h^{r}|_{S}$ for $B\subset S\subset Z$ and using (\ref{prop:relative-extension}), we see that
$$
\operatorname{ord}_{h}(\delta_{S,B}(\beta))
=\inf\{r\in\mathbb{N}\cup\{0\}:\beta\smile(h^{r}|_{B})\text{ extends to }S\}.
$$
Thus the order measures how many powers of $h$ are needed before the obstruction to extension vanishes.
\end{enumerate}

There are two extensions to consider. We first ask whether the class of the sphere factor of $A$ extends to $\mathcal{W}$, where the center map is defined. We then ask whether a class on $\mathcal{W}$ extends to the whole parameter space $Z$. The first question depends on the topology of the punctured manifold, while the second involves the vanishing of powers of $h$ on $V$. We begin by computing the obstruction to extending the sphere class to the whole of $Z$.

We first apply (\ref{prop:relative-extension}) to $(\overline{D}^{\,n},\Sph^{n-1})$. Since $n\geq2$ and the disk is contractible, the two outside groups in the sequence of (\ref{prop:relative-extension}) vanish for $r=n-1$. The connecting homomorphism is therefore an isomorphism. Choose $\omega\in H^{n-1}(\Sph^{n-1})$ with $\la\omega,[\Sph^{n-1}]\ra=1$ for the boundary orientation. The evaluation formula in (\ref{prop:relative-extension}) gives
$$
\la\delta_{\overline{D}^{\,n},\Sph^{n-1}}(\omega),
[\overline{D}^{\,n},\Sph^{n-1}]\ra
=\la\omega,[\Sph^{n-1}]\ra=1.
$$
Thus $\delta_{\overline{D}^{\,n},\Sph^{n-1}}(\omega)$ is the relative orientation class of the disk. For real coefficients, one can interpret the failure of $\omega$ to extend as follows: a closed $(n-1)$-form on the disk has zero integral over the boundary by Stokes' theorem, whereas the integral of a normalized representative of $\omega$ over the sphere is one.

The first projection $\operatorname{pr}_{1}:(Z,A)\to(\overline{D}^{\,n},\Sph^{n-1})$ restricts on $A$ to $\pi$. By naturality of the connecting homomorphism in (\ref{prop:relative-extension}), we obtain the class
$$
u_{\mathrm{rel}}=\delta_{Z,A}(\pi^{*}\omega)
=\operatorname{pr}_{1}^{*}\delta_{\overline{D}^{\,n},\Sph^{n-1}}(\omega)
\in H^{n}(Z,A).
$$
For each fixed $x\in Q$, its restriction to the disk $\overline{D}^{\,n}\times\{x\}$ relative to its boundary is the orientation class just computed. In particular $u_{\mathrm{rel}}\neq0$, so $\pi^{*}\omega$ cannot extend to all of $Z$.

The same obstruction persists after multiplication by the nonzero powers of $h$. To see this, the relative K\"unneth formula over $\mathbb{F}$ gives
$$
H^{l}(Z,A)\simeq\bigoplus_{i+j=l}
H^{i}(\overline{D}^{\,n},\Sph^{n-1})\otimes_{\mathbb{F}}H^{j}(Q).
$$
The relative cohomology of the disk is one-dimensional in degree $n$ and vanishes in all other degrees. Thus
\begin{equation}\label{eq:relativebasis}
H^{*}(Z,A)=\bigoplus_{j=0}^{s-1}\mathbb{F}\,(u_{\mathrm{rel}}\smile h^{j}).
\end{equation}
In particular, multiplication by $u_{\mathrm{rel}}$ takes each nonzero class $h^{j}$ of $Q$ to a nonzero relative class of degree $n+dj$ on $(Z,A)$. This follows from the identification of the product with the tensor product of the relative orientation class of the disk and $h^{j}$. In fact \eqref{eq:relativebasis} shows that the relative cohomology of $(Z,A)$ is generated by the single class $u_{\mathrm{rel}}$ as a module over $\mathbb{F}[h]$. Since $u_{\mathrm{rel}}\smile h^{s-1}\neq0$ and $h^{s}=0$, property~(\ref{prop:relative-normalization}) gives
$$
\operatorname{ord}_{h}(u_{\mathrm{rel}})=i_{h}(Z,A)=s.
$$
For each $j\geq0$ put
$$
\omega_{j}=\pi^{*}\omega\smile(h^{j}|_{A})\in H^{n-1+dj}(A).
$$
Since $h^{j}$ is defined on all of $Z$, property~(\ref{prop:relative-connecting}) gives
\begin{equation}\label{eq:weightedobstruction}
\delta_{Z,A}(\omega_{j})=u_{\mathrm{rel}}\smile h^{j}.
\end{equation}
By \eqref{eq:relativebasis} and (\ref{prop:relative-extension}), none of the classes $\omega_{0},\ldots,\omega_{s-1}$ extends from $A$ to $Z$. For $j\geq s$, $\omega_{j}=0$. Thus the relative order of $u_{\mathrm{rel}}$ measures the smallest exponent for which the corresponding sphere class extends to the whole parameter space. We similarly put
$$
u_{\mathcal{W}}=\delta_{\mathcal{W},A}(\omega_{0})\in H^{n}(\mathcal{W},A).
$$
By (\ref{prop:relative-extension}) this is the restriction of $u_{\mathrm{rel}}$ to $(\mathcal{W},A)$, so (\ref{prop:relative-naturality}) gives $\operatorname{ord}_{h}(u_{\mathcal{W}})\leq\operatorname{ord}_{h}(u_{\mathrm{rel}})$. Property~(\ref{prop:relative-connecting}) also gives
$$
\delta_{\mathcal{W},A}(\omega_{j})
=u_{\mathcal{W}}\smile(h^{j}|_{\mathcal{W}}).
$$
Therefore, again by (\ref{prop:relative-connecting}), the order of $u_{\mathcal{W}}$ is the smallest exponent $j$ for which $\omega_{j}$ extends from $A$ to $\mathcal{W}$.

To extend a class on $\mathcal{W}$ to $Z$, we use the Mayer--Vietoris sequence for the open cover $Z=\mathcal{W}\cup V$. In degree $\ell$ it contains
$$
H^{\ell}(Z)\longrightarrow H^{\ell}(\mathcal{W})\oplus H^{\ell}(V)
\xrightarrow{\ r_{\mathrm{MV}}\ } H^{\ell}(\mathcal{W}\cap V).
$$
The first map is given by restriction to both open sets and
$$
r_{\mathrm{MV}}(\alpha,\beta)
=\alpha|_{\mathcal{W}\cap V}-\beta|_{\mathcal{W}\cap V}.
$$
Thus two classes are restrictions of a common class on $Z$ if and only if they agree on the intersection. We refer to~\cite[Section~3.1]{Hatcher}. In particular, if a class on $\mathcal{W}$ vanishes upon restriction to $\mathcal{W}\cap V$, it can be extended to $Z$ by taking the zero class on $V$. We do not need the extension to be unique.

In our application we know that $h^{k}$ vanishes on $V$ and hence on $\mathcal{W}\cap V$. Multiplication by a power of $h$ vanishing on this intersection therefore allows us to use the above extension procedure, even when the original class on $\mathcal{W}$ does not vanish there. The following lemma relates the order of the obstruction on the whole parameter space to its order on the region of concentration and to the index of $\mathcal{W}\cap V$. We will then use the geometry of the punctured manifold to estimate the order of $u_{\mathcal{W}}$.

\begin{lemma}\label{lem:mayer}
Let $r=i_{h}(\mathcal{W}\cap V)$.
\begin{enumerate}
\renewcommand{\theenumi}{\roman{enumi}}
\renewcommand{\labelenumi}{(\theenumi)}
\item\label{lem:mayer-absolute} If $\alpha\in H^{*}(\mathcal{W})$ satisfies $\alpha|_{A}=0$, then $\alpha\smile(h^{r}|_{\mathcal{W}})=0$.
\item\label{lem:mayer-order} The relative orders satisfy
$$
\operatorname{ord}_{h}(u_{\mathrm{rel}})
\leq \operatorname{ord}_{h}(u_{\mathcal{W}})+i_{h}(\mathcal{W}\cap V).
$$
\item\label{lem:mayer-factorization} If $u_{\mathcal{W}}=a\smile b$ for two relative classes $a,b\in H^{*}(\mathcal{W},A)$ of positive degrees, then
$$
\operatorname{ord}_{h}(u_{\mathcal{W}})\leq i_{h}(\mathcal{W}\cap V).
$$
\end{enumerate}
In particular $k\geq s-\operatorname{ord}_{h}(u_{\mathcal{W}})$, so that $u_{\mathcal{W}}=0$ implies $k\geq s$, while the factorization in (\ref{lem:mayer-factorization}) implies $k\geq\lceil s/2\rceil$.
\end{lemma}
\begin{proof}
Let $\alpha\in H^{l}(\mathcal{W})$. By the vanishing of $h^{s}$, $r$ is finite, and property~(\ref{prop:index-normalization}) gives
$$
(\alpha\smile(h^{r}|_{\mathcal{W}}))|_{\mathcal{W}\cap V}
=\alpha|_{\mathcal{W}\cap V}\smile h^{r}|_{\mathcal{W}\cap V}=0.
$$
Therefore the classes $\alpha\smile(h^{r}|_{\mathcal{W}})$ on $\mathcal{W}$ and $0$ on $V$ have the same restriction to the intersection. By the Mayer--Vietoris sequence there exists $\beta\in H^{l+dr}(Z)$ such that
$$
\beta|_{\mathcal{W}}=\alpha\smile(h^{r}|_{\mathcal{W}}),\qquad
\beta|_{V}=0.
$$
To prove (\ref{lem:mayer-absolute}), suppose that $\alpha|_{A}=0$. Since $A\subset\mathcal{W}$, the class $\beta$ then also vanishes on $A$. The restriction $H^{*}(Z)\to H^{*}(A)$ is injective: for a fixed $\theta_{0}\in\Sph^{n-1}$ the inclusion $\{\theta_{0}\}\times Q\hookrightarrow Z$ factors through $A$ and is a homotopy equivalence (we contract the disk to $\theta_{0}$). Thus a class on $Z$ that vanishes on $A$ must vanish on $Z$. In particular $\beta=0$, and its restriction to $\mathcal{W}$ gives $\alpha\smile(h^{r}|_{\mathcal{W}})=0$.

To prove (\ref{lem:mayer-order}), let $t=\operatorname{ord}_{h}(u_{\mathcal{W}})$. By property~(\ref{prop:relative-connecting}), we have
$$
\delta_{\mathcal{W},A}(\omega_{t})
=u_{\mathcal{W}}\smile(h^{t}|_{\mathcal{W}})=0.
$$
By property~(\ref{prop:relative-extension}) for the pair $(\mathcal{W},A)$, there exists $\alpha\in H^{n-1+dt}(\mathcal{W})$ such that $\alpha|_{A}=\omega_{t}$. Applying the Mayer--Vietoris construction at the beginning of the proof to this class gives $\beta\in H^{n-1+d(t+r)}(Z)$ satisfying
$$
\beta|_{\mathcal{W}}=\alpha\smile(h^{r}|_{\mathcal{W}}),
\qquad \beta|_{V}=0.
$$
Since $A\subset\mathcal{W}$, its restriction to $A$ is
$$
\beta|_{A}=(\alpha|_{A})\smile(h^{r}|_{A})
=\omega_{t}\smile(h^{r}|_{A})=\omega_{t+r}.
$$
Thus $\omega_{t+r}$ extends to the whole of $Z$. By (\ref{prop:relative-extension}) and \eqref{eq:weightedobstruction},
$$
0=\delta_{Z,A}(\omega_{t+r})=u_{\mathrm{rel}}\smile h^{t+r}.
$$
Property~(\ref{prop:relative-normalization}) gives $\operatorname{ord}_{h}(u_{\mathrm{rel}})\leq t+r$, proving (\ref{lem:mayer-order}).

To prove (\ref{lem:mayer-factorization}), we now have to estimate the order of the obstruction to extending $\omega_{0}$ even to $\mathcal{W}$. Denote by $\overline{b}$ the image of $b$ under the map from relative to absolute cohomology. By (\ref{prop:relative-product}), the absolute image satisfies $\overline{b}|_{A}=0$. Part~(\ref{lem:mayer-absolute}) thus applies to $\overline{b}$ and gives
$$
\overline{b}\smile(h^{r}|_{\mathcal{W}})=0\quad\text{in }H^{*}(\mathcal{W}).
$$
We now use this absolute vanishing in the relative group $H^{*}(\mathcal{W},A)$. Property~(\ref{prop:relative-product}) allows us to replace the second factor in $a\smile b$ by its absolute image $\overline{b}$. This is why the factorization of the obstruction is useful: it permits us to apply the vanishing in (\ref{lem:mayer-absolute}) to one of its two factors. In fact, by associativity and (\ref{prop:relative-product}),
\begin{align*}
u_{\mathcal{W}}\smile(h^{r}|_{\mathcal{W}})
&=(a\smile b)\smile(h^{r}|_{\mathcal{W}})\\
&=a\smile(\overline{b}\smile(h^{r}|_{\mathcal{W}}))=0.
\end{align*}
Hence by (\ref{prop:relative-normalization}), $\operatorname{ord}_{h}(u_{\mathcal{W}})\leq r$, as asserted.

Finally, recall that $\operatorname{ord}_{h}(u_{\mathrm{rel}})=s$ by \eqref{eq:relativebasis}. Property~(\ref{prop:index-monotonicity}) and \eqref{eq:cupvanishing} give
$$
s\leq\operatorname{ord}_{h}(u_{\mathcal{W}})+r
\leq\operatorname{ord}_{h}(u_{\mathcal{W}})+k.
$$
In particular, if $u_{\mathcal{W}}=0$ then $s\leq r\leq k$. If the factorization in (\ref{lem:mayer-factorization}) holds, then $s\leq2r\leq2k$, so $k\geq\lceil s/2\rceil$.
\end{proof}

We apply this lemma with $s=N_{\mathbb{K}}$ and the cover of Proposition~\ref{prop:parametercover}. In each of the next two subsections we estimate the order of $u_{\mathcal{W}}$ for an arbitrary chosen group and then specialize to the complex and quaternionic cases.

\subsection{Several punctures}
We first recall the homology of the linking spheres. We orient the spheres as boundaries of the deleted balls and write $B_{a}=\overline{B}_{\eps}(p_{a})$.

\begin{lemma}\label{lem:puncturehomology}
For field coefficients and $Y=M\setminus\bigcup_{a=1}^{m}\operatorname{int}B_{a}$, there is an exact sequence
\begin{equation}\label{eq:punctureexact}
0\longrightarrow\mathbb{F}\xrightarrow{\Delta}\mathbb{F}^{m}
\xrightarrow{\partial}H_{n-1}(Y;\mathbb{F})
\longrightarrow H_{n-1}(M;\mathbb{F})\longrightarrow0,
\quad \Delta(1)=(1,\ldots,1).
\end{equation}
The boundary of the $a$th standard basis vector is its oriented linking sphere. For $m\geq 2$, each such class is nonzero.
\end{lemma}
\begin{proof}
By excision and the orientations induced from $M$,
$$
H_{j}(M,Y;\mathbb{F})\simeq
\bigoplus_{a=1}^{m}H_{j}(B_{a},\partial B_{a};\mathbb{F})
=\begin{cases}
\mathbb{F}^{m},&j=n,\\
0,&j\neq n.
\end{cases}
$$
Since $H_{n}(Y;\mathbb{F})=0$, the long exact sequence of the pair gives \eqref{eq:punctureexact}. Indeed, the fundamental class of $M$ restricts to the relative fundamental class of each ball, which gives the diagonal map. The connecting homomorphism sends each relative class to the class of its oriented boundary, homologous to the corresponding linking sphere by radial deformation in the annulus. Exactness implies that the only relation is generated by the sum of these classes. For $m\geq2$ no coordinate vector lies on the diagonal, so every linking sphere represents a nonzero class and in particular is not contractible in $Y$.
\end{proof}

Fix one of the punctures $p_{a}$. By Lemma~\ref{lem:puncturehomology} its linking sphere represents a nonzero class in $H_{n-1}(Y;\mathbb{F})$. The universal coefficient theorem over a field gives a class $\alpha\in H^{n-1}(Y;\mathbb{F})$ such that $\ell_{a}^{*}\alpha=\omega$. Indeed, we choose the linear functional on $H_{n-1}(Y;\mathbb{F})$ taking the value one on the oriented linking class. For the chosen group with finitely many critical orbits, Proposition~\ref{prop:parametercover}(i) gives
$$
(\mathcal{C}^{*}\alpha)|_{A}=\pi^{*}\ell_{a}^{*}\alpha
=\pi^{*}\omega=\omega_{0}.
$$
Thus $\omega_{0}$ extends to $\mathcal{W}$ and properties~(\ref{prop:relative-extension}) and~(\ref{prop:relative-normalization}) give
$$
u_{\mathcal{W}}=\delta_{\mathcal{W},A}(\omega_{0})=0,
\qquad \operatorname{ord}_{h}(u_{\mathcal{W}})=0.
$$
Applying Lemma~\ref{lem:mayer}(\ref{lem:mayer-order}) and using (\ref{prop:index-monotonicity}) together with \eqref{eq:cupvanishing}, we obtain
$$
N_{\mathbb{K}}=\operatorname{ord}_{h}(u_{\mathrm{rel}})
\leq i_{h}(\mathcal{W}\cap V)
\leq i_{h}(V)\leq k.
$$
Since the index of $Z$ is $N_{\mathbb{K}}$, property~(\ref{prop:index-monotonicity}) also gives $i_{h}(\mathcal{W}\cap V)=N_{\mathbb{K}}$. By (\ref{prop:index-normalization}), $h^{N_{\mathbb{K}}-1}|_{\mathcal{W}\cap V}\neq0$. The genus of the restricted Hopf bundle on $\mathcal{W}\cap V$ is exactly $N_{\mathbb{K}}$: (\ref{prop:index-genus}) gives the lower bound and the restrictions of the affine charts in (\ref{prop:index-hopf}) give the upper bound.

\subsubsection{Complex multiplicity}
\begin{proof}[Proof of Theorem~\ref{thm:multiplicity}(i)]
An infinite number of phase orbits gives the asserted bound immediately. Otherwise take $\mathbb{K}=\C$ in the preceding argument. Since $N_{\C}=N$, there are at least $N$ distinct critical values. By Lemma~\ref{lem:dualconversion} these give at least $N$ distinct energies and phase orbits.
\end{proof}

\subsubsection{Quaternionic multiplicity}
\begin{proof}[Proof of Theorem~\ref{thm:multiplicity}(iii) when $m\geq2$]
In the quaternionic dimensions we use the action of $\mathrm{Sp}(1)$ verified in Subsection~\ref{subsec:quaternionic}. If the number of quaternionic orbits is finite, apply the same argument with $\mathbb{K}=\mathbb{H}$ and $N_{\mathbb{H}}=N/2$. This gives at least $N/2$ distinct energies and hence at least $N/2$ distinct quaternionic orbits. If the number of such orbits is infinite, the orbit bound is immediate.
\end{proof}

\subsection{One puncture}
Suppose $P=\{p_{1}\}$. By Lemma~\ref{lem:puncturehomology}, the linking class $(\ell_{1})_{*}[\Sph^{n-1}]\in H_{n-1}(Y)$ is zero. Hence no class in $H^{n-1}(Y)$ pulls back to $\omega$ by $\ell_{1}$. The center map alone does not give the vanishing of $u_{\mathcal{W}}$ as in the several-puncture case. To estimate its relative order, we will use the topology of the closed manifold $M$. We first show how Poincar\'e duality gives a factorization of the obstruction to extending the sphere class across the punctured manifold.

\begin{lemma}\label{lem:factorization}
Let $B=B_{2R}(p_{1})$, $B^{\times}=B\setminus\{p_{1}\}$ and $M^{\times}=M\setminus\{p_{1}\}$. Let $\omega_{B}\in H^{n-1}(B^{\times})$ be the generator satisfying $\ell_{1}^{*}\omega_{B}=\omega$. If $H^{i}(M)\neq0$ for some $0<i<n$, there exist classes
$$
a\in H^{i}(M^{\times},B^{\times}),\qquad
b'\in H^{n-i}(M^{\times},B^{\times})
$$
such that
\begin{equation}\label{eq:factorization}
a\smile b'=\delta_{M^{\times},B^{\times}}(\omega_{B}).
\end{equation}
\end{lemma}
\begin{proof}
The manifold $M$ is closed, connected and oriented. Given a nonzero class $\alpha\in H^{i}(M)$, Poincar\'e duality \cite[Theorem~3.30]{Hatcher} gives $\beta\in H^{n-i}(M)$ such that $\alpha\smile\beta$ generates $H^{n}(M)$. We first lift these classes to the pair $(M,B)$. Since $B$ is contractible, the map
$$
H^{j}(M,B)\longrightarrow H^{j}(M)
$$
is an isomorphism for $j\geq2$ by the exact sequence of the pair. It is also an isomorphism for $j=1$ because the restriction $H^{0}(M)\to H^{0}(B)$ is an isomorphism. Both $i$ and $n-i$ are positive, so both classes lift. Their product generates $H^{n}(M,B)$ by compatibility of the product with the map to absolute cohomology.

We can excise $\{p_{1}\}$ since its closure lies in the interior of $B$. Restriction therefore gives an isomorphism
$$
H^{*}(M,B)\longrightarrow H^{*}(M^{\times},B^{\times})
$$
preserving products. In particular the top relative group on the right is one-dimensional. On the other hand $M^{\times}$ deformation retracts onto $Y$ by pushing radii smaller than $\eps$ out to $\eps$. Since $Y$ is a compact connected manifold with nonempty boundary, $H^{n}(M^{\times})=H^{n}(Y)=0$. Exactness of
$$
H^{n-1}(B^{\times})\xrightarrow{\ \delta_{M^{\times},B^{\times}}\ }
H^{n}(M^{\times},B^{\times})\longrightarrow H^{n}(M^{\times})
$$
implies that $\delta_{M^{\times},B^{\times}}$ is onto. Its domain is one-dimensional since $B^{\times}$ retracts onto the linking sphere. Thus the right-hand side of \eqref{eq:factorization} is a generator. Multiplying one of the two restricted lifts by a nonzero scalar gives \eqref{eq:factorization}.
\end{proof}

We now use the factorization in Lemma~\ref{lem:factorization} for the cover of Proposition~\ref{prop:parametercover}, choosing the field in the hypothesis of the multiplicity theorem. For the chosen group with finitely many critical orbits, the center map gives a map of pairs
$$
\mathcal{C}:(\mathcal{W},A)\longrightarrow(M^{\times},B^{\times}).
$$
Indeed, its values lie in $Y\subset M^{\times}$, and its restriction to $A$ is homotopic to $\ell_{1}\circ\pi$ inside $B^{\times}$. Hence $(\mathcal{C}|_{A})^{*}\omega_{B}=\pi^{*}\omega$. Put $a_{\mathcal{W}}=\mathcal{C}^{*}a$ and $b_{\mathcal{W}}=\mathcal{C}^{*}b'$ for the classes of Lemma~\ref{lem:factorization}. By naturality of the cup product and of the connecting homomorphism in (\ref{prop:relative-extension}),
\begin{align*}
a_{\mathcal{W}}\smile b_{\mathcal{W}}
&=\mathcal{C}^{*}\delta_{M^{\times},B^{\times}}(\omega_{B})\\
&=\delta_{\mathcal{W},A}((\mathcal{C}|_{A})^{*}\omega_{B})
=\delta_{\mathcal{W},A}(\omega_{0})=u_{\mathcal{W}}.
\end{align*}
Both relative classes have positive degrees. By Lemma~\ref{lem:mayer}(\ref{lem:mayer-factorization}), the factorization above gives
$$
\operatorname{ord}_{h}(u_{\mathcal{W}})
\leq i_{h}(\mathcal{W}\cap V).
$$
Applying Lemma~\ref{lem:mayer}(\ref{lem:mayer-order}), property~(\ref{prop:index-monotonicity}) and \eqref{eq:cupvanishing}, we obtain
\begin{align*}
N_{\mathbb{K}}=\operatorname{ord}_{h}(u_{\mathrm{rel}})
&\leq\operatorname{ord}_{h}(u_{\mathcal{W}})+i_{h}(\mathcal{W}\cap V)\\
&\leq 2i_{h}(\mathcal{W}\cap V)\leq 2k.
\end{align*}
In particular, by (\ref{prop:index-normalization}),
$$
h^{\lceil N_{\mathbb{K}}/2\rceil-1}|_{\mathcal{W}\cap V}\neq0,
\qquad k\geq\lceil N_{\mathbb{K}}/2\rceil.
$$
The factor of two reflects the difference between the two cases: here the factorization bounds the order of the obstruction on $\mathcal{W}$ by the absolute index of $\mathcal{W}\cap V$, whereas for several punctures that order was zero. In terms of the two extensions involved in Lemma~\ref{lem:mayer}, multiplication by $h^{k}$ first annihilates the obstruction to extending to $\mathcal{W}$ and a second multiplication by $h^{k}$ gives an extension to $Z$.

\subsubsection{Complex multiplicity}
\begin{proof}[Proof of Theorem~\ref{thm:multiplicity}(ii)]
If there are finitely many phase orbits of solutions in \eqref{eq:levels}, take $\mathbb{K}=\C$. Since $N=2^{\lfloor n/2\rfloor}$ is even, the preceding bound gives $k\geq N/2$. Lemma~\ref{lem:dualconversion} gives at least $N/2$ distinct energies and phase orbits. Otherwise the orbit bound is immediate.
\end{proof}

\subsubsection{Quaternionic multiplicity}
\begin{proof}[Proof of Theorem~\ref{thm:multiplicity}(iii) when $m=1$]
If the number of quaternionic orbits is finite, take $\mathbb{K}=\mathbb{H}$. We obtain
$$
k\geq\left\lceil\frac{N_{\mathbb{H}}}{2}\right\rceil
=\left\lceil\frac{N}{4}\right\rceil.
$$
The equivariant correspondence in Lemma~\ref{lem:dualconversion} gives the claimed energies and orbits. In the infinite case the orbit bound follows immediately. In dimensions two and three, $N_{\mathbb{H}}=1$, so the integer rounding gives existence of at least one quaternionic orbit.
\end{proof}

\subsection{The homotopical existence result}
\begin{proof}[Proof of Corollary~\ref{thm:existence}]
Assume that $\ell_{a}$ is not nullhomotopic in $M\setminus P$. If there were no nontrivial solution in \eqref{eq:levels}, we could apply Proposition~\ref{prop:parametercover} with $\mathbb{K}=\C$ and $k=0$, giving $\mathcal{W}=Z_{\C}$. Fix $[\Phi]\in Q_{\C}$. The map
$$
z\longmapsto\mathcal{C}(z,[\Phi]),\qquad z\in\overline{D}^{\,n},
$$
takes values in $Y\subset M\setminus P$ and its restriction to $\Sph^{n-1}$ is homotopic to $\ell_{a}$ in this space. On the disk of radius $1/2$ use the same map with argument $2z$, and on the outer annulus use this homotopy with parameter $2|z|-1$ and angular variable $z/|z|$. The two maps agree at $|z|=1/2$ and give a continuous extension of $\ell_{a}$ to the closed disk in $M\setminus P$. This is a contradiction.

To prove the last assertion, put $P=\{p_{1}\}$ and suppose first that $\pi_{1}(M)\neq0$. Let $\Pi:\widetilde{M}\to M$ be the universal covering and set $\widetilde{P}=\Pi^{-1}(p_{1})$. By excision, using the disjoint lifts of a small normal ball about $p_{1}$, we have
$$
H_{n}(\widetilde{M},\widetilde{M}\setminus\widetilde{P};\mathbb{F})
\cong\bigoplus_{\widetilde p\in\widetilde{P}}\mathbb{F},
$$
where the generators are the relative fundamental classes of the lifted balls, with the induced orientations. Here $\mathbb{F}$ is any field. If $\pi_{1}(M)$ is infinite, then $\widetilde{M}$ is noncompact and $H_{n}(\widetilde{M};\mathbb{F})=0$. If $\pi_{1}(M)$ is finite and nontrivial, then $\widetilde{M}$ is closed and the image of its fundamental class in the above direct sum is the diagonal vector, as in Lemma~\ref{lem:puncturehomology}. In either case, the class of an individual lifted ball does not belong to the image of $H_{n}(\widetilde{M};\mathbb{F})$. By the exact sequence of the pair, its boundary class in $H_{n-1}(\widetilde{M}\setminus\widetilde{P};\mathbb{F})$ is nonzero. This class is represented by the corresponding lift of $\ell_{1}$. If $\ell_{1}$ extended to a disk in $M\setminus\{p_{1}\}$, the extension would lift to $\widetilde{M}\setminus\widetilde{P}$ with the prescribed boundary lift, contradicting the nonvanishing of this class.

Suppose now that $M$ is simply connected and is not a homotopy sphere. Then $H^{i}(M;\mathbb{F})\neq0$ for some field $\mathbb{F}$ and some $0<i<n$. Indeed, otherwise the universal coefficient theorem and the finite generation of the integral homology groups imply that $M$ is an integral homology sphere. Since $M$ is simply connected, the Hurewicz and Whitehead theorems would then imply that $M$ is homotopy equivalent to $\Sn$ (see~\cite{Hatcher}). Since $M\setminus\{p_{1}\}$ deformation retracts onto $Y$, a nullhomotopy of $\ell_{1}$ would give a nullhomotopy of the attaching map of the missing $n$-cell in $Y$. Consequently $M\simeq Y\vee\Sn$. Since $H^{n}(Y;\mathbb{F})=0$, all cup products of complementary positive degrees strictly less than $n$ would vanish on $M$. This contradicts Poincar\'e duality and the nonvanishing of $H^{i}(M;\mathbb{F})$. Thus $\ell_{1}$ is not nullhomotopic in either case, and the first assertion applies.
\end{proof}

\appendix
\section{Regularity and the interface Pohozaev identity}\label{app:interface}
We prove the identity used in Lemma~\ref{lem:flatLiouville}. For the Pohozaev identity with a smooth coefficient and its relation to the Kazdan--Warner obstruction we refer to \cite{AHO}. Here the nonlinearity has a jump across the interface. We will integrate over the region where the coefficient is one and keep the boundary term.

\subsection{Regularity through the interface}

\begin{lemma}\label{lem:BK}
Let $V\in L^{\infty}(\R^{n},\R)$ and let $W\in L^{p}(\R^{n})$ be a distributional solution of $D_{0}W=VF_{p}(W)$. Then $W$ is bounded and belongs to $W^{1,s}_{\mathrm{loc}}(\R^{n})$ for every $1<s<\infty$ and to $C^{0,\alpha}_{\mathrm{loc}}(\R^{n})$ for every $0<\alpha<1$.
\end{lemma}

\begin{proof}
We apply the estimates of Borrelli and Frank~\cite{BF}. In their notation put $h(x,z)=V(x)|z|^{p-2}\mathrm{Id}$. The bound
$$
\|h(x,z)\|\leq\|V\|_{\infty}|z|^{p-2}
$$
is precisely the growth condition (7) of \cite{BF}, since their critical exponent is $p=2n/(n-1)$. This condition allows measurable coefficients, in particular the characteristic functions used here.

For clarity, the Hermitian Clifford matrices in the convention $D_{0}=-i\sum_{j}\alpha_{j}\partial_{j}$ are $\alpha_{j}=i\,c(e_{j})$. In even dimension the spin modules agree up to a constant unitary identification. In odd dimension \cite{BF} uses the doubled module. Taking $\sigma_{j}=i\,c(e_{j})$ in their block representation (5), the isometry $W\mapsto(W,W)/\sqrt{2}$ intertwines the Dirac operators. Since it preserves the pointwise norm, it also intertwines the nonlinearities.

Propositions~3.1 and~3.2 of \cite{BF} now give boundedness and H\"older continuity. The equation then has a locally bounded right-hand side. Interior estimates for $D_{0}$ on arbitrary balls give the asserted $W^{1,s}$ regularity. These balls may cross the interface since we take no derivative of $V$.
\end{proof}

\subsection{The identity for a discontinuous coefficient}
Let $O=H_{+}$, and suppose
\begin{equation}\label{eq:generalstep}
W\in\dot{W}^{1,q}(\R^{n})\cap L^{p}(\R^{n}),\qquad
D_{0}W=\one_{O}F_{p}(W).
\end{equation}
We write $\nu_{O}$ for the outward normal to $O$ and take $X\in C^{\infty}_{c}(\R^{n},\R^{n})$. In a fixed Cartesian spin frame we write $\partial_{X}W=\sum_{k}X^{k}\partial_{k}W$.

\begin{proposition}\label{prop:interface}
Every solution of \eqref{eq:generalstep} satisfies
\begin{align}\label{eq:interface}
\frac{1}{p}\int_{\partial O}(X\cdot\nu_{O})|W|^{p}
={}&\frac{1}{2}\int_{\R^{n}}\sum_{i,k}(\partial_{i}X^{k})
\Rea\ip{c(e_{i})\partial_{k}W}{W}\\
&+\left(\frac{1}{p}-\frac{1}{2}\right)\int_{O}(\operatorname{div}X)|W|^{p}.\notag
\end{align}
\end{proposition}
\begin{proof}
Put
$$
I=\int_{\R^{n}}\Rea\ip{D_{0}W}{\partial_{X}W}.
$$
We compute this integral in two ways. First, for a smooth spinor, formal self-adjointness and the product rule give
\begin{align*}
I&=\int_{\R^{n}}\Rea\ip{W}{D_{0}(\partial_{X}W)}\\
&=\int_{\R^{n}}\sum_{i,k}(\partial_{i}X^{k})
\Rea\ip{c(e_{i})\partial_{k}W}{W}
+\int_{\R^{n}}\Rea\ip{W}{\partial_{X}(D_{0}W)}.
\end{align*}
Integrating by parts in the last integral gives $-I-\int_{\R^{n}}(\operatorname{div}X)\Rea\ip{D_{0}W}{W}$. Thus
$$
2I=\int_{\R^{n}}\sum_{i,k}(\partial_{i}X^{k})
\Rea\ip{c(e_{i})\partial_{k}W}{W}
-\int_{\R^{n}}(\operatorname{div}X)\Rea\ip{D_{0}W}{W}.
$$
Only first derivatives of $W$ occur in this identity. By Lemma~\ref{lem:BK} with $V=\one_{O}$ we have $W\in W^{1,2}_{\mathrm{loc}}$. Approximating $W$ in $W^{1,2}$ on a neighborhood of $\supp X$ by smooth spinors, we can pass to the limit in each integral by Cauchy--Schwarz. This proves the same identity for the solution of \eqref{eq:generalstep}.

We now use the equation. Since $W$ is locally bounded, the Sobolev chain rule gives $\partial_{X}|W|^{p}=p\Rea\ip{F_{p}(W)}{\partial_{X}W}$. The divergence theorem on $O$ yields
$$
I=\frac{1}{p}\int_{O}\partial_{X}|W|^{p}
=\frac{1}{p}\int_{\partial O}(X\cdot\nu_{O})|W|^{p}
-\frac{1}{p}\int_{O}(\operatorname{div}X)|W|^{p}.
$$
The integrals are over the support of $X$ and the trace is that of the continuous representative given by Lemma~\ref{lem:BK}. Substituting in the first identity and using $\Rea\ip{D_{0}W}{W}=\one_{O}|W|^{p}$ gives \eqref{eq:interface}.
\end{proof}

\subsection{The vanishing trace}\label{app:vanishingtrace}
Choose a radial nonincreasing $\chi$, equal to one on $B_{1}$ and zero outside $B_{2}$, and write $\chi_{R}(x)=\chi(x/R)$. For $O=H_{+}$ use $X_{R}=\chi_{R}e_{n}$. The derivatives of the uncut translation vanish, so \eqref{eq:interface} gives
$$
\frac{1}{p}\int_{\partial H_{+}}\chi_{R}|W|^{p}
\leq C\int_{R<|x|<2R}\bigl(|\nabla W||W|+|W|^{p}\bigr)\longrightarrow0.
$$
The boundary sign is $e_{n}\cdot\nu_{H_{+}}=-1$. Taking the absolute value of the identity gives the estimate. The right side tends to zero by H\"older and finite energy. Monotone convergence yields $\int_{\partial H_{+}}|W|^{p}=0$.

\section{The symplectic interpretation of the dual constraint}\label{app:symplectic}
We describe the geometric interpretation of the complex quotient constructed in Subsection~\ref{subsec:reduction}. The following calculations are independent of the topological multiplicity proof. For the general theory we refer to Marsden and Weinstein~\cite{MW} and Diez and Rudolph~\cite[Section~7.2]{DR}.

The form $\mathfrak{q}_{\eps}$ on $E_{\eps}$ is symmetric and indefinite. Multiplication by $i$ commutes with the spectral projections of $D_{\eps}$ and satisfies $\mathfrak{q}_{\eps}(iv,w)=-\mathfrak{q}_{\eps}(v,iw)$. Hence
$$
\Omega_{\eps}(v,w)=\mathfrak{q}_{\eps}(v,iw)
$$
is skew-symmetric and nondegenerate. It is closed since it is constant. Pulling it back by $K$ gives the form
$$
\Omega_{K}(f,h)=\Omega_{\eps}(Kf,Kh)=(f,iKh)=-(h,iKf)
$$
on the real space underlying $L^{q}(Y)$. If this expression vanishes for every $h$, then $Kf=0$ and hence $f=0$. Thus the map $f\mapsto\Omega_{K}(f,\cdot)$ is injective. Its image, represented by the spinors $-iKf$, lies in $W^{1,q}(Y)$, a proper subspace of $L^{p}(Y)$. In this sense $\Omega_{K}$ is a weak symplectic form.

For a real functional $P$, we use the convention
$$
\Omega_{K}(X_{P}(f),h)=P'(f)[h]\qquad\text{for every }h\in L^{q}(Y)
$$
for its Hamiltonian vector at $f$. Such a vector is unique whenever it exists. The phase action preserves $\Omega_{K}$ since $K$ is complex linear. Its infinitesimal generator at $f$ is $if$. Using the symmetry of $K$ we obtain
$$
\Omega_{K}(if,h)=(f,Kh)=(h,Kf)=\frac{1}{2}\mathcal{B}'(f)[h].
$$
For this circle action a moment map is a real function $\mu_{\mathrm{mom}}$ whose Hamiltonian vector field is the infinitesimal generator $if$. The preceding identity yields, with the normalization $\mu_{\mathrm{mom}}(0)=0$,
$$
\mu_{\mathrm{mom}}(f)=\frac{1}{2}(f,Kf)=\frac{1}{2}\mathfrak{q}_{\eps}(Kf,Kf).
$$
Thus $X_{\mu_{\mathrm{mom}}}(f)=if$ and our constraint $X=\mu_{\mathrm{mom}}^{-1}(1/2)$ fixes the quadratic part of the Dirac energy at $Kf$. Since $\mu_{\mathrm{mom}}'(f)[f]=1$ on $X$, this is a regular level and
$$
T_{f}X=\{h\in L^{q}(Y):(h,Kf)=0\}.
$$

By the description of the quotient in Subsection~\ref{subsec:reduction}, $\mathcal{M}_{\eps}=\mu_{\mathrm{mom}}^{-1}(1/2)/\Sph^{1}$ is the space of positive complex lines, and $\varpi:X\to\mathcal{M}_{\eps}$ is its principal circle bundle.

The restriction of $\Omega_{K}$ to $T_{f}X$ has kernel $\R if$. Indeed, for $h\in T_{f}X$ we have $\Omega_{K}(if,h)=\mu_{\mathrm{mom}}'(f)[h]=0$. Conversely, if $v\in T_{f}X$ satisfies $\Omega_{K}(v,h)=0$ for every $h\in T_{f}X$, then $\Omega_{K}(v,\cdot)$ vanishes on the kernel of the nonzero functional $\mu_{\mathrm{mom}}'(f)$. For any $k\in L^{q}(Y)$ we can write $k=(k-\mu_{\mathrm{mom}}'(f)[k]f)+\mu_{\mathrm{mom}}'(f)[k]f$. The first term belongs to $T_{f}X$, so
$$
\Omega_{K}(v,k)=\Omega_{K}(v,f)\,\mu_{\mathrm{mom}}'(f)[k]
=\Omega_{K}(v,f)\,\Omega_{K}(if,k).
$$
Nondegeneracy gives $v=\Omega_{K}(v,f)\,if$.

For $h,k\in T_{f}X$ we can therefore set
$$
(\omega_{\mathrm{red}})_{[f]}(d\varpi_{f}h,d\varpi_{f}k)
=\Omega_{K}(h,k).
$$
Changing a lift adds a multiple of $if$, and changing $f$ to $\zeta f$ preserves the right-hand side by phase invariance. The same kernel computation proves nondegeneracy on the quotient. If $\iota:X\hookrightarrow L^{q}(Y)$ is the inclusion, then
$$
\varpi^{*}\omega_{\mathrm{red}}=\iota^{*}\Omega_{K}.
$$
Pulling this identity back by a local section $s$ shows that $\omega_{\mathrm{red}}=s^{*}\iota^{*}\Omega_{K}$ in the chart. In particular it is smooth and closed. This provides us with the weak symplectic form on $\mathcal{M}_{\eps}$.

To select a lift of each tangent vector, consider the one-form $\alpha_{f}(h)=(if,Kh)=(h,iKf)$ on $X$. It is invariant under the phase action and $\alpha_{f}(if)=1$. Thus, given any lift $h$, the vector $h-\alpha_{f}(h)\,if$ is the unique lift in $\ker\alpha_{f}$. We call it the horizontal lift. In other words, $\alpha$ is a connection form on the circle bundle. Differentiating the same formula for $\alpha$ on the ambient space and restricting to $X$ gives its curvature
$$
(d\alpha)_{f}(h,k)=(ih,Kk)-(ik,Kh)
=-2\Omega_{K}(h,k),\qquad
d\alpha=-2\varpi^{*}\omega_{\mathrm{red}}.
$$

We can also characterize critical points of $G|_{X}$ using the direction $v_{f}-f$ found in the minimization of $\mathcal{H}^{*}$. Consider $\Lambda(u)=\log\|Ku\|_{p}$ for $u\neq0$. Its restriction to $X$ is invariant under the phase action and induces the function
$$
\overline{\Lambda}([u])
=\Lambda\left(\frac{u}{\sqrt{\mathcal{B}(u)}}\right)
=\log\frac{\|Ku\|_{p}}{\sqrt{\mathcal{B}(u)}},\qquad \mathcal{B}(u)>0.
$$
For $f\in X$ and $h\in L^{q}(Y)$ we have
$$
\Lambda'(f)[h]=\frac{(F_{p}(Kf),Kh)}{\|Kf\|_{p}^{p}}
=(v_{f},Kh)=\Omega_{K}(iv_{f},h).
$$
Thus $X_{\Lambda}(f)=iv_{f}$. Since $v_{f}$ is pointwise a real multiple of $Kf$, we have $(iv_{f},Kf)=0$, so $iv_{f}\in T_{f}X$. Moreover $v_{\zeta f}=\zeta v_{f}$ when $|\zeta|=1$. For $h\in T_{f}X$ the defining identity of the reduced form yields
$$
\omega_{\mathrm{red}}(d\varpi_{f}(iv_{f}),d\varpi_{f}h)
=\Lambda'(f)[h]
=\overline{\Lambda}'([f])[d\varpi_{f}h].
$$
It follows that
$$
X_{\overline{\Lambda}}([f])
=d\varpi_{f}(iv_{f})=d\varpi_{f}\bigl(i(v_{f}-f)\bigr).
$$
This vector vanishes precisely when $v_{f}$ is a real multiple of $f$. Since $(v_{f},Kf)=(f,Kf)=1$, the multiple must be one. By Lemma~\ref{lem:dualconversion} we obtain
$$
X_{\overline{\Lambda}}([f])=0
\quad\Longleftrightarrow\quad v_{f}=f
\quad\Longleftrightarrow\quad \mathfrak{d}(f)=0
\quad\Longleftrightarrow\quad \overline{G}'([f])=0.
$$
Thus $\overline{\Lambda}$ and $\overline{G}$ have the same critical points. At such a point the curve $t\mapsto e^{it}f$ solves $\dot{u}=X_{\Lambda}(u)$ in $X$ and projects to a constant curve. This is the relative equilibrium corresponding to the solution $\Psi(f)$.

For an arbitrary $f\in X$, put $w=v_{f}-f=-i(X_{\Lambda}(f)-X_{\mu_{\mathrm{mom}}}(f))$. We have $(w,Kf)=0$ and $(w,iKf)=0$, since $(v_{f},iKf)=0$ and $(f,iKf)=0$. Thus both $w$ and $iw$ are horizontal tangent vectors. In particular $iw$ is the horizontal lift of $X_{\overline{\Lambda}}([f])$. To see why we use $w$ to decrease $G$, write $\alpha=\alpha(f)$ and $\beta=\beta(f)$, so that $\|v_{f}\|_{q}=\beta$ and $\|F_{q}(f)\|_{p}=\alpha^{q-1}$. H\"older's inequality gives
$$
G'(f)[w]=\alpha^{2n-q}\bigl((v_{f},F_{q}(f))-\alpha^{q}\bigr)
\leq -\alpha^{2n-1}\mathfrak{d}(f).
$$
This is strictly negative away from the critical points. This is the direction used to construct the map $T$ of Lemma~\ref{lem:step}.

\end{document}